\documentclass[reqno,11pt]{amsart}
\usepackage{amsmath,amsfonts,amsthm,amssymb}
\usepackage{paralist,needspace}
\usepackage[english]{babel}
\usepackage{microtype}
\usepackage[a4paper,hmargin=23mm,vmargin=23mm,headsep=15pt]{geometry}
\usepackage{xcolor}
\definecolor{linkink}{RGB}{16,70,107}
\definecolor{citeink}{RGB}{0,94,92}
\usepackage[colorlinks=true,bookmarksnumbered=true,bookmarksdepth=3,bookmarksopen=true,bookmarksopenlevel=1]{hyperref}
\hypersetup{urlcolor=linkink,citecolor=citeink,linkcolor=linkink,
  pdftitle={Orbital stability of KdV multisolitons under Marcus transport noise},
  pdfauthor={Yong Chen, Jinqiao Duan, Hongjun Gao}}
\theoremstyle{plain}
\newtheorem{theorem}{Theorem}[section]
\newtheorem{lemma}[theorem]{Lemma}
\newtheorem{proposition}[theorem]{Proposition}
\newtheorem{corollary}[theorem]{Corollary}
\theoremstyle{definition}
\newtheorem{definition}{Definition}[section]
\newtheorem{example}{Example}[section]
\theoremstyle{remark}
\newtheorem{remark}{Remark}[section]
\numberwithin{equation}{section}

\newcommand{\DOI}[1]{\mbox{\href{https://doi.org/#1}{doi:\nolinkurl{#1}}}}
\allowdisplaybreaks[2]

\makeatletter
\newcommand{\titlepagecontacts}{%
  \begingroup
  \centering\footnotesize
  \def\author##1{}%
  \def\address##1##2{\textsuperscript{##1}\,##2\par}%
  \def\email##1##2{}%
  \addresses
  \smallskip
  \def\address##1##2{}%
  \def\email##1##2{\textsuperscript{##1}\,\href{mailto:##2}{\texttt{##2}}\hskip1em}%
  \addresses\unskip\par
  \endgroup
  \global\let\addresses\@empty
}
\g@addto@macro\@setauthors{\titlepagecontacts}
\makeatother

\begin{document}

\title[KdV multisolitons under Marcus transport noise]
{Orbital stability of KdV multisolitons under Marcus transport noise}
\author[Y. Chen]{Yong Chen\textsuperscript{1}}
\address[1]{School of Science, Zhejiang Sci-Tech University, Hangzhou 310018, China}
\email[1]{youngchen329@126.com}
\author[J. Duan]{Jinqiao Duan\textsuperscript{2}}
\address[2]{Department of Mathematics and Department of Physics, Great Bay University, Dongguan,~Guangdong~523000,~China}
\email[2]{duan@gbu.edu.cn}
\author[H. Gao]{Hongjun Gao\textsuperscript{3}}
\address[3]{School of Mathematics, Southeast University, Nanjing 211189, China}
\email[3]{gaohj@hotmail.com}

\begin{abstract}
We study Korteweg--de Vries multisolitons under spatially varying
Marcus transport driven by a compensated compound Poisson process.
For $N$ distinct prescribed speeds we prove orbital stability in
$H^{-1}(\mathbb R)$, uniformly in the phases and through collisions.
For initial data in $H^{-3/4}$ we take the transport field
$\sigma\in H^{3/4}\cap W^{2,\infty}$. When the signed first moment
of the jump measure vanishes, we allow $H^{-1}$ data and require
only $\sigma\in W^{2,\infty}$.

For a fixed jump measure with second moment $0<M_2<\infty$, the
probability of leaving a fixed orbital neighborhood by time $T$ is
$o(\epsilon^2TM_2)$ as $\epsilon\to0$ with $\epsilon^2T\to0$, provided
the initial data are sufficiently close to the manifold. A heavy-tailed
example precludes a gain of any positive power of $|\epsilon|$ at
fixed times. For an exact single soliton, symmetric unit marks and
any fixed nonconstant periodic field, the maximal orbital distance
on $[0,T]$ converges to zero in probability if and only if
$\epsilon^2T\to0$.

The proof combines a second-order expansion under transport with
a deterministic criterion. On a bounded $H^{-1}$ ball, the values
of the perturbation determinant at $N+1$ fixed positive real points
detect orbital proximity at every accuracy. This number is minimal
if the ball contains a target potential in its interior. We also
derive first variations of the solitary wave speed and position on
fixed intervals and of multisoliton eigenvalues on logarithmic intervals.
\end{abstract}

\maketitle

\section{Introduction}\label{intro}

\subsection{Multisolitons under stochastic transport}
The initial separation of two KdV solitons determines when the faster
wave overtakes the slower one. Stability through a collision therefore
requires an estimate that is uniform in the initial phases. We ask
how long such an estimate persists when a spatially varying transport
field acts on the waves at random times.

We consider the Korteweg--de Vries equation on the line
\begin{equation}\label{skdv-2}
 du+(u_{xxx}+uu_x)\,dt
      =\epsilon\,\partial_x(\sigma u)\diamond dL_t,
 \qquad u(0)=u_0,
\end{equation}
where $L$ is a compensated compound Poisson process, $\diamond$
denotes the Marcus integral and $\epsilon$ measures the strength
of the noise. When $\sigma(x)=k$ is constant, an exact deterministic
multisoliton $Q$ gives the explicit solution
\[
 u^\epsilon(t,x)=Q(t,x+\epsilon kL_t).
\]
Here a jump of any size merely translates the profile. A spatially
varying $\sigma$ can compress one part of the wave and stretch
another. A single jump may then change the negative eigenvalues
of $-\partial_x^2-u/6$, which determine the soliton speeds.

For deterministic KdV, the phases can vary freely in the
$H^{-1}$ orbital stability theorem of Killip and Vi\c{s}an
\cite[Theorem~1.2]{KV2022}. One initial tolerance works for all
times, whether the waves start far apart or in mid-collision.
This result brings the stability theory in $H^N$ \cite{MS1993},
$H^1$ \cite{MMT2002} and $L^2$ \cite{AMV2013} to the regularity
of the KdV flow itself. We ask how to retain uniformity in the
phases when the flow ceases to be isospectral.

\subsection{Overview of the main results}
Fix distinct speeds $4\beta_1^2,\ldots,4\beta_N^2$, with
$\beta_j>0$. Write $\mathcal M_{\boldsymbol\beta}$ for the family
of exact $N$-soliton profiles with these speeds and arbitrary phases,
and $d_{-1}$ for distance in $H^{-1}$. Let $\vartheta$ be the jump
measure of $L$ and put $M_2=\int z^2\,\vartheta(dz)$.

We assume $\sigma\in W^{2,\infty}$. For arbitrary
$m_1=\int z\,\vartheta(dz)$ we also require $\sigma\in H^{3/4}$ and
take $u_0\in H^{-3/4}$ (Theorem~\ref{th1}). If $m_1=0$, the flow
between jumps is the unperturbed KdV flow. In this case
Theorem~\ref{th2g} allows $u_0\in H^{-1}$ with no decay assumption
on $\sigma$, by continuous extension from $L^2$.

In both cases Theorem~\ref{orbital-long} gives the same estimate.
For each $\alpha>0$ there is a $\delta>0$ such that, if $M_2<\infty$
and $d_{-1}(u_0,\mathcal M_{\boldsymbol\beta})<\delta$, then
\begin{equation}\label{intro-exit}
 \mathbb P\!\left\{\sup_{0\le t\le T}
 d_{-1}(u^\epsilon(t),\mathcal M_{\boldsymbol\beta})\ge\alpha\right\}
 \le C\epsilon^2TM_2,\qquad T>0,\quad 0<|\epsilon|\le1 .
\end{equation}
The constants are independent of the phases and require no bound
on $\|u_0\|_{H^{-3/4}}$. For fixed $\vartheta$ with $0<M_2<\infty$,
the probability in \eqref{intro-exit} is $o(\epsilon^2T_\epsilon M_2)$
whenever $T_\epsilon=o(\epsilon^{-2})$. The proof uses a deterministic
criterion of independent interest. On a bounded $H^{-1}$ ball,
$N+1$ fixed positive real values of the spectral parameter suffice to
test orbital proximity via the perturbation determinant. No smaller
set works at every accuracy if a target potential lies in the interior
of the ball (Theorem~\ref{orbital-finite-tests}).

Two examples separate the effects of the jump law and the observation
time. At fixed $T>0$, a single jump can force exit with probability of
order $\epsilon^2/\log^2(1/|\epsilon|)$ for a fixed heavy-tailed law
(Proposition~\ref{prop:sharp}). With symmetric unit marks, an exact
solitary wave in any fixed nonconstant periodic field has mean exit
time of order $\epsilon^{-2}$ at each sufficiently small fixed radius
(Proposition~\ref{prop:critical}). The transport can have zero spectral
response at individual phases, yet the mean square of this response
over one period is strictly positive. A constant field gives only
translations and hence no orbital exit.

For a single soliton driven by additive Gaussian noise, de Bouard and
Gautier \cite{DG2010} obtained upper and lower bounds on the probability
of exit from a neighborhood of a randomly modulated soliton, identifying
the time scale $\epsilon^{-2}$. Westdorp and Hupkes \cite{WH2026}
control a solitary wave in weighted spaces under statistically
translation-invariant noise. For spatially homogeneous multiplicative
It\^o noise, Holmer and Zhang \cite{HZ2026} approximate the speed and
position jointly on long intervals. Here each jump transports all waves
by the same spatially varying map. We fix the target speeds and allow
the phases to vary freely, so \eqref{intro-exit} applies even during
collisions.

Starting from exact profiles, we obtain two almost sure expansions
in the small-noise limit. For one soliton and $\sigma\in H^2$,
Theorem~\ref{th3} gives the first variations of the speed, position
and $H^1$ remainder on fixed intervals. For $\sigma\in H^6$,
Theorem~\ref{logresponse} tracks the negative eigenvalues of a
multisoliton up to $a_*\log(1/|\epsilon|)$.

The long-time behavior of the linear spectral response depends on
the spatial profile of the transport field.
If $\sigma\in L^2(\mathbb R)$ and $M_2<\infty$, it converges almost
surely and in $L^2$ as $t\to\infty$ for each fixed initial profile.
In the periodic single-soliton model of Proposition~\ref{prop:critical},
its variance grows linearly in time (Remark~\ref{periodic-variance}).

\subsection{Main difficulties and ideas of the proof}\label{ideas}
For $q=-u/6$, let $\mathcal D_\kappa(q)$ denote the regularized
perturbation determinant of $-\partial_x^2+q$ at energy $-\kappa^2$.
Deterministic KdV conserves this function of $\kappa$
\cite{KillipVisan2019,KV2022,KVZ2018}. We use it in three ways.
At large $\kappa$, its logarithm controls a weighted $H^{-1}$
norm. Its positive zeros locate the negative eigenvalues. Finally,
on a bounded set in $H^{-1}$, its values at $N+1$ fixed positive
real points detect proximity to the multisoliton manifold.

\smallskip
\noindent\emph{From spectral constraints to finitely many tests.}
Killip and Vi\c{s}an \cite[Theorem~1.4 and Corollary~2.4]{KV2022}
characterize multisolitons by a variational problem with prescribed
spectral zeros. Their stability proof \cite[Section~5]{KV2022} also
treats convergence of the zeros. Here a jump may move every zero.
We show that convergence to the target determinant at the original
$\beta_j$ and one large $\kappa_{\rm b}$ implies locally uniform
convergence in the right half-plane on bounded $H^{-1}$ sequences. The test points are independent of the phases
and of the requested accuracy.

To see why the last value matters, add a soliton with parameter
$\gamma$ distinct from the $\beta_j$. The original zeros persist,
but at $\kappa>\max\{\gamma,\beta_1,\ldots,\beta_N\}$ the determinant
acquires the factor
\[
 \frac{\kappa-\gamma}{\kappa+\gamma}\exp(2\gamma/\kappa)<1.
\]
In the negative logarithm, the contributions from extra bound states
and radiation have the same sign. After the selected zeros are removed,
the excess decreases with $\kappa$. Thus small excess at $\kappa_{\rm b}$
controls the entire half-line to its right. A normal family argument
locates the moving zeros and recovers the limiting determinant. Its
large-parameter decay gives the uniform high-frequency estimate
needed for the profile decomposition of \cite{KV2022}. This last
step allows the phases to diverge independently.

The obstruction persists for arbitrary positive real test points. Given
$N$ distinct positive real points, we can adjust the original
spectral parameters as we add a small soliton so that all $N$
values stay exactly fixed. The Jacobian governing this adjustment
reduces to a Cauchy matrix. Thus the number of fixed real evaluations
is optimal even locally near a target profile.

\smallskip
\noindent\emph{Expanding through a spectral zero.}
A mark $z$ acts by the density transport $T_a$ generated by
$Aq=\partial_x(\sigma q)$, with $a=\epsilon z$. Even for smooth
$\sigma$, the derivative of $T_aq$ at $a=0$ need only belong to
$H^{-2}$ for $q\in H^{-1}$. To avoid this loss of a derivative
we change variables in the resolvent form.
This leaves $q$ fixed and puts the dependence on $a$ into a
bounded operator whose expansion follows from that of the flow
Jacobian. For $\sigma\in W^{2,\infty}$, fixed $\kappa>0$ and
$q$ in a bounded subset of $H^{-1}$, Proposition~\ref{transport-second}
gives
\[
 \mathcal D_\kappa(T_aq)-\mathcal D_\kappa(q)
      =a\mathfrak d_\kappa(q)+O(a^2),\qquad |a|\le1 .
\]
The expansion holds even at a zero, where the logarithm is
unavailable.

\smallskip
\noindent\emph{Compensation and the second moment.}
The expected sum of the absolute jump sizes of $\epsilon L$ is
$|\epsilon|T\int|z|\,\vartheta(dz)$. It can diverge even when
$\epsilon^2TM_2\to0$.
The transport norm can also grow exponentially in $|\epsilon z|$.
We omit jumps with $|\epsilon z|>a_0$, retain the full compensating
drift and stop the auxiliary evolution on a fixed $H^{-1}$ ball.
For retained jumps the signed linear term cancels the corresponding
part of the drift upon compensation. The remaining drift, the
quadratic error and the predictable quadratic variation are each
bounded by $C\epsilon^2M_2$ per unit time. The omitted marks have rate
at most $a_0^{-2}\epsilon^2M_2$. A fourth moment estimate for the
stopped martingales yields the little-$o$ improvement using only the
truncated fourth moment of the marks.

\smallskip
\noindent\emph{Following the speeds through a collision.}
For one wave we differentiate the orthogonality conditions that
determine its speed and position. For several waves the profiles
can overlap while the eigenvalues $-\beta_j^2$ remain distinct.
Pairing the linearized potential with the square of each normalized
bound state cancels the deterministic KdV terms by the Lax equation.
Each speed responds to the same noise with its own spatial weight.
Growth of the linearized flow limits this approximation to
logarithmic times.

\subsection{Organization of the paper}\label{proof-guide}
Section~\ref{results} states the results. Sections~\ref{s2} and~\ref{s3}
construct the global flows. Section~\ref{spectral-orbital} proves spectral
and orbital stability, and Section~\ref{sec:limits} establishes sharpness.
Sections~\ref{solitary-modulation} and~\ref{multilong} treat modulation and
spectral response. Appendices~\ref{appendix-pathwise} and~\ref{app:branch}
give further pathwise estimates and the dynamics of an isolated eigenvalue.

\section{The equation and main results}\label{results}
We first define the two solution maps. Sections~\ref{spectral-definition-section}
and~\ref{sharpness-results} give the stability and exit estimates.
Section~\ref{intro-solitary} describes the motion of individual waves
starting from exact profiles.

\subsection{Marcus transport and the solution concept}\label{marcus}
The unperturbed equation
\begin{equation}\label{kdv}
 u_t+u_{xxx}+uu_x=0,\qquad (t,x)\in(0,\infty)\times\mathbb R,
\end{equation}
models weakly nonlinear long waves in shallow water
\cite{BCL2005,KdV95}. To specify the transport in \eqref{skdv-2},
first replace $L$ by a smooth path $\ell$. The resulting equation
has the conservation form
\[
 u_t+\partial_x\bigl(u_{xx}+\tfrac12u^2-\epsilon\sigma u\dot\ell\bigr)=0.
\]
Thus the operator
\begin{equation}\label{densityLie}
 Au=\partial_x(\sigma u)=\sigma u_x+\sigma'u
\end{equation}
acts on the density $u\,dx$. For transport in stochastic fluid
models see \cite{DMM2024,Holm2015}. At a jump we use the flow of
$A$, as prescribed by the Marcus integral \cite{app09,mau81}.

Let $(\Omega,\mathcal F,(\mathcal F_t)_{t\geq0},\mathbb P)$ satisfy
the usual conditions, and let $\mathcal N(dt,dz)$ be a Poisson random
measure on $\mathbb R_+\times\mathcal Z$ with compensator
$dt\,\vartheta(dz)$ relative to $(\mathcal F_t)$, where
$\mathcal Z\subset\mathbb R\setminus\{0\}$. Write
$\widetilde{\mathcal N}(dt,dz)=\mathcal N(dt,dz)-dt\,\vartheta(dz)$.
Throughout the paper we assume
\begin{equation*}\tag{H}
 \lambda=\vartheta(\mathcal Z)<\infty,\qquad
 M_1=\int_{\mathcal Z}|z|\,\vartheta(dz)<\infty.
\end{equation*}
Let $N_t=\mathcal N([0,t]\times\mathcal Z)$ and set
\begin{equation}\label{common-noise-event}
 \Omega_0=\{N_0=0,\ N_n<\infty\ \text{for all }n\in\mathbb N,\quad
                    \Delta N_t\leq1\ \text{for all }t>0\}.
\end{equation}
On this event of probability one we use the same Poisson random
measure for all $\epsilon$. Denote its successive points by
$(t_j,z_j)$, $j\ge1$, and put $t_0=0$. If there is no jump after
$t_j$, set $t_{j+1}=\infty$. Jump relations apply only at finite
jump times. Write
\[
 m_1=\int_{\mathcal Z}z\,\vartheta(dz),\qquad
 M_2=\int_{\mathcal Z}z^2\,\vartheta(dz),\qquad
 L_t=\int_0^t\int_{\mathcal Z}z\,\widetilde{\mathcal N}(ds,dz)
     =\sum_{t_j\leq t}z_j-m_1t.
\]
At each jump, $\Delta L_{t_j}=z_j$. We impose
$M_2<\infty$ only in results that use second moments.

The noise amplitude $\epsilon\in\mathbb R$, the coefficient $\sigma$
and the initial datum $u_0$ are deterministic and real. The process
$L$ is compensated for every value of $m_1$. The transport drift
between jumps vanishes when $m_1=0$.

Write $H^s=H^s(\mathbb R)$ and let $D([0,T];H^s)$ denote the space of
c\`adl\`ag paths in $H^s$. We use the uniform distance
\[
 d_{s,T}(v,w)=\sup_{0\le t\le T}\|v(t)-w(t)\|_{H^s},
 \qquad v,w\in D([0,T];H^s).
\]
On path space we use the coordinate $\sigma$-field, equivalently
the Borel $\sigma$-field for the Skorokhod $J_1$ topology. In
$d_{s,T}$ the supremum over $([0,T]\cap\mathbb Q)\cup\{T\}$ gives
the same value, so this distance is measurable.

We use $(f,g)=\int_{\mathbb R} f\overline g\,dx$ for the $L^2$ inner
product and, when appropriate, its duality extension. Angle brackets
$\langle\cdot,\cdot\rangle$ denote the distributional pairing or a
Hilbert space inner product, as indicated by their arguments.

Let $\sigma\in W^{1,\infty}(\mathbb R)$. Define the flow $X_a$ by
\begin{equation}\label{chare}
 \partial_aX_a(x)=\sigma(X_a(x)),\qquad X_0(x)=x,
\end{equation}
and the transport operator by
\begin{equation}\label{bare}
 T_av(x)=v(X_a(x))J_a(x),\qquad J_a(x)=\partial_xX_a(x).
\end{equation}

For almost every $x$, the Jacobian satisfies
\[
 J_a(x)=\exp\left(\int_0^a\sigma'(X_r(x))\,dr\right).
\]
The operators satisfy $T_{a+b}=T_aT_b$ and $T_0=I$. For distributional
data we use the dual action
\[
 \langle T_a v,\psi\rangle=\langle v,\psi\circ X_{-a}\rangle,
 \qquad v\in H^{-1},\quad \psi\in H^1.
\]
Lemma~\ref{negtransport} gives the $H^{-1}$ bound for this action.
For $\sigma\equiv k$, one has $T_av(x)=v(x+ka)$.

At a mark $(t_j,z_j)$ the Marcus equation
$\partial_r\beta=\epsilon z_j A\beta$, $\beta(0)=u(t_j-)$, gives
\[
 u(t_j)=\beta(1)=T_{\epsilon z_j}u(t_j-).
\]
Since $dL_t=-m_1\,dt$ between jumps, the pathwise equation is
\begin{equation}\label{skdv-3}
 \begin{aligned}
 u(t)={}&u_0-\int_0^t
       \bigl[u_{xxx}+\tfrac12\partial_x(u^2)+\epsilon m_1Au\bigr](s)\,ds +\sum_{t_j\leq t}(T_{\epsilon z_j}-I)u(t_j-).
 \end{aligned}
\end{equation}

\begin{definition}[Solution]\label{def:solution}
Let $s\geq-1$. An adapted real process
$u\in D([0,T];H^s)\cap L^2_{\mathrm{loc}}([0,T]\times\mathbb R)$
is a solution of \eqref{skdv-2} if, almost surely, for every
$t\in[0,T]$ and every real
$\psi\in C_c^\infty(\mathbb R)$,
\begin{align*}
 \langle u(t),\psi\rangle={}&\langle u_0,\psi\rangle
 +\int_0^t\left(\langle u(s),\psi_{xxx}\rangle
      +\tfrac12\langle u(s)^2,\psi_x\rangle
      +\epsilon m_1\langle\sigma u(s),\psi_x\rangle\right)ds\\
 &+\sum_{t_j\leq t}\langle (T_{\epsilon z_j}-I)u(t_j-),\psi\rangle.
\end{align*}
\end{definition}

Between two successive jumps we have
\begin{equation}\label{between}
 u_t+u_{xxx}+\tfrac12\partial_x(u^2)+\partial_x(Bu)=0,
 \qquad B=\epsilon m_1\sigma,
\end{equation}
and $u(t_j)=T_{\epsilon z_j}u(t_j-)$. Whenever the compensator
integrals exist, \eqref{skdv-3} also takes the form
\begin{align}\label{d2-ch}
 du={}&-(u_{xxx}+uu_x)\,dt
 +\int_{\mathcal Z}(T_{\epsilon z}u_--u_-)\,\widetilde{\mathcal N}(dt,dz)\nonumber\\
 &+\int_{\mathcal Z}(T_{\epsilon z}u-u-\epsilon zAu)\,\vartheta(dz)\,dt.
\end{align}

Under (H), \eqref{skdv-3} always involves a finite sum on
$[0,T]$. The exponential dependence of the transport bounds
on $|\epsilon z|$ prevents us from justifying \eqref{d2-ch}
directly under a second moment assumption. We use \eqref{skdv-3}
to define the evolution and apply compensation only after
truncating the jumps.

\subsection{Global well-posedness}\label{intro-wellposed}
Under (H) we alternate the flow of \eqref{between} with finitely
many maps $T_{\epsilon z_j}$ on each compact time interval.
For Gaussian forcing see \cite{DD98,DDT99,DDT04,Oh09a}. Karczewska
and Szczeci\'nski \cite{KS2018} constructed a martingale solution
with both Poisson and cylindrical Wiener noise.

When $m_1\ne0$, the substitution $w=u+B$ gives a time-independent
forcing term. We combine the endpoint estimates of \cite{Guo2009}
at $s=-3/4$ with a perturbation determinant bound for continuation.
When $m_1=0$ we use the continuous $H^{-1}$ flow of
\cite{KillipVisan2019}. The pathwise bounds involve the scaled
total variation
\begin{equation}\label{path-variation}
 V_T=|\epsilon|\|\sigma'\|_\infty
      \left(|m_1|T+\sum_{t_j\leq T}|z_j|\right)<\infty
 \qquad\text{a.s.}
\end{equation}

To specify the uniqueness class between jumps, we use the unitary
Fourier transform with phase $-x\xi-t\tau$ and write
$\langle r\rangle=(1+r^2)^{1/2}$. For $s,b\in\mathbb R$ and a
compact time interval $I$, define
\begin{equation}\label{xb}
\begin{aligned}
 \|v\|_{X^{s,b}}
 &=\|\langle\xi\rangle^s\langle\tau-\xi^3\rangle^b
                    \widehat v(\tau,\xi)\|_{L^2_{\tau,\xi}},\\
 \|v\|_{X^{s,b}(I)}
 &=\inf\{\|V\|_{X^{s,b}}:V|_I=v\}.
\end{aligned}
\end{equation}
On each interval $I=[t_j,t']$ with $t_j<t'<t_{j+1}$, we require
for $s\geq0$ that
\[
 u|_I\in X^{s,b_0}(I)\qquad\text{for some }\tfrac12<b_0<\tfrac34.
\]
For $-3/4\leq s<0$ we work in the class of limits of classical
solutions. On each $I$ we require smooth Sobolev data and smooth
time-independent coefficients $B_n$ with solutions $v_n$ such that
\begin{gather*}
 (v_n)_t+(v_n)_{xxx}+\tfrac12\partial_x(v_n^2)
             +\partial_x(B_nv_n)=0,\\
 v_n(t_j)\to u(t_j)\quad\text{in }H^s,\\
 B_n\to B\quad\text{in }H^{s+3/2},\qquad
 \sup_n\|B_n\|_{W^{1,\infty}}<\infty,\\
 v_n\to u\quad\text{in }C(I;H^s)
                     \cap L^2_{\mathrm{loc}}(I\times\mathbb R).
\end{gather*}
Proposition~\ref{forcedglobal} gives independence of the approximating
sequence. Pathwise uniqueness in these classes means indistinguishability
for solutions with the same initial datum and Poisson random measure.

\Needspace{7\baselineskip}
\begin{theorem}[Global well-posedness]\label{th1}
Assume (H). Let $u_0\in H^s$ and $\epsilon\in\mathbb R$. Suppose
that one of the following conditions holds.
\begin{enumerate}[(i)]
\item $-3/4\leq s<0$, $\sigma\in H^{s+3/2}\cap W^{1,\infty}$.
\item $s=0$, $\sigma\in L^2\cap W^{1,\infty}$.
\item $0<s\leq1/2$, $\sigma\in H^2$.
\item $s>1/2$, $\sigma\in H^{s+1}$.
\end{enumerate}
Then \eqref{skdv-2} has a pathwise unique global solution in the
class specified above. For every $T<\infty$,
\[
 u\in D([0,T];H^s)\cap L^2_{\rm loc}([0,T]\times\mathbb R)
 \qquad\text{a.s.}
\]
For almost every realization of $\mathcal N$, the map $u_0\mapsto u$
is continuous from $H^s$ into $D([0,T];H^s)$ equipped with $d_{s,T}$.
\end{theorem}

For the negative indices in Theorem~\ref{th1}, the pathwise solution
map is locally Lipschitz and the estimates of Proposition~\ref{pathdet}
hold. For $s>1/2$, Proposition~\ref{det} gives uniqueness among
adapted $H^s$-valued c\`adl\`ag distributional solutions.

When $m_1=0$, the absence of drift between jumps allows us to
reach the deterministic endpoint $H^{-1}$. For $f\in L^2$, let
$\Phi_0(t)f$ be the deterministic KdV solution with initial datum
$f$. Set $u^\epsilon(0;f)=f$ and define the solution recursively by
\begin{equation}\label{centered-recursion}
\begin{aligned}
 u^\epsilon(t;f)&=\Phi_0(t-t_j)u^\epsilon(t_j;f),\qquad t_j\le t<t_{j+1},\\
 u^\epsilon(t_{j+1};f)&=T_{\epsilon z_{j+1}}u^\epsilon(t_{j+1}-;f).
\end{aligned}
\end{equation}

\begin{theorem}[The $H^{-1}$ solution map]\label{th2g}
Assume (H), $m_1=0$, $\epsilon\in\mathbb R$, and $\sigma\in W^{1,\infty}$
real. For every $T<\infty$ and almost every realization of the noise,
the $L^2$ solution map in \eqref{centered-recursion} has a unique continuous extension
\[
 H^{-1}\ni u_0\longmapsto u^\epsilon(\cdot;u_0)\in D([0,T];H^{-1}),
\]
where the path space is equipped with $d_{-1,T}$.
For each real $u_0\in H^{-1}$, the extension yields a global adapted
solution of \eqref{skdv-3}, with
\[
 u^\epsilon\in D([0,T];H^{-1})\cap L^2_{\mathrm{loc}}([0,T]\times\mathbb R)
 \qquad\text{a.s.}
\]
For each $-1\le s\le0$, its restriction to $H^s$ takes values in
$D([0,T];H^s)$ and is continuous with respect to $d_{s,T}$.
For $T>0$ the index $-1$ is sharp for such pathwise continuous
extensions from $L^2$ in the Sobolev scale.
\end{theorem}

The uniqueness assertion in Theorem~\ref{th2g} concerns continuous
extension from $L^2$. For the deterministic equation, Ouyang
\cite{Ouyang2026} proves uniqueness in $C_tH^{-1}_x$ for Green
solutions, which satisfy an evolution identity for the diagonal
Green function. Definition~\ref{def:solution} imposes only a
distributional identity between jumps. We do not assert uniqueness
among all such distributional solutions at the endpoint.
Proposition~\ref{flow-consistency} identifies the two solution maps
where their hypotheses overlap.

\subsection{Spectral and orbital stability}\label{spectral-definition-section}
In the stability estimates we work under either of the following
sets of assumptions, with $s_*$ denoting the solution regularity
in Theorem~\ref{th1} or~\ref{th2g}.
\begin{equation}\label{stability-data}
\begin{aligned}
 \text{(i)}\quad &u_0\in H^{-3/4},\quad
 \sigma\in H^{3/4}\cap W^{2,\infty},\quad s_*=-3/4,\\
 \text{(ii)}\quad &m_1=0,\quad u_0\in H^{-1},\quad
 \sigma\in W^{2,\infty},\quad s_*=-1.
\end{aligned}
\end{equation}
For $M_2<\infty$ write $x_T=\epsilon^2TM_2$. We first follow
eigenvalues chosen from the initial spectrum. In the orbital
problem the target speeds are prescribed in advance.

\subsubsection{Eigenvalues of the initial potential}\label{spectral-windows}
We use the normalization $q=-u/6$ for the KdV Lax operator
\cite{LaxPairs5}. For $\kappa>0$ set
$R_\kappa=(-\partial_x^2+\kappa^2)^{-1}$ and define
\[
 K_\kappa(q)=R_\kappa^{1/2}qR_\kappa^{1/2},\qquad
 \mathcal D_\kappa(q)=\det{}_2(I+K_\kappa(q)).
\]
Here $\det{}_2$ is the regularized determinant for Hilbert--Schmidt
operators. Its logarithm at large $\kappa$ will also enter the
proof of the norm bound in Theorem~\ref{specconf5}.

For real $q\in H^{-1}$, let $\mathcal H(q)=-\partial_x^2+q$ be the
self-adjoint Schr\"odinger operator on $L^2(\mathbb R)$ associated
with the closed, lower semibounded form
\[
 \mathfrak h_q[f,g]=(f',g')+\langle q,f\overline g\rangle,
 \qquad f,g\in H^1(\mathbb R).
\]
By Lemma~\ref{rough-spectrum}, its negative eigenvalues are simple
and isolated, and for $\kappa>0$,
\[
 \mathcal D_\kappa(q)=0
 \quad\Longleftrightarrow\quad
 -\kappa^2\text{ is an eigenvalue of }\mathcal H(q).
\]
With $q=-u/6$, the deterministic KdV flow preserves
$\mathcal D_\kappa(q)$ for every $\kappa>0$. In \eqref{skdv-2},
the jumps can move the zeros, as can the compensating drift
when $m_1\ne0$.

To formulate spectral stability, choose distinct negative eigenvalues
$-\gamma_1^2,\ldots,-\gamma_N^2$ of $\mathcal H(-u_0/6)$,
with $\gamma_j>0$. For sufficiently small $r>0$, the intervals
\[
 I_j(r)=\bigl(-(\gamma_j+r)^2,-(\gamma_j-r)^2\bigr)
        \Subset(-\infty,0),\qquad 1\le j\le N,
\]
are disjoint and each contains exactly one initial eigenvalue.

\begin{definition}[Stability of selected negative eigenvalues]
\label{def-spectral-stability}
For a real path $v\in D([0,T];H^{-1})$ with $v(0)=u_0$, write
\[
 n_j[v](t,r)=\operatorname{rank}\mathbf1_{I_j(r)}
                  \bigl(\mathcal H(-v(t)/6)\bigr).
\]
We say that the selected eigenvalues are stable with tolerance $r$
if these counts equal one throughout $[0,T]$. For $v=u^\epsilon$,
put $n_j=n_j[u^\epsilon]$ and denote this event by
\[
 \mathcal E_{\mathrm{sp}}^\epsilon(T,r)
 =\{n_j(t,r)=1\text{ for all }t\in[0,T],\ 1\leq j\leq N\}.
\]
\end{definition}

We measure $r$ in the variable $\kappa=\sqrt{-\mu}$. On
$\mathcal E_{\mathrm{sp}}^\epsilon(T,r)$, the eigenvalue $\mu_{j,r}^\epsilon(t)$ in $I_j(r)$
satisfies $|\mu_{j,r}^\epsilon(t)+\gamma_j^2|\le(2\gamma_j+r)r$.
To identify the same eigenvalue branch across a jump at $t_k$,
we join the two potentials by the Marcus transport path
\[
 -\tfrac16 T_{\theta\epsilon z_k}u^\epsilon(t_k-),
 \qquad 0\le\theta\le1.
\]
If the determinant stays nonzero at $\kappa=\gamma_j\pm r$ along
this path, no eigenvalue can cross either endpoint of $I_j(r)$.

\begin{theorem}[Negative Sobolev bounds and spectral stability]\label{specconf5}
Assume (H), $M_2<\infty$ and either alternative in
\eqref{stability-data}. For $0<|\epsilon|\le1$ and $T>0$ the
following assertions hold.

\textnormal{(a)} There exist $R<\infty$, depending only on
$\|u_0\|_{H^{s_*}}$, and $C<\infty$, depending on
$\|\sigma\|_{W^{2,\infty}}$, such that
\[
 \mathbb P\left(\sup_{0\le t\le T}\|u^\epsilon(t)\|_{H^{s_*}}>R\right)
 \le\min\{1,Cx_T\}.
\]

\textnormal{(b)} Let $-\gamma_1^2,\ldots,-\gamma_N^2$ be any finite collection
of distinct negative eigenvalues of $\mathcal H(-u_0/6)$. There exist
$r_*>0$ and $C'<\infty$, depending on $u_0$, the selected eigenvalues,
and $\|\sigma\|_{W^{2,\infty}}$, such that for $0<r\le r_*$ there is
an event $\Omega_r\subset\mathcal E_{\mathrm{sp}}^\epsilon(T,r)$ with
\begin{equation}\label{specconfbound5}
 \mathbb P\bigl((\mathcal E_{\mathrm{sp}}^\epsilon(T,r))^c\bigr)
 \le \mathbb P(\Omega_r^c)
 \le \min\{1,C'x_T/r^2\}.
\end{equation}
On $\Omega_r$, both endpoints of each $I_j(r)$ stay in the resolvent
set along the continuous pieces of the path and every inserted
transport segment. The eigenvalue starting at $-\gamma_j^2$ thus
continues uniquely in $I_j(r)$ along the resulting continuous path.
Consequently, for $0<r_\epsilon\le r_*$,
\[
 \frac{\epsilon^2T_\epsilon M_2}{r_\epsilon^2}\longrightarrow0
 \quad\Longrightarrow\quad
 \mathbb P\bigl(\mathcal E_{\mathrm{sp}}^\epsilon(T_\epsilon,r_\epsilon)\bigr)
 \longrightarrow1
 \qquad(\epsilon\to0).
\]
\end{theorem}

For fixed $0<M_2<\infty$, the windows may shrink provided
$|\epsilon|\sqrt{T_\epsilon}=o(r_\epsilon)$. Following the inserted
segments on $\Omega_r$ rules out the replacement of one eigenvalue by
another in the same window during a jump.

\subsubsection{The manifold of prescribed speeds}\label{main-stability}
For orbital stability we prescribe the soliton speeds independently
of $u_0$. Fix distinct $\beta_1,\ldots,\beta_N>0$, write
$\boldsymbol\beta=(\beta_1,\ldots,\beta_N)$ and set $c_i=4\beta_i^2$.
For phases $\boldsymbol y=(y_1,\ldots,y_N)\in\mathbb R^N$, the exact
$N$-soliton of \eqref{kdv} has the representation
$Q=-6p$ \cite[Definition~1.1]{KV2022}, where
\begin{align}\label{multi-tau-positive}
 p(t,x)&=-2\partial_x^2\log\tau(t,x),\nonumber\\
 \tau(t,x)&=\sum_{S\subseteq\{1,\ldots,N\}}a_S\prod_{i\in S}r_i(t,x),
 \qquad r_i(t,x)=e^{-2\beta_i(x-c_it-y_i)},\nonumber\\
 a_S&=\prod_{\substack{i<k\\i,k\in S}}\gamma_{ik},
 \qquad
 \gamma_{ik}=\left(\frac{\beta_i-\beta_k}{\beta_i+\beta_k}\right)^2.
\end{align}
Empty products equal one. The negative eigenvalues of
$\mathcal H(p(t))$ are $-\beta_j^2$, independently of $t$ and
$\boldsymbol y$. The family includes well-separated waves and
profiles during collisions. Set
\[
 \mathcal M_{\boldsymbol\beta}
 =\{Q(0,\cdot):\boldsymbol y\in\mathbb R^N\},\qquad
 d_{-1}(v,\mathcal M_{\boldsymbol\beta})
 =\inf_{U\in\mathcal M_{\boldsymbol\beta}}\|v-U\|_{H^{-1}}.
\]

The initial eigenvalues in Theorem~\ref{specconf5} may differ from
the prescribed ones. Even exact agreement allows additional bound
states or radiation. On a fixed $H^{-1}$ ball,
Theorem~\ref{orbital-finite-tests}(ii) gives, for each $\alpha>0$,
a threshold $\eta>0$ such that
\[
 \max_{\kappa\in\{\beta_1,\ldots,\beta_N,\kappa_{\rm b}\}}
 |\mathcal D_\kappa(q)-D_{\boldsymbol\beta}(\kappa)|<\eta
 \quad\Longrightarrow\quad
 d_{-1}(-6q,\mathcal M_{\boldsymbol\beta})<\alpha/2,
\]
where $D_{\boldsymbol\beta}$ is given by \eqref{target-det} and
$\kappa_{\rm b}$ is fixed sufficiently large. The compactness argument
provides no explicit dependence of $\eta$ on $\alpha$. We therefore
keep the orbital tolerance fixed even when the spectral windows shrink.

For $\alpha,T>0$ and $0<|\epsilon|\le1$, set
\begin{align*}
 P_\alpha^\epsilon(T)&=\mathbb P\!\left\{
   \sup_{0\le t\le T}d_{-1}(u^\epsilon(t),\mathcal M_{\boldsymbol\beta})
               \ge\alpha\right\},\\
 \Lambda_4(\epsilon)&=\int_{\mathcal Z}
                  \min\{|\epsilon z|^4,1\}\,\vartheta(dz).
\end{align*}

\begin{theorem}[Long-time orbital stability of multisolitons]
\label{orbital-long}
Assume (H), $M_2<\infty$ and either alternative in
\eqref{stability-data}.
For every $\alpha>0$ there exist
$\delta=\delta(\alpha,\boldsymbol\beta)>0$ and
$C=C(\alpha,\boldsymbol\beta,\|\sigma\|_{W^{2,\infty}})<\infty$
such that if $d_{-1}(u_0,\mathcal M_{\boldsymbol\beta})<\delta$, then
for all $T>0$ and $0<|\epsilon|\le1$ we have
\begin{align}
 P_\alpha^\epsilon(T)&\le\min\{1,Cx_T\},\label{orbital-long-bound}\\
 P_\alpha^\epsilon(T)&\le C\bigl(x_T^2+T\Lambda_4(\epsilon)\bigr).
 \label{orbital-fourth}
\end{align}
Both estimates are uniform in the phases and the initial data in
the stated $H^{-1}$ neighborhood. For a fixed jump measure with
$0<M_2<\infty$, we have
\[
 P_\alpha^\epsilon(T_\epsilon)=o(x_{T_\epsilon})
 \qquad\text{as }\epsilon\to0,\quad x_{T_\epsilon}\to0.
\]

If deterministic initial data $u_0^\epsilon$ satisfy
the same alternative in \eqref{stability-data},
$d_{-1}(u_0^\epsilon,\mathcal M_{\boldsymbol\beta})\to0$ and
$\epsilon^2T_\epsilon M_2\to0$, then
\[
 \sup_{t\le T_\epsilon}
 d_{-1}(u^\epsilon(t),\mathcal M_{\boldsymbol\beta})
       \longrightarrow0\qquad\text{in probability}.
\]
\end{theorem}

In case~\eqref{stability-data}(i) the constants are uniform even
along sequences with unbounded $H^{-3/4}$ norms.
Corollary~\ref{target-windows} controls spectral windows centered at
the prescribed $\beta_j$. If only $\int |z|^p\,\vartheta(dz)<\infty$
is available for some $1\le p<2$, Corollary~\ref{tail-orbital}
gives a vanishing exit probability for $T_\epsilon=O(|\epsilon|^{-p})$.

\Needspace{5\baselineskip}
\subsection{Sharpness of the exit estimates}\label{sharpness-results}
\subsubsection{The power of the noise amplitude at fixed times}
For fixed $T$, \eqref{orbital-fourth} gives
$P_\alpha^\epsilon(T)=O(\epsilon^4)$ if
$M_4=\int z^4\,\vartheta(dz)<\infty$, since
$\Lambda_4(\epsilon)\le\epsilon^4M_4$. With only a second moment,
the rate of jumps with scaled size in $[a,2a]$, $a>0$, is bounded by
\[
 \frac{\epsilon^2}{a^2}
 \int_{|z|\ge a/|\epsilon|}z^2\,\vartheta(dz)=o(\epsilon^2).
\]
The integral can decay arbitrarily slowly. A dyadic law shows how a
single such jump can determine the order of the exit probability.

\begin{proposition}[Exit probability for heavy-tailed marks]\label{prop:sharp}
Fix $N\ge1$, $Q_0\in\mathcal M_{\boldsymbol\beta}$ and a real
$\sigma\in W^{2,\infty}$ such that
\begin{equation}\label{mass-nondeg}
 I_0=\int_{\mathbb R}\sigma'(x)Q_0(x)^2\,dx\ne0.
\end{equation}
Take $u_0=Q_0$, $\mathcal Z=\mathbb R\setminus\{0\}$ and
\begin{equation}\label{dyadic-law}
 \vartheta=\frac12\sum_{k\ge1}\frac{4^{-k}}{k^2}
                     (\delta_{2^k}+\delta_{-2^k}).
\end{equation}
There exists $\alpha_\circ=\alpha_\circ(Q_0,\sigma)>0$ such that
for every fixed $T>0$ and $0<\alpha\le\alpha_\circ$,
\begin{equation}\label{sharp-prob}
 P_\alpha^\epsilon(T)\asymp
 \frac{\epsilon^2}{\log^2(1/|\epsilon|)}
 \qquad(\epsilon\to0).
\end{equation}
The comparison constants may depend on $Q_0,\sigma,\alpha$ and $T$.
\end{proposition}

All target profiles have the same $L^2$ norm, so $U\mapsto(U,Q_0)$
attains its maximum on the manifold at $Q_0$. Its derivative along
$T_aQ_0$ at $a=0$ is $I_0/2$. A jump of the appropriate sign can
therefore force exit, as proved in Section~\ref{sec:sharpness}.

For instance, $\sigma=-\partial_x(Q_0^2)$ gives
$I_0=\|\partial_x(Q_0^2)\|_2^2>0$. Thus no estimate of order
$|\epsilon|^{2+\delta}$ with $\delta>0$ holds in general, even
for a fixed jump measure and exact initial data.
Remark~\ref{rem:no-modulus} shows more generally that fixing
$m_1$ and $M_2$ cannot give a common rate for the little-$o$
improvement.

\Needspace{8\baselineskip}
\subsubsection{The time scale for bounded marks}
For $\beta>0$ write $c_0=4\beta^2$ and
$Q_y(x)=3c_0\operatorname{sech}^2(\beta(x-y))$.

\begin{proposition}[Exit under nonconstant periodic transport]\label{prop:critical}
Let $N=1$, $u_0=Q_y$ and $\vartheta=(\delta_1+\delta_{-1})/2$.
Fix $P>0$ and a real, nonconstant, $P$-periodic
$\sigma\in W^{2,\infty}(\mathbb R)$, independently of $\epsilon$. Set
\[
 \tau_r=\inf\{t\ge0:
   d_{-1}(u^\epsilon(t),\mathcal M_{(\beta)})\ge r\},
 \qquad h=|\epsilon|.
\]
There exist $r_0,h_0,C>0$ depending only on $\beta,P,\sigma$ such
that for each $0<r\le r_0$ there is a $c_r>0$ satisfying, uniformly in $y$,
\begin{equation}\label{critical-mean}
 c_r h^{-2}\le \mathbb E\tau_r\le C(1+r^2h^{-2}),
 \qquad 0<h\le h_0.
\end{equation}
In particular, for every $c>0$,
\begin{equation}\label{critical-prob}
 \liminf_{h\to0}\mathbb P\{\tau_r\le c h^{-2}\}
 \ge 1-Cr^2/c .
\end{equation}
\end{proposition}

In particular, $\sigma(x)=\sin(kx)$ is admissible for every fixed
$k>0$. The constants need not be uniform in $k$. Under the hypotheses
of Proposition~\ref{prop:critical}, for any deterministic $T_\epsilon>0$,
Theorem~\ref{orbital-long} and \eqref{critical-prob} yield
\begin{equation*}
 \sup_{0\le t\le T_\epsilon}
   d_{-1}(u^\epsilon(t),\mathcal M_{(\beta)})
       \xrightarrow{\ \mathbb P\ }0
 \quad\Longleftrightarrow\quad \epsilon^2T_\epsilon\longrightarrow0 .
\end{equation*}
Indeed, if $\epsilon^2 T_\epsilon$ fails to tend to zero, first fix
$c>0$ and a subsequence with $T_\epsilon\ge c\epsilon^{-2}$. Then
choose $0<r\le r_0$ with $Cr^2<c/2$. By \eqref{critical-prob}, the
probability that the supremum is at least $r$ has lower limit at
least $1/2$ along this subsequence. Sufficiency follows from
least $1/2$ along this subsequence. Sufficiency follows from
\eqref{orbital-long-bound} with $M_2=1$ and zero initial distance.
For constant $\sigma$ the solution stays on the orbit for all time.

For the same periodic field and a single soliton, replacing unit marks
by the dyadic law \eqref{dyadic-law} gives \eqref{sharp-prob} uniformly
in the initial phase, even if $I_0=0$. The admissible exit radius
may then depend on $T$ (Remark~\ref{dyadic-periodic}).

\subsection{First-order dynamics of solitons}\label{intro-solitary}
The distance to $\mathcal M_{\boldsymbol\beta}$ leaves the phases
undetermined. For a single wave, two orthogonality conditions fix
its position and speed. During a collision we instead use the
distinct negative eigenvalues to label the waves.

\subsubsection{Speed, position and remainder for one soliton}\label{one-wave-results}

For additive and multiplicative Gaussian noise, de Bouard and
Debussche \cite{Bouard07,DD2009} derived exit estimates and
modulation equations. Related questions include how to approximate
the amplitude and position \cite{WH2024} and how to control the
remainder in weighted spaces under statistically translation-invariant
noise \cite{WH2026}.
For analogous modulation problems with jump noise in the
Camassa--Holm and Degasperis--Procesi equations see
\cite{chendg24,CGL25}. Here the spatial dependence of the transport
enters the speed through an average of $\sigma'$ along the wave.

For $c>0$, the solitary wave profile is
\[
 \varphi_c(x)=3c\,\operatorname{sech}^2(\sqrt c\,x/2),\qquad
 -\varphi_c''+c\varphi_c-\tfrac12\varphi_c^2=0.
\]
Fix $c_0>0$ and put
\[
 \varphi=\varphi_{c_0},\quad g_0=\left.\partial_c\varphi_c\right|_{c=c_0},
 \quad D=(g_0,\varphi)>0,\quad P=\|\varphi'\|_2^2,\quad
 \mathcal L=-\partial_x^2+c_0-\varphi.
\]
For $u_0=\varphi$ the deterministic solution is
$Q(t,x)=\varphi(x-c_0t)$. Near the orbit of $\varphi$ we write
\begin{equation}\label{decomp}
 u^\epsilon(t,x)=\varphi_{c^\epsilon(t)}(x-x^\epsilon(t))
      +\epsilon\eta^\epsilon(t,x-x^\epsilon(t)),
\end{equation}
with fixed orthogonality conditions
\begin{equation}\label{orth1}
 (\eta^\epsilon,\varphi)=(\eta^\epsilon,\varphi')=0.
\end{equation}

For smooth decaying solutions of \eqref{kdv}, the Hamiltonian
and the $L^2$ mass
\begin{equation}\label{kdv-2}
 H(u)=\frac12\int_{\mathbb R}u_x^2\,dx
       -\frac16\int_{\mathbb R}u^3\,dx,
 \qquad m(u)=\frac12\int_{\mathbb R}u^2\,dx
\end{equation}
are conserved.
To control both the speed and the remainder in $H^1$, we add
a multiple of $[m(u)-m(\varphi)]^2$ to the action $H(u)+c_0m(u)$.
The resulting functional is coercive near the translation orbit
once the translation direction has been removed.

Set
\[
 \varphi^y=\varphi(\cdot-y),\qquad
 \mathcal O=\{\varphi^y:y\in\mathbb R\},\qquad
 d(v)=\inf_{y\in\mathbb R}\|v-\varphi^y\|_{H^1}.
\]
For some $\delta_0>0$ and $K_0\ge1$, there is a smooth modulation map
\[
 \Gamma=(C_*,X_*):\mathcal U\longrightarrow (0,\infty)\times\mathbb R,
 \qquad \mathcal U=\{v\in H^1:d(v)<\delta_0\}.
\]
For $v\in\mathcal U$, define
\[
 h(v)=v(\cdot+X_*(v))-\varphi_{C_*(v)},\qquad
 R(v)=\max\{\|h(v)\|_{H^1},|C_*(v)-c_0|\}.
\]
The map $\Gamma$ is chosen so that
\begin{equation}\label{chart}
 (h(v),\varphi)=(h(v),\varphi')=0,\qquad
 K_0^{-1}d(v)\le R(v)\le K_0d(v).
\end{equation}
For each $\alpha>0$ we use the first exit time
\begin{equation}\label{first-modulation-exit}
 \mathcal U_\alpha=\{v\in\mathcal U:R(v)<\alpha\},\qquad
 \tau_\alpha^\epsilon=\inf\{t\ge0:u^\epsilon(t)\notin\mathcal U_\alpha\},
\end{equation}
where $\inf\varnothing=\infty$. For $t<\tau_\alpha^\epsilon$, define
\[
 (c^\epsilon(t),x^\epsilon(t))=\Gamma(u^\epsilon(t)),\qquad
 \epsilon\eta^\epsilon(t)=h(u^\epsilon(t)).
\]

\begin{theorem}[Modulation and exit estimate]\label{tm2}
Assume (H), $u_0=\varphi_{c_0}$, $\sigma\in H^2$ and $0<\epsilon\leq1$.
There exist $\alpha_0>0$ and $C_1<\infty$ depending only on
$c_0$ and $\|\sigma\|_{H^2}$ such that the following assertions hold
for every $0<\alpha\leq\alpha_0$. The first exit time
$\tau_\alpha^\epsilon$ in \eqref{first-modulation-exit} is a stopping
time. On $[0,\tau_\alpha^\epsilon)$ the processes $c^\epsilon>0$ and
$x^\epsilon\in\mathbb R$ are adapted, c\`adl\`ag and locally of finite
variation. The decomposition \eqref{decomp} satisfies \eqref{orth1} and
\begin{equation}\label{orth1x}
 \max\{\epsilon\|\eta^\epsilon(t)\|_{H^1}, |c^\epsilon(t)-c_0|\}<\alpha,
 \qquad 0\le t<\tau_\alpha^\epsilon.
\end{equation}
If $M_2<\infty$, then for every $T<\infty$,
\begin{equation}\label{exit}
 \mathbb P(\tau_\alpha^\epsilon\leq T)
 \leq \min\left\{1,\frac{C_1\epsilon^2}{\alpha^2}
 [TM_2+T^2(M_1+|m_1|)^2]\right\}.
\end{equation}
If, in addition, $\sigma\in H^3$ or $\sigma\in H^2\cap W^{3,\infty}$,
then for $M_2<\infty$ and all $T<\infty$,
\begin{equation}\label{exitsharp}
 \mathbb P(\tau_\alpha^\epsilon\leq T)
 \leq \min\left\{1,\frac{C_2\epsilon^2TM_2}{\alpha^2}\right\}.
\end{equation}
Here $C_2$ depends only on $c_0$ and $\|\sigma\|_{H^3}$ in the first
case, and on $c_0$, $\|\sigma\|_{H^2}$ and $\|\sigma\|_{W^{3,\infty}}$
in the second.
\end{theorem}

The events in \eqref{exitsharp} and \eqref{orbital-long-bound}
measure different deviations. Here we stop as soon as the $H^1$
remainder or the speed error reaches the prescribed tolerance,
or a jump takes the solution outside the chart. The additional
regularity on $\sigma$ in \eqref{exitsharp} permits a second-order
expansion of the Lyapunov functional and removes the term quadratic
in $T$ from \eqref{exit}.

\subsubsection{The first variation in the moving frame}\label{single-variation-results}
We next identify the first variations of the modulation parameters
and the profile. In the frame moving at speed $c_0$, let
$F_t=\partial_x(\sigma(\cdot+c_0t)\varphi)$ and set
\begin{align}
 b_c(t)&=(F_t,\varphi)/D, & b_x(t)&=-(F_t,\varphi')/P,\label{eta1x}\\
 G_t&=F_t+b_x(t)\varphi'-b_c(t)g_0,
 & y(t)&=(\eta(t),\mathcal L\varphi'')/P.\nonumber
\end{align}
For $(\eta,C,\Xi)$ we consider the system
\begin{align}\label{eta}
 d\eta&=(\partial_x\mathcal L\eta+y(t)\varphi')\,dt
       +\int_{\mathcal Z}zG_t\,\widetilde{\mathcal N}(dt,dz),\nonumber\\
 dC&=\int_{\mathcal Z}zb_c(t)\,\widetilde{\mathcal N}(dt,dz),\nonumber\\
 d\Xi&=(C+y(t))\,dt+\int_{\mathcal Z}zb_x(t)\,\widetilde{\mathcal N}(dt,dz),
\end{align}
with zero initial data, $(\eta,\varphi)=(\eta,\varphi')=0$ and
$\eta\in D([0,T];H^1)$. The first equation holds in distributions.

\begin{theorem}[First-order small-noise limit]\label{th3}
Assume (H), $u_0=\varphi_{c_0}$ and $\sigma\in H^2$. For
$0<\epsilon\le1$ use the solutions on $\Omega_0$, the modulation map
\eqref{chart} and the first exit time \eqref{first-modulation-exit}.
For each $T<\infty$, system \eqref{eta} has a unique adapted
solution $(\eta,C,\Xi)$ in the class specified above.
Fix $0<\alpha\leq\alpha_0$. Almost surely there exists
$\epsilon_0>0$ such that $\tau_\alpha^\epsilon>T$ for every
$0<\epsilon<\epsilon_0$, and
\begin{equation}\label{modconv}
 \sup_{t\leq T}\left(\left|\frac{c^\epsilon(t)-c_0}{\epsilon}-C(t)\right|
 +\left|\frac{x^\epsilon(t)-c_0t}{\epsilon}-\Xi(t)\right|
 +\|\eta^\epsilon(t)-\eta(t)\|_{H^1}\right)\longrightarrow0
 \quad\text{as }\epsilon\downarrow0.
\end{equation}
\end{theorem}

Integration by parts in \eqref{eta1x} gives
\[
 C(t)=\int_0^t b_c(s)\,dL_s,\qquad
 b_c(s)=\frac{1}{2D}\int_{\mathbb R}\sigma'(x+c_0s)\varphi(x)^2\,dx.
\]
In particular, $b_c(0)=I_0/(2D)$ for $Q_0=\varphi$.
The pathwise expansion requires only (H) on the jump measure.
If $M_2<\infty$, $C(t)$ converges almost surely and in $L^2$ as
$t\to\infty$ (Corollary~\ref{speedterminal}).

\subsubsection{Spectral speeds of several solitons}\label{multi-variation-results}
The negative eigenvalues of the exact multisoliton
\eqref{multi-tau-positive} stay distinct during collisions.
Garnier \cite{Garnier2001} studied KdV solitons in random media
by perturbing the inverse scattering transform. In the one-wave
problem of \cite{HZ2026}, an isolated eigenvalue $\mu$ defines
the speed $-4\mu$. Here a single mark acts on all waves, with
different spatial weights for the different bound states. The
cross-covariances thus include the interaction periods.

Put $p(t)=-Q(t)/6$, $p^\epsilon(t)=-u^\epsilon(t)/6$ and let
$\psi_j(t)$ be a real normalized eigenfunction of $\mathcal H(p(t))$
for $-\beta_j^2$. Define $W$ and $Z_j$ by
\begin{equation}\label{multiW}
 dW+[W_{xxx}+\partial_x(QW)]\,dt=AQ(t)\,dL_t,\qquad W(0)=0,
\end{equation}
and
\begin{equation}\label{specintegrand5}
 b_j(t)=(\psi_j(t)^2,Ap(t)),\qquad Z_j(t)=\int_0^t b_j(s)\,dL_s.
\end{equation}

Choose pairwise disjoint bounded open intervals
$I_j\Subset(-\infty,0)$ containing $-\beta_j^2$, and put
$\mathcal E_j=\{v\in H^{-1}:\operatorname{rank}\mathbf1_{I_j}(\mathcal H(v))=1\}$.
For real $v\in H^{-1}$ define
\begin{equation}\label{measurable-eigenvalue}
 \widehat\mu_j(v)=
 \begin{cases}
 \text{the eigenvalue of }\mathcal H(v)\text{ in }I_j,
       &v\in\mathcal E_j,\\
 -\beta_j^2,&v\notin\mathcal E_j.
 \end{cases}
\end{equation}
For $t\ge0$ put $\mu_j^\epsilon(t)=\widehat\mu_j(p^\epsilon(t))$
and define the spectral speed by
$c_{j,\mathrm{sp}}^\epsilon(t)=-4\mu_j^\epsilon(t)$.
Lemma~\ref{rough-spectrum} implies that $\widehat\mu_j$ is Borel
measurable, so $\mu_j^\epsilon(t)$ is defined as a random variable
for every fixed $t$.

\begin{theorem}[First variations along a multisoliton]\label{logresponse}
Assume (H), $u_0=Q(0)$ and $\sigma\in H^6$. Use the pathwise
solutions on $\Omega_0$ for all $\epsilon$. There is a deterministic
$a_*>0$ such that, with $T_\epsilon=a_*\log(1/|\epsilon|)$ for
$0<|\epsilon|<1$, almost surely as $\epsilon\to0$,
\begin{align}\label{logfield5}
 \sup_{t\leq T_\epsilon}\left\|\frac{u^\epsilon(t)-Q(t)}{\epsilon}-W(t)\right\|_{H^3}&\longrightarrow0,\nonumber\\
 |\epsilon|^{-1}\sup_{t\leq T_\epsilon}\|u^\epsilon(t)-Q(t)\|_{H^4}^2&\longrightarrow0.
\end{align}
Almost surely, for all sufficiently small $|\epsilon|$,
\[
 \operatorname{rank}\mathbf1_{I_j}
       (\mathcal H(p^\epsilon(t)))=1,
 \qquad 0\le t\le T_\epsilon,\quad 1\le j\le N.
\]
For each $j$, $\mu_j^\epsilon(t)$ then equals the eigenvalue in
$I_j$ throughout this interval. Almost surely as $\epsilon\to0$,
\begin{equation}\label{specfirsteq5}
 \sup_{t\leq T_\epsilon}\left|\frac{\mu_j^\epsilon(t)+\beta_j^2}{\epsilon}-Z_j(t)\right|\longrightarrow0,
 \qquad 1\leq j\leq N.
\end{equation}
If $M_2<\infty$, the linear response processes $Z_j$ are martingales bounded in $L^2$ and
there are square-integrable random variables $Z_j(\infty)$ such that
\begin{align*}
 Z_j(t)&\longrightarrow Z_j(\infty)
       &&\text{almost surely and in }L^2\text{ as }t\to\infty,\\
 \epsilon^{-1}\big(\mu_j^\epsilon(T_\epsilon)+\beta_j^2\big)
       &\longrightarrow Z_j(\infty)
       &&\text{almost surely as }\epsilon\to0.
\end{align*}
In this case, for $1\leq i,j\leq N$ and $t\geq0$,
\begin{align}
 \mathbb E[Z_i(t)Z_j(t)]
 &=M_2\int_0^t b_i(s)b_j(s)\,ds,\nonumber\\
 \mathbb E\!\left[(Z_i(\infty)-Z_i(t))(Z_j(\infty)-Z_j(t))\right]
 &=M_2\int_t^\infty b_i(s)b_j(s)\,ds.
 \label{multiterminal-cov}
\end{align}
\end{theorem}

The first variation of the $j$th spectral speed is $-4Z_j$,
including during collisions. When both Theorems~\ref{th3}
and~\ref{logresponse} apply to one soliton, $-4Z_1=C$ on fixed
intervals (Remark~\ref{singlecoeff}).

The $L^2$ limit of $Z_j(t)$ as $t\to\infty$ is for a fixed initial
profile and need not be uniform in its phases
(Remark~\ref{phase-terminal}). At $T_\epsilon$ the scaled nonlinear
eigenvalue increment converges almost surely as $\epsilon\to0$.
The proof of \eqref{specfirsteq5} controls the error on logarithmic
intervals. Theorem~\ref{orbital-long} allows longer intervals
for the orbital distance.

\section{Deterministic estimates and the Marcus flow}\label{s2}
Fix a realization of the jumps on a compact time interval.
To construct a solution we need to propagate the data up to the
next jump and to restart the equation from the transported state.
At nonnegative regularity both steps can be carried out here.
For $-3/4\le s<0$, the change of unknown $w=u+B$ gives a
local solution between jumps. The missing estimate for global
continuation will follow from the perturbation determinant in
Section~\ref{s3}.

\medskip
\subsection{The deterministic equation at nonnegative regularity}

Write $S(t)=e^{-t\partial_x^3}$ and $\Lambda=(1-\partial_x^2)^{1/2}$,
so that $\widehat{S(t)f}(\xi)=e^{it\xi^3}\widehat f(\xi)$.
We use the norms in \eqref{xb}.

\begin{lemma}[Airy smoothing estimates]\label{airy-smooth}
Let $f\in L^2$. Then
\begin{equation}\label{smooth}
 \|\partial_xS(t)f\|_{L_x^\infty L_t^2(\mathbb R\times\mathbb R)}\leq C\|f\|_2.
\end{equation}
For $s\in\mathbb R$, $b>1/2$, and a compact time interval $I$,
\begin{equation}\label{transfer}
 \|v\|_{C(I;H^s)}+\|\partial_x\Lambda^s v\|_{L_x^\infty L_t^2(I)}
 \leq C_b\|v\|_{X^{s,b}(I)}.
\end{equation}
\end{lemma}
\begin{proof}
For each $x$, Plancherel's theorem and $\tau=\xi^3$ give
\[
 \int_{\mathbb R}|\partial_xS(t)f(x)|^2\,dt
 =\int_{\mathbb R}\frac{\xi^2|\widehat f(\xi)|^2}{3\xi^2}\,d\xi
 =\tfrac13\|f\|_2^2.
\]
For an extension of $v$ to $\mathbb R_t$, write
\[
 v(t)=(2\pi)^{-1/2}\int_{\mathbb R}e^{it\ell}S(t)f_\ell\,d\ell,
 \qquad \widehat f_\ell(\xi)=\widehat v(\ell+\xi^3,\xi).
\]
By unitarity, \eqref{smooth}, and Cauchy--Schwarz,
\[
 \int\|f_\ell\|_{H^s}\,d\ell
 \le \|\langle\ell\rangle^{-b}\|_2\|v\|_{X^{s,b}},
\]
and the integral controls both terms in \eqref{transfer} up to a constant.
Take the infimum over extensions and use density.
\end{proof}

\begin{lemma}[Duhamel estimate]\label{duhamel}
Let $s\in\mathbb R$, $1/2<b<1$, $0\leq d<1/2$, and $b+d<1$.
For $I=[a,a+h]$, $0<h\leq1$,
\begin{align}\label{duh}
 \|S(\cdot-a)f\|_{X^{s,b}(I)}&\leq C_b\|f\|_{H^s},\nonumber\\
 \left\|\int_a^t S(t-r)F(r)\,dr\right\|_{X^{s,b}(I)}
 &\leq C_{b,d}h^{1-b-d}\|F\|_{X^{s,-d}(I)}.
\end{align}
In particular, $X^{s,0}(I)=L^2(I;H^s)$.
\end{lemma}
\begin{proof}
Take $I=[0,h]$ by translation. Conjugation by $S(-t)$ identifies
$X^{s,c}(I)$ isometrically with $H^c(I;H^s)$. Choose
$\rho\in C_c^\infty$ equal to one on $[-1,1]$. The extension
$\rho(t)S(t)f$ gives the first bound. For any extension $g$ of
$S(-t)F(t)$, put $G_h(r)=g(hr)$. Since $\langle h\tau\rangle\ge h\langle\tau\rangle$,
\[
 \|G_h\|_{H^{-d}(\mathbb R;H^s)}
 \le h^{-1/2-d}\|g\|_{H^{-d}(\mathbb R;H^s)}.
\]
For $\chi_0\in C_c^\infty$ equal to one near zero, set
\begin{align*}
 \widehat P_h(\tau)
   &=\frac{1-\chi_0(\tau)}{i\tau}\widehat G_h(\tau),\\
 P(r)&=\rho(r)\left[P_h(r)-P_h(0)
          +\int_0^r\chi_0(D_t)G_h(v)\,dv\right].
\end{align*}
On $[0,1]$, $P(r)=\int_0^r G_h(v)\,dv$. Since $1-d>1/2$,
the trace at zero is bounded and $\|P\|_{H^{1-d}}\lesssim_d\|G_h\|_{H^{-d}}$.
The conjugated integral therefore has an extension satisfying
\[
 h\|P(\cdot/h)\|_{H^b}
 \le Ch^{3/2-b}\|G_h\|_{H^{-d}}
 \le C_{b,d}h^{1-b-d}\|g\|_{H^{-d}}.
\]
Take the infimum over $g$.
\end{proof}

\begin{lemma}[Bilinear estimate]\label{bilin}
Let $s\geq0$ and $b>1/2$. Then
\begin{equation}\label{bil}
 \|\partial_x(vw)\|_{X^{s,-1/4}}
 \leq C_{s,b}\big(\|v\|_{X^{s,b}}\|w\|_{X^{0,b}}
                    +\|v\|_{X^{0,b}}\|w\|_{X^{s,b}}\big).
\end{equation}
The same estimate holds with $X^{r,c}$ replaced throughout by $X^{r,c}(I)$.
\end{lemma}
\begin{proof}
At $s=0$, Cauchy--Schwarz in the Fourier convolution gives
\[
 \|\partial_x(vw)\|_{X^{0,-1/4}}^2
 \lesssim\sup_{\tau,\xi} I(\tau,\xi)
                  \|v\|_{X^{0,b}}^2\|w\|_{X^{0,b}}^2,
\]
where, for $\xi\ne0$,
\begin{align*}
 I(\tau,\xi)
 &=\frac{|\xi|^2}{\langle\tau-\xi^3\rangle^{1/2}}
 \int_{\mathbb R^2}
 \frac{d\tau_1\,d\xi_1}
 {\langle\tau_1-\xi_1^3\rangle^{2b}
  \langle\tau-\tau_1-(\xi-\xi_1)^3\rangle^{2b}}\\
 &\lesssim_b\frac{|\xi|^2}{\langle\tau-\xi^3\rangle^{1/2}}
 \int_{\mathbb R}
 \frac{d\xi_1}
 {\langle\tau-\xi^3/4-3\xi(\xi_1-\xi/2)^2\rangle^{2b}}\\
 &\lesssim_b
 \frac{|\xi|^{3/2}}
 {\langle\tau-\xi^3\rangle^{1/2}
  \langle\tau-\xi^3/4\rangle^{1/2}}\lesssim_b1.
\end{align*}
Set $I(\tau,0)=0$. Here $2b>1$, and
\[
 \int_0^\infty r^{-1/2}\langle A\pm r\rangle^{-2b}\,dr
 \lesssim_b\langle A\rangle^{-1/2},\qquad
 \max\{|\tau-\xi^3|,|\tau-\xi^3/4|\}\geq3|\xi|^3/8.
\]
The integral is estimated on $r<|A|/2$, $|A|/2\le r\le2|A|$,
and $r>2|A|$ when $|A|>1$.
For $s\geq0$, insert
$\langle\xi\rangle^s\lesssim_s
\langle\xi_1\rangle^s+\langle\xi-\xi_1\rangle^s$.
After conjugation by $S(-t)$, the minimal $H^b$ extension in time
commutes with $\Lambda^s$, giving the restriction estimate at both indices.
\end{proof}

\begin{lemma}[Estimate for the transport term]\label{linearB}
Let $B\in L^2\cap W^{1,\infty}$, $1/2<b<3/4$, and let $I$ have length
$0<h\leq1$. Then
\begin{equation}\label{linear0}
 \|\partial_x(Bv)\|_{L^2(I;L^2)}
 \leq C_b(\|B\|_2+h^{1/2}\|B'\|_\infty)\|v\|_{X^{0,b}(I)}.
\end{equation}
For $s>0$, define
\[
 K_s(B)=\begin{cases}
 \|B\|_{H^2},&0<s\leq1/2,\\
 \|B\|_{H^{s+1}},&s>1/2.
 \end{cases}
\]
If $K_s(B)<\infty$, then
\begin{equation}\label{linears}
 \|\partial_x(Bv)\|_{L^2(I;H^s)}
 \leq C_{s,b}K_s(B)(1+h^{1/2})\|v\|_{X^{s,b}(I)}.
\end{equation}
\end{lemma}
\begin{proof}
By H\"older and \eqref{transfer},
\[
 \|B\partial_x\Lambda^s v\|_{L^2_{t,x}(I)}
 \leq\|B\|_{L^2_x}\|\partial_x\Lambda^s v\|_{L_x^\infty L_t^2(I)}.
\]
For $s=0$, use also $\|B'v\|_{L^2_{t,x}}\leq h^{1/2}\|B'\|_\infty\|v\|_{C L^2}$. For
$s>1/2$, let $m_s(\xi)=i\xi\langle\xi\rangle^s$. The mean value theorem gives
\[
 |m_s(\xi)-m_s(\eta)|\leq C_s|\xi-\eta|
 (\langle\eta\rangle^s+\langle\xi-\eta\rangle^s).
\]
Young's inequality for convolution in frequency implies
\[
 \|[\Lambda^s\partial_x,B]v\|_2
 \leq C_s(\||k|\widehat B(k)\|_1\|v\|_{H^s}
            +\|B\|_{H^{s+1}}\|\widehat v\|_1)
 \leq C_s\|B\|_{H^{s+1}}\|v\|_{H^s}.
\]
Since $s>1/2$, the final inequality follows from Cauchy--Schwarz in
frequency. Integrating in time and using \eqref{transfer} proves
\eqref{linears}. For $0<s<1$ and $B\in H^2$, interpolate between the
estimates at $s=0$ and $s=1$, using the common temporal extension above.
\end{proof}

\begin{proposition}[Global well-posedness for the deterministic equation]\label{det}
Let $B\in L^2\cap W^{1,\infty}$ and $v_0\in L^2$ be real.
Equation~\eqref{between} has a unique global solution in the class
\[
 v\in C([0,\infty);L^2),\qquad
 v|_I\in X^{0,b}(I),\quad \frac12<b<\frac34,
\]
where $I\subset[0,\infty)$ is any compact interval. Moreover,
\begin{equation}\label{massdet}
 \|v(t)\|_2^2\leq e^{t\|B'\|_\infty}\|v_0\|_2^2.
\end{equation}
If $s>0$, $v_0\in H^s$, and $K_s(B)<\infty$, then
\[
 v\in C([0,\infty);H^s),\qquad v|_I\in X^{s,b}(I).
\]
For every $T<\infty$, the solution map is continuous from $H^s$ to
$C([0,T];H^s)$ at each admissible index $s\geq0$. For $s>1/2$,
uniqueness also holds among $C([0,T];H^s)$ distributional solutions.
\end{proposition}
\begin{proof}
Fix $b\in(1/2,3/4)$ and set $\gamma=3/4-b$. On $I=[a,a+h]$, define
$X=X^{0,b}(I)$ and
\[
 \mathcal T(v)=S(t-a)v_a-\int_a^tS(t-r)
 \left(\frac12\partial_x(v^2)+\partial_x(Bv)\right)(r)\,dr.
\]
Lemmas~\ref{duhamel}, \ref{bilin}, and~\ref{linearB} imply
\begin{align}
 \|\mathcal T(v)\|_X
 &\leq C\|v_a\|_2+Ch^\gamma\|v\|_X^2
       +Ch^{1-b}K_0\|v\|_X,\label{det-map}\\
 \|\mathcal T(v)-\mathcal T(w)\|_X
 &\leq C\left[h^\gamma(\|v\|_X+\|w\|_X)
       +h^{1-b}K_0\right]\|v-w\|_X,\label{det-diff}
\end{align}
where $K_0=K_0(B)=\|B\|_2+\|B'\|_\infty$. Choose
\[
 R=2C(1+\|v_a\|_2),\qquad
 C(2h^\gamma R+h^{1-b}K_0)\leq\frac12.
\]
Then $\mathcal T$ is a contraction on $\{\|v\|_X\le R\}$.
The norms cannot increase on shorter intervals, so
\eqref{det-diff} gives uniqueness in $X$ by subdivision. Distributional
solutions in $X$ satisfy the integral equation by conjugation with
$S(-t)$ and the time trace.

For $s>0$, set $Y=X^{s,b}(I)$ and choose $h$ smaller if needed
so that $\theta=C_s(h^\gamma R+h^{1-b}K_s(B))<1/2$. The same
lemmas give, for $w_0=0$, $w_{n+1}=\mathcal T(w_n)$ and
$d_n=w_n-w_{n-1}$,
\begin{align*}
 \|w_{n+1}\|_Y&\le C\|v_a\|_{H^s}+\theta\|w_n\|_Y,\\
 \|d_{n+1}\|_Y&\le\theta\|d_n\|_Y+
 C_s h^\gamma\sup_m\|w_m\|_Y\,\|d_n\|_X .
\end{align*}
The first inequality bounds the supremum by $2C\|v_a\|_{H^s}$.
Summing the second and using $\sum_n\|d_n\|_X<\infty$ gives
convergence in $Y$. The difference estimates at indices $0$ and
$s$ also give continuous dependence on the data and coefficient,
since Lemma~\ref{linearB} bounds the additional forcing in
$L^2(I;H^s)$ by $C K_s(B_n-B)\|v\|_Y$.
At $s=0$ use mollifications satisfying
\[
 B_n\to B\text{ in }L^2,\qquad B_n'\to B'\text{ a.e.},\qquad
 \|B_n'\|_\infty\leq\|B'\|_\infty.
\]
For fixed $v\in X^{0,b}(I)$, smoothing and dominated convergence give
\[
 \|(B_n-B)v_x\|_{L^2_{t,x}}
 \leq \|B_n-B\|_2\|v_x\|_{L_x^\infty L_t^2},
 \qquad
 \|(B_n'-B')v\|_{L^2_{t,x}}\to0.
\]

Thus, for solutions with coefficients $B_n,B$ and data $v_{a,n}\to v_a$
in $L^2$,
\begin{equation}\label{coefficient-continuity}
 \|v_n-v\|_{X^{0,b}(I)}
 \le C\left(\|v_{a,n}-v_a\|_2
       +h^{1-b}\|\partial_x((B_n-B)v)\|_{L^2(I;L^2)}\right)
 \longrightarrow0.
\end{equation}
Here \eqref{det-diff} absorbs the difference on a common interval
since $\sup_n K_0(B_n)<\infty$.

For smooth solutions, integration by parts yields
\begin{equation}\label{massdet-proof}
 \frac{d}{dt}\|v(t)\|_2^2
 =-\int B'(x)v(t,x)^2\,dx
 \leq\|B'\|_\infty\|v(t)\|_2^2.
\end{equation}
For each mollified coefficient $B_n$ and smooth datum, the step
size in the persistence argument at $s=3$ depends only on the
$L^2$ bound and $K_3(B_n)$. Finitely many steps therefore cover
the common $L^2$ existence interval.
Passing to the limit gives
$\|v(t)\|_2^2\le e^{(t-a)\|B'\|_\infty}\|v_a\|_2^2$.
Iteration now gives \eqref{massdet} and global existence at every
admissible index. A smooth partition of unity on overlapping intervals
gives the asserted restriction norms.

If $s>1/2$ and $v\in C(I;H^s)$ solves the equation in distributions,
then $v^2,Bv\in C(I;H^s)$. Thus, by interpolation,
\[
 S(-t)v\in H^1(I;H^{s-1})\cap L^2(I;H^s)
 \hookrightarrow H^b(I;H^{s-b}),
 \qquad \frac12<b<\min\{s,3/4\}.
\]
Consequently $v\in X^{s-b,b}(I)\subset X^{0,b}(I)$, and
\eqref{det-diff} gives uniqueness in this larger class.
\end{proof}

\subsection{Time-independent forcing}
The coefficient $B$ in \eqref{between} is independent of time
and may vary on the scale of a soliton. The same perturbation
with a slowly varying potential arises in the soliton dynamics
studied in \cite{Holmer2011}. For KdV on prescribed backgrounds
and local $H^{-1}$ estimates for more general perturbations,
see \cite{IL2026,Laurens2023}. Here the time independence of
$B$ allows us to remove the variable coefficient from the
left-hand side.

For $-3/4\le s<0$, set $B=\epsilon m_1\sigma$ and $w=u+B$.
Since $u^2+2Bu=w^2-B^2$, between jumps
\[
 w_t+w_{xxx}+ww_x=f,\qquad f=B'''+BB'.
\]
For $-3/4\leq s\leq0$ and $B\in H^{s+3/2}\cap W^{1,\infty}$,
\[
 \|f\|_{H^{s-3/2}}
 \leq C_s\bigl(\|B\|_{H^{s+3/2}}+\|B\|_\infty\|B\|_2\bigr),
 \qquad B\in H^2\ \Longrightarrow\ f\in H^{-1}.
\]
At a jump,
\[
 w(t_j)=T_{\epsilon z_j}\bigl(w(t_j-)-B\bigr)+B.
\]

For forced KdV, Bona and Zhang
\cite[Theorems 3.3--3.4]{BonaZhang1996} proved local
well-posedness for $s>-5/8$ with the forcing measured in
Fourier restriction spaces. Since $f$ is independent of time,
we can integrate the linear forcing term explicitly. Together with
the bilinear estimate of \cite{Guo2009}, this allows us to treat
$f\in H^{s-3/2}$ down to $s=-3/4$.

\begin{lemma}[Local well-posedness for the forced equation]\label{forcedlocal}
Let $-3/4\leq s\leq0$ and let $f\in H^{s-3/2}$ be real and
independent of time. For each $R>0$ there exists $T_R>0$ such that,
for real $w_0\in H^s$ with $\|w_0\|_{H^s}+\|f\|_{H^{s-3/2}}\leq R$,
the Cauchy problem
\[
 w_t+w_{xxx}+ww_x=f,\qquad w(0)=w_0,
\]
has a solution $w\in C([-T_R,T_R];H^s)\cap L^2_{\rm loc}([-T_R,T_R]\times\mathbb R)$.
The classical solution map for smooth Sobolev data and forcing extends
uniquely by continuity in $H^s\times H^{s-3/2}$. For
$\|w_{0,i}\|_{H^s}+\|f_i\|_{H^{s-3/2}}\leq R$, $i=1,2$, and every bounded
interval $J\subset\mathbb R$,
\begin{align*}
 &\|w_1-w_2\|_{C([-T_R,T_R];H^s)}
 +\|w_1-w_2\|_{L^2([-T_R,T_R]\times J)}\\
 &\qquad\leq C_{R,J}\left(\|w_{0,1}-w_{0,2}\|_{H^s}
 +\|f_1-f_2\|_{H^{s-3/2}}\right).
\end{align*}
\end{lemma}
\begin{proof}
Let $\chi\in C_c^\infty(\mathbb R)$ be the time cutoff in
\cite{Guo2009}, with $\chi=1$ on $[-1,1]$. With the dyadic frequency
projections $P_k$ and modulation cutoffs $\eta_j$ of that reference, set
\[
 \|v\|_{X_k}=\sum_{j\geq0}2^{j/2}
 \|\eta_j(\tau-\xi^3)\widehat v(\tau,\xi)\|_{L^2_{\tau,\xi}},
 \qquad k\geq1,
\]
for functions supported at spatial frequency $2^k$, and
\[
 \|v\|_{\bar F^s}^2=\|P_0v\|_{L_x^2L_t^\infty}^2
       +\sum_{k\geq1}2^{2sk}\|P_kv\|_{X_k}^2.
\]
By \cite[Propositions 4.1--4.2]{Guo2009}, for $-3/4\leq s\leq0$, we have
\begin{align}
 \|\chi S(t)w_0\|_{\bar F^s}&\leq C_s\|w_0\|_{H^s},\nonumber\\
 \|\mathcal B(v,w)\|_{\bar F^s}
 &\leq C_s\big(\|v\|_{\bar F^s}\|w\|_{\bar F^{-3/4}}
       +\|v\|_{\bar F^{-3/4}}\|w\|_{\bar F^s}\big),
 \label{guo-bilin}
\end{align}
where
\[
 \mathcal B(v,w)(t)=\chi(t/4)\int_0^tS(t-r)
 \partial_x\big(\chi(r)^2v(r)w(r)\big)\,dr.
\]
Set $W_f(t)=\chi(t/4)\int_0^tS(t-r)f\,dr$. Then
\[
 \mathcal F_x W_f(t,\xi)
 =\chi(t/4)\frac{e^{it\xi^3}-1}{i\xi^3}\widehat f(\xi).
\]
With $\chi_4(t)=\chi(t/4)$, for $k\geq1$,
\begin{align*}
 \mathcal F_{t,x}(P_kW_f)(\tau,\xi)
 &=\frac{\widehat{P_kf}(\xi)}{i\xi^3}
   \big[\widehat{\chi_4}(\tau-\xi^3)-\widehat{\chi_4}(\tau)\big],\\
 \|\chi_4 S(t)P_k|D_x|^{-3} f\|_{X_k}
 &\leq C2^{-3k}\|P_k f\|_2,\\
 \|\chi_4 P_k|D_x|^{-3} f\|_{X_k}
 &\leq C2^{-3k}2^{3k/2}\|P_k f\|_2.
\end{align*}
For the stationary term, each unweighted block is bounded by
$C2^{-3k}\|P_kf\|_2$. Summing $2^{j/2}$ up to $j=3k+C$ costs $O(2^{3k/2})$.
For larger $j$, $|\tau|\gtrsim2^j$ and rapid decay of
$\widehat{\chi_4}$ gives a summable tail. At low frequencies,
\[
 \|P_0W_f\|_{L_x^2L_t^\infty}
 \leq C\|P_0W_f\|_{H_t^1L_x^2}\leq C\|P_0f\|_2.
\]
Summing in $k$ gives
\begin{equation}\label{forcing-est}
 \|W_f\|_{\bar F^s}^2
 \leq C_s\left(\|P_0f\|_2^2
 +\sum_{k\geq1}2^{2(s-3/2)k}\|P_kf\|_2^2\right)
 \leq C_s\|f\|_{H^{s-3/2}}^2.
\end{equation}

For $0<\rho\le1$, the scaling
\[
 w_\rho(t,x)=\rho^2w(\rho^3t,\rho x),
 \qquad f_\rho(x)=\rho^5f(\rho x)
\]
gives
\[
 \|w_\rho(0)\|_{H^s}\leq\rho^{3/2+s}\|w_0\|_{H^s},
 \qquad
 \|f_\rho\|_{H^{s-3/2}}
 \leq\rho^{3+s}\|f\|_{H^{s-3/2}}.
\]
Choose $r,\rho\in(0,1]$ so that
\[
 4C_sr<1,\qquad
 C_s(\rho^{3/2+s}+\rho^{3+s})R<r/2,
\]
and define
\[
 \Phi(v)=\chi S(t)w_\rho(0)+W_{f_\rho}-\tfrac12\mathcal B(v,v).
\]
By \eqref{guo-bilin} and \eqref{forcing-est}, on the radius-$r$ ball of
$\bar F^s$ we have $\|\Phi(v)\|_{\bar F^s}\le r/2+C_sr^2$ and
$\operatorname{Lip}(\Phi)\le 2C_sr$. The fixed points for two data sets satisfy
\begin{align*}
 (1-2C_sr)\|v_1-v_2\|_{\bar F^s}
 &\le C_s\big(\|w_{\rho,1}(0)-w_{\rho,2}(0)\|_{H^s}\\
 &\hspace{20mm}+\|f_{\rho,1}-f_{\rho,2}\|_{H^{s-3/2}}\big).
\end{align*}
For smooth Sobolev data, differentiating the iterates $v_{n+1}=\Phi(v_n)$ gives
\begin{align*}
 \|\partial_x^jv_{n+1}\|_{\bar F^s}
 &\leq C_s(\|\partial_x^jw_\rho(0)\|_{H^s}
             +\|\partial_x^jf_\rho\|_{H^{s-3/2}})\\
 &\quad+2C_sr\|\partial_x^jv_n\|_{\bar F^s}
 +C_{j,s}\sum_{\ell=1}^{j-1}
     \|\partial_x^\ell v_n\|_{\bar F^s}
     \|\partial_x^{j-\ell}v_n\|_{\bar F^s}.
\end{align*}
Since $2C_sr<1$ is independent of $j$, induction bounds each derivative
uniformly in $n$. The smooth iterates converge in $L_t^\infty H^s$ by
the first estimate below, hence in $C([-1,1];H^m)$ for every $m\ge s$
by interpolation. The limit is the classical solution by the $L^2$
energy estimate for differences.

Indeed, in Lemma~\ref{airy-smooth}, Cauchy--Schwarz on each modulation
block costs $2^{j/2}$, while smoothing at $|\xi|\sim 2^k$ gains $2^{-k}$.
Thus
\begin{align*}
 \|v\|_{L_t^\infty H_x^s}&\leq C\|v\|_{\bar F^s},\\
 \|v\|_{L^2([-1,1]\times J)}&\leq C\|P_0v\|_{L_x^2L_t^\infty}
 +C|J|^{1/2}\sum_{k\geq1}2^{-k}\|P_kv\|_{X_k}\\
 &\leq C_{s,J}\|v\|_{\bar F^s}.
\end{align*}
Here $\sum_{k\ge1}2^{-2(1+s)k}<\infty$ even at $s=-3/4$.
Thus smooth approximations converge in $C([-1,1];H^s)$ and locally in
$L^2_{t,x}$. Their squares converge locally in $L^1_{t,x}$, giving the
equation in distributions. The difference estimate and density give
the unique continuous extension. Rescaling gives $T_R=\rho^3$.
\end{proof}

\subsection{Estimates for the Marcus flow}
The Jacobian formula in Section~\ref{marcus} gives the $L^2$
bound for $T_a$. We obtain higher regularity by a commutator
estimate and negative regularity by duality and interpolation.

\begin{lemma}[Bounds for the transport group]\label{flowbounds}
Let $\sigma\in W^{1,\infty}$ be real. Then $(T_a)_{a\in\mathbb R}$ is a
strongly continuous group on $L^2$, and
\begin{equation}\label{flowL2}
 \|T_a v\|_2^2\leq e^{|a|\|\sigma'\|_\infty}\|v\|_2^2.
\end{equation}
If $s>1/2$ and $\sigma\in H^{s+1}$, it is strongly continuous on $H^s$, with
\begin{equation}\label{flowHs}
 \|T_a v\|_{H^s}\leq e^{C_s|a|\|\sigma\|_{H^{s+1}}}\|v\|_{H^s}.
\end{equation}
At each of these indices, if $v,Av\in H^s$, then
\[
 T_av-v=\int_0^aT_bAv\,db\quad\text{in }H^s.
\]
If $\sigma_n\to\sigma$ in $H^2$, then their transport groups satisfy
\begin{equation}\label{flowcoeff}
 \sup_{|a|\leq A_0}\|(T_a^{(n)}-T_a)v\|_{H^1}\longrightarrow0,
 \qquad v\in H^1,\quad A_0<\infty.
\end{equation}
For $\sigma,f\in H^2$ and $f_y=f(\cdot-y)$,
\begin{equation}\label{flowQ}
 \sup_y\|T_af_y-f_y\|_{H^1}\leq C|a|e^{C|a|},\qquad
 \frac{T_af_y-f_y}{a}\longrightarrow Af_y\quad\text{in }H^1
 \quad(a\to0).
\end{equation}
The constant depends on $\|\sigma\|_{H^2}$ and $\|f\|_{H^2}$. The limit
holds for each $y\in\mathbb R$.
\end{lemma}
\begin{proof}
Let $\ell=\|\sigma'\|_\infty$. The change of variables $y=X_a(x)$ yields
\[
 \|T_av\|_2^2=\int |v(y)|^2J_a(X_{-a}(y))\,dy
 \leq e^{|a|\ell}\|v\|_2^2.
\]
Strong continuity follows first for $v\in C_c^\infty$ and then by density.
For smooth $v(a)=T_av_0$ and $\sigma$, the commutator bound in the proof of Lemma~\ref{linearB} gives
\begin{align*}
 \tfrac12\frac{d}{da}\|v\|_{H^s}^2
 &=-\tfrac12\int\sigma'|\Lambda^sv|^2
       +(\Lambda^sv,[\Lambda^s\partial_x,\sigma]v),\\
 \left|\tfrac12\frac{d}{da}\|v\|_{H^s}^2\right|
 &\leq C_s\|\sigma\|_{H^{s+1}}\|v\|_{H^s}^2.
\end{align*}
Gronwall's inequality in both time directions gives \eqref{flowHs}.
Approximate $\sigma$ in $H^{s+1}$ and $v_0$ in $H^s$. The characteristic
formulas converge in $L^2$, so weak lower semicontinuity gives the same
bound for the exact map. Moreover,
\[
 T_av\rightharpoonup v\text{ in }H^s,\qquad
 \limsup_{a\to0}\|T_av\|_{H^s}\leq\|v\|_{H^s}.
\]
Thus $T_a$ is strongly continuous at zero and hence everywhere.
For Lipschitz $\sigma$, differentiating the group law gives
$\sigma(x)J_{-a}(x)=\sigma(X_{-a}(x))$ a.e. For $\psi\in C_c^\infty$
and $Av\in H^s$ we obtain
\[
 \frac{d}{da}\langle v,\psi\circ X_{-a}\rangle
 =-\langle \sigma v,\partial_x(\psi\circ X_{-a})\rangle
 =\langle Av,\psi\circ X_{-a}\rangle.
\]
Integrating in $a$ gives the generator identity in $H^s$ by strong continuity.
Since $\sup_y\|Af_y\|_{H^1}\leq C\|\sigma\|_{H^2}\|f\|_{H^2}$,
\eqref{flowQ} follows.

For \eqref{flowcoeff}, Sobolev embedding and the flow equations give
\[
 \sup_{|a|\leq A_0}
 \bigl(\|X_a^{(n)}-X_a\|_\infty+
       \|J_a^{(n)}-J_a\|_\infty\bigr)\longrightarrow0.
\]
The Jacobians are uniformly bounded above and away from zero.
By density of $C_c^\infty$ in $L^2$, $g\circ X_a^{(n)}\to g\circ X_a$
in $L^2$ uniformly for $|a|\le A_0$ for every $g\in L^2$.
In particular, $\sigma_n''\circ X_a^{(n)}\to\sigma''\circ X_a$ in
the same norm. By the Sobolev chain rule,
\[
 \partial_xJ_a^{(n)}
 =J_a^{(n)}\int_0^a
    \sigma_n''(X_r^{(n)})J_r^{(n)}\,dr.
\]
Consequently,
$\sup_{|a|\leq A_0}\|\partial_xJ_a^{(n)}-\partial_xJ_a\|_2\to0$.
For $v\in C_c^\infty$,
\[
 \partial_x(T_a^{(n)}v)
 =v'(X_a^{(n)})(J_a^{(n)})^2
     +v(X_a^{(n)})\partial_xJ_a^{(n)}.
\]
Thus \eqref{flowcoeff} follows by density and \eqref{flowHs}.
\end{proof}

\begin{lemma}[Transport in negative Sobolev spaces]\label{negtransport}
Let $\sigma\in W^{1,\infty}$ be real. For $-1\leq s\leq0$, the maps
$T_a$ extend to a strongly continuous group on $H^s$ satisfying
\[
 \|T_a\|_{H^s\to H^s}\leq e^{|a|\|\sigma'\|_\infty/2}.
\]
If $\sigma\in H^2$, the group is also strongly continuous on $H^s$ for
$0\leq s\leq1$.
If $\sigma_n\to\sigma$ uniformly and $\sup_n\|\sigma_n\|_{W^{1,\infty}}<\infty$, the
corresponding maps satisfy, for $-1\leq s<0$, $v\in H^s$ and $A_0<\infty$,
\[
 \sup_{|a|\leq A_0}\|(T_a^{(n)}-T_a)v\|_{H^s}\longrightarrow0.
\]
\end{lemma}
\begin{proof}
By change of variables, $T_a^*\phi=\phi\circ X_{-a}$ on $L^2$, and
\[
 \|\phi\circ X_{-a}\|_{H^1}^2
 =\int \big(|\phi(y)|^2J_a(y)+|\phi'(y)|^2/J_a(y)\big)dy
 \leq e^{|a|\|\sigma'\|_\infty}\|\phi\|_{H^1}^2.
\]
Duality, interpolation with \eqref{flowL2}, and density of $L^2$
give the bound and strong continuity for $-1\leq s\leq0$.
For $\sigma\in H^2$, interpolate between $L^2$ and $H^1$ and use
density of $H^1$.

For the coefficient approximations, Gronwall's inequality gives
\[
 \sup_{|a|\leq A_0}\|X_a^{(n)}-X_a\|_\infty
 \leq C_{A_0}\|\sigma_n-\sigma\|_\infty.
\]
For $v\in C_c^\infty$ and $\|\phi\|_{H^1}\leq1$,
\begin{align*}
 |\langle(T_a^{(n)}-T_a)v,\phi\rangle|
 &=|\langle v,\phi\circ X_{-a}^{(n)}-\phi\circ X_{-a}\rangle|\\
 &\leq C\|v\|_1\|X_{-a}^{(n)}-X_{-a}\|_\infty^{1/2}.
\end{align*}
This proves convergence in $H^{-1}$. Interpolation with the uniform
$L^2$ bound gives convergence for $-1<s<0$, since
$\|g\|_{H^s}\leq\|g\|_{H^{-1}}^{-s}\|g\|_2^{1+s}$.
The uniform bounds extend the result by density.
\end{proof}

\section{Perturbation determinants and global well-posedness}\label{s3}
We prove Theorems~\ref{th1} and~\ref{th2g} in this section. The
two uses of the determinant require different information about
a single jump. For continuation, a bound
proportional to $|a|$ on the change of the logarithmic determinant
suffices. Summing it along a path costs the total variation
$V_T$ in \eqref{path-variation}. For stability on longer intervals
we need the coefficient of $a$ itself and a quadratic bound on
the remainder, including at spectral zeros. We derive both
estimates from the same change of variables.

\subsection{Perturbation determinants under transport}

With $q=-u/6$, equation~\eqref{between} becomes
\[
 q_t=-q_{xxx}+6qq_x-\partial_x(Bq).
\]

For $\kappa>0$ write $R_\kappa=(-\partial_x^2+\kappa^2)^{-1}$,
\[
 \|q\|_{-1,\kappa}^2=\int\frac{|\widehat q(\xi)|^2}{\xi^2+4\kappa^2}\,d\xi,
 \qquad K_\kappa(q)=R_\kappa^{1/2}qR_\kappa^{1/2}.
\]
We write $\mathfrak S_p$ for the Schatten class of order $p$ and
$\|\cdot\|$ for the operator norm. For real $q\in H^{-1}$, define
$K_\kappa(q)$ by its quadratic form on $L^2$ and set
$h_\kappa(q)=\|K_\kappa(q)\|_{\mathfrak S_2}$. As in \cite{KillipVisan2019,KVZ2018},
\begin{equation}\label{hsid4}
 \|K_\kappa(q)\|_{\mathfrak S_2}^2=\kappa^{-1}\|q\|_{-1,\kappa}^2,
 \qquad
 \alpha_\kappa(q)=\sum_{n\geq2}\frac{(-1)^n}{n}\operatorname{tr}(K_\kappa(q)^n),
\end{equation}
where the series defines $\alpha_\kappa$ for $h_\kappa(q)<1$.
For Schwartz $q$, the Fourier kernel gives
\[
 h_\kappa(q)^2=\int|\widehat q(\xi)|^2
 \left[\frac1{2\pi}\int
 \frac{d\eta}{(\eta^2+\kappa^2)((\eta+\xi)^2+\kappa^2)}\right]d\xi .
\]
The bracket equals $1/[\kappa(\xi^2+4\kappa^2)]$ by convolution
of the Poisson kernels, and density gives the formula on $H^{-1}$.
For $h=h_\kappa(q)<1$ the series defines the real logarithm
$\alpha_\kappa(q)=-\log\mathcal D_\kappa(q)$. For $h\le1/2$,
the spectral theorem and
\[
 x-\log(1+x)=x^2\int_0^1\frac{t}{1+tx}\,dt,
 \qquad \frac13\le\int_0^1\frac{t}{1+tx}\,dt\le1
 \quad(|x|\le1/2)
\]
give
\begin{equation}\label{comp4}
 c_*\|K_\kappa(q)\|_{\mathfrak S_2}^2\leq\alpha_\kappa(q)
 \leq C_*\|K_\kappa(q)\|_{\mathfrak S_2}^2
\end{equation}
with $c_*=1/3$ and $C_*=1$. The unforced KdV flow conserves
$\alpha_\kappa$ while $h_\kappa(q)<1$.

\begin{lemma}[Perturbation determinant under transport]\label{detcong}
Let $q\in H^{-1}$ and $\beta\in W^{1,\infty}$ be real. Let $Y_a$
be the flow of $\beta$ and $P_a$ the corresponding density transport,
defined on $H^{-1}$ by duality. Put $\ell=\|\beta'\|_\infty$.
If $\|K_\kappa(q)\|_{\mathfrak S_2}\leq1/4$ and
$|a|\ell\leq\log(4/3)$, then
\begin{equation}\label{detcomp4}
 |\alpha_\kappa(P_a q)-\alpha_\kappa(q)|
 \leq C|a|\ell\,\|K_\kappa(q)\|_{\mathfrak S_2}^2.
\end{equation}
In this range, $\|K_\kappa(P_aq)\|_{\mathfrak S_2}\leq1/3$, so the
series defining $\alpha_\kappa(P_aq)$ converges.
\end{lemma}
\begin{proof}
Let $C_a\phi=\phi\circ Y_{-a}$ and $Q_a=R_\kappa^{-1/2}C_aR_\kappa^{1/2}$ on $L^2$.
Set $\|\phi\|_{H^1_\kappa}^2=\|\phi'\|_2^2+\kappa^2\|\phi\|_2^2$. Changing variables
gives
\[
 \|C_a\phi\|_{H^1_\kappa}^2
 =\int\left[\kappa^2|\phi(y)|^2J_a(y)+\frac{|\phi'(y)|^2}{J_a(y)}\right]dy,
 \qquad J_a=\partial_yY_a.
\]
Since $e^{-|a|\ell}\leq J_a\leq e^{|a|\ell}$ almost everywhere, $Q_a$ and
$Q_a^{-1}=Q_{-a}$ have norm at most $e^{|a|\ell/2}$. In particular, $E_a=Q_aQ_a^*$ is
positive invertible and
\[
 e^{-|a|\ell}I\leq E_a\leq e^{|a|\ell}I,\qquad
 \|E_a-I\|\leq e^{|a|\ell}-1.
\]
Since
\[
 \langle P_aq,\psi\rangle=\langle q,C_a\psi\rangle,\qquad
 C_a(\phi\overline\psi)=(C_a\phi)\overline{C_a\psi},
\]
the quadratic forms satisfy
\begin{equation}\label{cong4}
 K_\kappa(P_aq)=Q_a^*K_\kappa(q)Q_a.
\end{equation}
Put $K=K_\kappa(q)$, $h=\|K\|_{\mathfrak S_2}$ and $d=|a|\ell$. Then
\[
 \|Q_a^*KQ_a\|_{\mathfrak S_2}\leq e^dh\leq1/3,
 \qquad \operatorname{tr}((Q_a^*KQ_a)^n)=\operatorname{tr}((KE_a)^n),\quad n\geq2.
\]
Using the telescoping identity and the Schatten ideal inequalities,
\begin{align*}
 (KE_a)^n-K^n&=\sum_{j=0}^{n-1}(KE_a)^jK(E_a-I)K^{n-1-j},\\
 |\operatorname{tr}((KE_a)^n-K^n)|
 &\leq n\|E_a-I\|e^{(n-1)d}h^2\|K\|^{n-2}.
\end{align*}
Therefore
\begin{align*}
 |\alpha_\kappa(P_aq)-\alpha_\kappa(q)|
 &\leq (e^d-1)e^dh^2\sum_{n\geq2}(e^d\|K\|)^{n-2}\\
 &\leq Cdh^2,
\end{align*}
which is \eqref{detcomp4}.
\end{proof}

Identity~\eqref{cong4} keeps the rough potential fixed while we
expand $E_a$ in the signed parameter $a$. At $\kappa=\beta_j$ the
target determinant vanishes, so its logarithm is undefined. Expanding
$\det{}_2$ itself gives a first variation even at such a zero. We
use the logarithm only in the large-$\kappa$ estimates.

\begin{proposition}[Second-order transport estimates]\label{transport-second}
Let $\sigma\in W^{2,\infty}(\mathbb R)$ and $q\in H^{-1}(\mathbb R)$
be real. For $\kappa>0$, write
\[
 K=K_\kappa(q),\quad h=\|K\|_{\mathfrak S_2},\quad
 F(L)=\det{}_2(I+L),\quad \mathcal D_\kappa(q)=F(K).
\]
For $f,g\in L^2$, put $\phi=R_\kappa^{1/2}f$ and $\psi=R_\kappa^{1/2}g$.
Define the bounded self-adjoint operator $\dot E_{\kappa}$ by
\begin{equation}\label{E1-form}
 \langle \dot E_{\kappa}f,g\rangle
 =\int_{\mathbb R}\sigma'
       \bigl(\kappa^2\phi\overline\psi-\phi'\overline{\psi'}\bigr)\,dx,
 \qquad
 \|\dot E_{\kappa}\|\le\|\sigma'\|_\infty.
\end{equation}
With $E_a=Q_aQ_a^*$ as in Lemma~\ref{detcong} for $\beta=\sigma$,
we have $\dot E_{\kappa}=\partial_aE_a|_{a=0}$ in operator norm. Set
\[
 \mathfrak d_\kappa(q)=DF(K_\kappa(q))
                  [K_\kappa(q)\dot E_{\kappa}].
\]
For every $R>0$, if $h\le R$ and $|a|\le1$, then
\begin{align}
 |\mathfrak d_\kappa(q)|&\le C_{\sigma,R}h^2,
 \label{D-first}\\
 |\mathcal D_\kappa(T_aq)-\mathcal D_\kappa(q)
                       -a\mathfrak d_\kappa(q)|
 &\le C_{\sigma,R}a^2h^2.
 \label{D-second}
\end{align}
Here $C_{\sigma,R}$ depends only on $\|\sigma\|_{W^{2,\infty}}$
and $R$, uniformly in $\kappa>0$.

If $h\le1/4$, set
\[
 \mathfrak a_\kappa(q)
 =\operatorname{tr}\!
   \left(K_\kappa(q)^2(I+K_\kappa(q))^{-1}\dot E_{\kappa}\right).
\]
There exist $a_\sigma\in(0,1]$ and $C_\sigma<\infty$, depending
only on $\|\sigma\|_{W^{2,\infty}}$, such that for $|a|\le a_\sigma$,
\begin{align}
 |\mathfrak a_\kappa(q)|&\le C_\sigma h^2,
 \label{alpha-first}\\
 |\alpha_\kappa(T_aq)-\alpha_\kappa(q)
                       -a\mathfrak a_\kappa(q)|
 &\le C_\sigma a^2h^2.
 \label{alpha-second}
\end{align}
On their respective domains the two coefficients are locally
Lipschitz in $q\in H^{-1}$, uniformly for $\kappa$ in compact
subsets of $(0,\infty)$. They depend continuously on $\sigma'$ in $L^\infty$.
\end{proposition}

\begin{proof}
The norm estimate in \eqref{E1-form} follows by Cauchy--Schwarz
and the isometry $R_\kappa^{1/2}:L^2\to H^1_\kappa$.
Let $Q_a$ and $E_a=Q_aQ_a^*$ be as in Lemma~\ref{detcong} with
$\beta=\sigma$, and set $\ell=\|\sigma'\|_\infty$. Since
$E_a^{-1}=Q_{-a}^*Q_{-a}$, the change of variables in that lemma
gives, for $\phi=R_\kappa^{1/2}f$,
\begin{equation}\label{Einverse-form}
 \langle E_a^{-1}f,f\rangle
 =\int_{\mathbb R}\left(\kappa^2|\phi|^2J_{-a}
                    +|\phi'|^2/J_{-a}\right)\,dx .
\end{equation}
The flow equation and $|X_{-r}(x)-x|\le |r|\|\sigma\|_\infty$ yield
\[
 \log J_{-a}=-\int_0^a\sigma'\circ X_{-r}\,dr,\qquad
 \|\log J_{-a}+a\sigma'\|_\infty
 \le \tfrac12a^2\|\sigma\|_\infty\|\sigma''\|_\infty .
\]
As $|\log J_{-a}|\le |a|\ell$, for $|a|\le1$ we obtain
\[
 \|J_{-a}-1+a\sigma'\|_\infty
 +\|1/J_{-a}-1-a\sigma'\|_\infty\le C_\sigma a^2.
\]
Using $\|\phi'\|_2^2+\kappa^2\|\phi\|_2^2=\|f\|_2^2$ in
\eqref{Einverse-form} and \eqref{E1-form}, we find
\[
 E_a^{-1}=I-a\dot E_{\kappa}+B_a,\qquad
 B_a=B_a^*,\quad \|B_a\|\le C_\sigma a^2 .
\]
Indeed, the quadratic form bound gives the operator norm for
self-adjoint $B_a$. By Lemma~\ref{detcong},
$\|E_a-I\|\le e^{|a|\ell}-1$. Multiplying the last identity on the
left by $E_a$ gives
\begin{equation}\label{Eexpand}
 E_a-I-a\dot E_{\kappa}
 =a(E_a-I)\dot E_{\kappa}-E_a B_a,\qquad
 \|E_a-I-a\dot E_{\kappa}\|\le C_\sigma a^2 .
\end{equation}
All these bounds are uniform in $\kappa>0$.

By \eqref{cong4}, $K_\kappa(T_aq)=Q_a^*KQ_a$. The identity
$Q_a^*KQ_a=Q_a^*(KE_a)(Q_a^*)^{-1}$ and similarity invariance of
the regularized determinant give
\begin{equation}\label{Dcong-second}
 \mathcal D_\kappa(T_aq)=F(Q_a^*KQ_a)=F(KE_a).
\end{equation}
On the complex Hilbert--Schmidt class, $F$ is entire and
$|F(L)|\le\exp(\|L\|_{\mathfrak S_2}^2/2)$
\cite[Chapter~9]{SimonTrace5}. On $\|L\|_{\mathfrak S_2}<1$ put
\[
 \mathcal A(L)=\sum_{n\ge2}\frac{(-1)^n}{n}\operatorname{tr}(L^n).
\]
Since $|\operatorname{tr}(L^n)|\le\|L\|_{\mathfrak S_2}^2\|L\|^{n-2}$,
the series converges normally on every smaller ball and
$F(L)=\exp(-\mathcal A(L))$. In particular, $DF(0)=D\mathcal A(0)=0$.

Write $\Delta_a=K(E_a-I)$. By \eqref{Eexpand},
\[
 \|\Delta_a\|_{\mathfrak S_2}\le C_\sigma |a|h,\qquad
 \|\Delta_a-aK\dot E_{\kappa}\|_{\mathfrak S_2}\le C_\sigma a^2h .
\]
For $h\le R$ and $|a|\le1$, the segment $K+r\Delta_a$, $0\le r\le1$,
lies in the Hilbert--Schmidt ball of radius $e^\ell R$.
For $h\le1/4$ and $|a|\le a_\sigma:=\log(4/3)/(1+\|\sigma\|_{W^{2,\infty}})$, both
$KE_a$ and $Q_a^*KQ_a$ have Hilbert--Schmidt norm at most $1/3$.
Thus the segment lies in the ball of radius $1/3$ and
$\alpha_\kappa(T_aq)=\mathcal A(KE_a)$ by invariance of the traces of powers of order at least two.

Take $G=F$ in the first case and $G=\mathcal A$ in the second.
Cauchy's estimates on a larger ball give
$\|D^2G(L)\|\le C$ and hence $\|DG(L)\|\le C\|L\|_{\mathfrak S_2}$
on the respective balls. Taylor's formula yields
\begin{align*}
 |DG(K)[K\dot E_{\kappa}]|&\le C h^2,\\
 |G(KE_a)-G(K)-aDG(K)[K\dot E_{\kappa}]|
 &\le C\bigl(h\|\Delta_a-aK\dot E_{\kappa}\|_{\mathfrak S_2}
                      +\|\Delta_a\|_{\mathfrak S_2}^2\bigr)\\
 &\le C a^2 h^2 .
\end{align*}
For $G=F$ this proves \eqref{D-first}--\eqref{D-second}, including
at zeros of $\mathcal D_\kappa$. For $G=\mathcal A$, termwise
differentiation and cyclicity of the trace give
\[
 D\mathcal A(K)[K\dot E_{\kappa}]
 =\sum_{n\ge2}(-1)^n\operatorname{tr}(K^n\dot E_{\kappa})
 =\operatorname{tr}\bigl(K^2(I+K)^{-1}\dot E_{\kappa}\bigr).
\]
The operator series converges in trace norm since $\|K^n\|_{\mathfrak S_1}\le h^2\|K\|^{n-2}$. This proves
\eqref{alpha-first}--\eqref{alpha-second}.

Finally, put $K_i=K_\kappa(q_i)$ and $h_i=\|K_i\|_{\mathfrak S_2}$.
On bounded balls for $F$ and balls of radius less than one for
$\mathcal A$, the derivative bounds imply
\[
 \big|DG(K_1)[K_1E]-DG(K_2)[K_2E]\big|
 \le C(h_1+h_2)\|K_1-K_2\|_{\mathfrak S_2}\|E\|.
\]
For $\kappa$ in a compact interval $I\subset(0,\infty)$,
\eqref{hsid4} gives
$\|K_1-K_2\|_{\mathfrak S_2}\le C_I\|q_1-q_2\|_{H^{-1}}$.
The asserted dependence on $\sigma'$ follows from \eqref{E1-form},
since $\|\dot E_{\kappa}^{(\sigma_1)}-\dot E_{\kappa}^{(\sigma_2)}\|
\le\|\sigma_1'-\sigma_2'\|_\infty$.
\end{proof}

The factor $h^2$ in \eqref{D-second} and \eqref{alpha-second} is
essential for the next step. By \eqref{hsid4} the integral of
$\kappa^{2s+2}h_\kappa(q)^2$ is finite for $q\in H^s$ and $-1<s<0$.
A remainder bounded only by $C a^2$ would give a divergent integral.

\begin{lemma}[Integrated negative Sobolev energies]
\label{weighted-det}
Let $-1<s<0$, $\kappa_0\ge1$, and
$\sigma\in W^{2,\infty}(\mathbb R)$ be real. On the real space
\[
 \mathcal U_s=\{q\in H^s:
       \|K_{\kappa_0}(q)\|_{\mathfrak S_2}<1/2\},
\]
define
\[
 \mathcal V_s(q)=\int_{\kappa_0}^{\infty}
                    \kappa^{2s+2}\alpha_\kappa(q)\,d\kappa,
 \qquad
 \mathfrak v_s(q)=\int_{\kappa_0}^{\infty}
                    \kappa^{2s+2}\mathfrak a_\kappa(q)\,d\kappa.
\]
Here $h_\kappa(q)=\|K_\kappa(q)\|_{\mathfrak S_2}$, and
$\mathfrak a_\kappa$ is extended to $h_\kappa(q)<1/2$ by the
same trace formula
$\operatorname{tr}(K_\kappa(q)^2(I+K_\kappa(q))^{-1}\dot E_{\kappa})$.
Both integrals are absolutely convergent. With
$\|q\|_{H^s_{\kappa_0}}^2
=\int(\kappa_0^2+\xi^2)^s|\widehat q(\xi)|^2\,d\xi$,
\begin{equation}\label{weighted-comp}
 \mathcal V_s(q)\asymp_s\|q\|_{H^s_{\kappa_0}}^2,
 \qquad
 |\mathfrak v_s(q)|\le C_\sigma\mathcal V_s(q).
\end{equation}
The functions $\mathcal V_s$ and $\mathfrak v_s$ are locally Lipschitz
in the $H^s$ topology. More precisely, for $p,q\in\mathcal U_s$,
\begin{align}
 &|\mathcal V_s(q)-\mathcal V_s(p)|
       +|\mathfrak v_s(q)-\mathfrak v_s(p)|\nonumber\\
 &\qquad\le C_{s,\sigma}
   \bigl(\|q\|_{H^s_{\kappa_0}}+\|p\|_{H^s_{\kappa_0}}\bigr)
                         \|q-p\|_{H^s_{\kappa_0}}.
 \label{weighted-lip}
\end{align}
Changing the transport coefficient from $\sigma_1$ to $\sigma_2$ gives
\[
 |\mathfrak v_s^{(\sigma_1)}(q)
          -\mathfrak v_s^{(\sigma_2)}(q)|
 \le C_s\|\sigma_1'-\sigma_2'\|_\infty
                         \|q\|_{H^s_{\kappa_0}}^2.
\]
If $\|K_{\kappa_0}(q)\|_{\mathfrak S_2}\le1/8$ and
$|a|\le a_\sigma$ as in Proposition~\ref{transport-second}, then
\begin{align}
 |\mathcal V_s(T_aq)-\mathcal V_s(q)|
 &\le C_\sigma|a|\mathcal V_s(q),\nonumber\\
 |\mathcal V_s(T_aq)-\mathcal V_s(q)
                       -a\mathfrak v_s(q)|
 &\le C_\sigma a^2\mathcal V_s(q).
 \label{weighted-taylor}
\end{align}
The constants in \eqref{weighted-taylor} are independent of $s$
and $\kappa_0$.
\end{lemma}

\begin{proof}
Write $h_\kappa(q)=\|K_\kappa(q)\|_{\mathfrak S_2}$.
The Hilbert--Schmidt identity shows that
$h_\kappa(q)\le h_{\kappa_0}(q)$ for $\kappa\ge\kappa_0$.
By Tonelli's theorem,
\begin{align*}
 \int_{\kappa_0}^\infty\kappa^{2s+2}h_\kappa(q)^2\,d\kappa
 &=\int_{\mathbb R}|\widehat q(\xi)|^2
       \int_{\kappa_0}^\infty
       \frac{\kappa^{2s+1}}{\xi^2+4\kappa^2}\,d\kappa\,d\xi\\
 &\asymp_s\int_{\mathbb R}
       (\kappa_0^2+\xi^2)^s|\widehat q(\xi)|^2\,d\xi.
\end{align*}
By \eqref{comp4} and
$|\mathfrak a_\kappa(q)|\le 2h_\kappa(q)^2\|\sigma'\|_\infty$,
both integrals converge absolutely and \eqref{weighted-comp} follows.

On the Hilbert--Schmidt ball of radius $1/2$, the logarithmic
series and its derivative give
\begin{align*}
 |\alpha_\kappa(q)-\alpha_\kappa(p)|
 &\le C\bigl(h_\kappa(q)+h_\kappa(p)\bigr)h_\kappa(q-p),\\
 |\mathfrak a_\kappa(q)-\mathfrak a_\kappa(p)|
 &\le C\|\sigma'\|_\infty
       \bigl(h_\kappa(q)+h_\kappa(p)\bigr)h_\kappa(q-p).
\end{align*}
For the second bound use
\[
 \mathfrak a_\kappa(q)
 =\operatorname{tr}
   \bigl(K_\kappa(q)^2(I+K_\kappa(q))^{-1}\dot E_{\kappa}\bigr)
\]
and the resolvent identity. Integrating and applying
Cauchy--Schwarz with weight $\kappa^{2s+2}$ proves
\eqref{weighted-lip}. The coefficient estimate follows from
\[
 \|\dot E_{\kappa}^{(\sigma_1)}-\dot E_{\kappa}^{(\sigma_2)}\|
 \le\|\sigma_1'-\sigma_2'\|_\infty.
\]
Integrating \eqref{alpha-first}--\eqref{alpha-second} gives
\eqref{weighted-taylor}.
\end{proof}

\subsection{A priori bounds and global continuation}
\begin{proposition}[Negative Sobolev estimates]\label{pathdet}
Let $u$ be a solution with smooth data and coefficient, satisfying
\eqref{between} between jumps and the Marcus jump relation. Put
$q=-u/6$ and let $V_T$ be given by \eqref{path-variation}.
There are absolute constants $C_0,C_1,C_2$ such that, with
\begin{equation}\label{kchoice4}
 \kappa_0=C_0e^{C_1V_T}(1+\|q(0)\|_{H^{-1}}^2),
\end{equation}
the following estimates hold.
\begin{enumerate}[(i)]
\item For every $\kappa\geq\kappa_0$,
\begin{equation}\label{pathdet4}
 \sup_{t\leq T}\|q(t)\|_{-1,\kappa}^2
 \leq C_2e^{C_1V_T}\|q(0)\|_{-1,\kappa}^2.
\end{equation}
\item For $-1\leq s<0$,
\begin{equation}\label{paths4}
 \sup_{t\leq T}\|u(t)\|_{H^s}^2
 \leq C_se^{C_1V_T}(1+\kappa_0)^{-2s}
       \|u_0\|_{H^s}^2.
\end{equation}
\item For $R\geq\kappa_0$,
\begin{equation}\label{tail4}
 \sup_{t\leq T}\int_{|\xi|\geq R}
 \frac{|\widehat u(t,\xi)|^2}{1+\xi^2}\,d\xi
 \leq Ce^{C_1V_T}
 \int_{\mathbb R}\frac{|\widehat u_0(\xi)|^2}{\xi^2+4R^2}\,d\xi.
\end{equation}
\end{enumerate}
The bounds are uniform for smooth approximations with bounded
$\|\sigma'\|_\infty$ and initial $H^{-1}$ norm. Estimates
\eqref{pathdet4} and \eqref{tail4} extend by approximation to
the solutions of Theorems~\ref{th1}(i) and~\ref{th2g}.
Estimate~\eqref{paths4} holds at each negative index for which
the corresponding solution map is defined.
\end{proposition}
\begin{proof}
Write $h_\kappa(q)=\|K_\kappa(q)\|_{\mathfrak S_2}$ and
$\ell=\|\sigma'\|_\infty$. As long as $h_\kappa\leq1/4$, conservation
of $\alpha_\kappa$ under KdV and Lemma~\ref{detcong} give
\begin{align*}
 \left|\frac{d}{dt}\alpha_\kappa(q(t))\right|
 &\leq C|\epsilon m_1|\ell\alpha_\kappa(q(t)),\\
 \left|\frac{d}{dr}\alpha_\kappa
       (T_{r\epsilon z_j}q(t_j-))\right|
 &\leq C|\epsilon z_j|\ell\alpha_\kappa
       (T_{r\epsilon z_j}q(t_j-)),\qquad 0\leq r\leq1.
\end{align*}
The KdV conservation identity extends from Schwartz functions to smooth
Sobolev functions by continuity of the derivative of $\alpha_\kappa$.
Gronwall's inequality, applied successively between jumps and along
each transport segment, yields
\[
 \alpha_\kappa(q)\leq e^{CV_T}\alpha_\kappa(q(0)).
\]
By \eqref{hsid4} and \eqref{comp4},
\[
 h_\kappa(q)^2
 \leq \frac{C_*}{c_*}e^{CV_T}h_\kappa(q(0))^2
 \leq \frac{C_*}{c_*\kappa}e^{CV_T}\|q(0)\|_{H^{-1}}^2
 \leq \frac1{64},\qquad \kappa\geq\kappa_0,
\]
after choosing $C_0,C_1$ in \eqref{kchoice4}. Continuity on each
deterministic interval and each transport segment prevents
$h_\kappa$ from reaching $1/4$. Multiplication by $\kappa$ proves
\eqref{pathdet4}.

For $-1<s<0$, integrate \eqref{pathdet4} against
$\kappa^{2s+1}\,d\kappa$ and use
\[
 \int_{\kappa_0}^\infty
 \frac{\kappa^{2s+1}}{\xi^2+4\kappa^2}\,d\kappa
 \asymp_s(\kappa_0^2+\xi^2)^s.
\]
The weight comparison
\[
 (1+\xi^2)^s\leq\kappa_0^{-2s}(\kappa_0^2+\xi^2)^s,
 \qquad \kappa_0\geq1,
\]
gives \eqref{paths4}. At $s=-1$, use \eqref{pathdet4} with
$\kappa=\kappa_0$. Finally, \eqref{tail4} follows from the choice
$\kappa=R$ and
\[
 \frac1{1+\xi^2}\leq\frac5{\xi^2+4R^2},
 \qquad |\xi|\geq R\geq1.
\]
\end{proof}

\begin{proposition}[Global solutions in negative Sobolev spaces]\label{forcedglobal}
Let $-3/4\leq s<0$, let $B\in H^{s+3/2}\cap W^{1,\infty}$ be real,
and let $u(a)=u_a\in H^s$ be real. Equation~\eqref{between} has a global solution
\[
 u\in C([a,\infty);H^s)
       \cap L^2_{\mathrm{loc}}([a,\infty)\times\mathbb R).
\]
For every $T>a$ and every bounded interval $J\subset\mathbb R$, the
classical solutions $u_n$ for smooth Sobolev pairs $(u_{a,n},B_n)$
with $B_n$ independent of time converge to $u$ in
$C([a,T];H^s)\cap L^2([a,T]\times J)$ whenever
\[
 u_{a,n}\to u_a\ \text{in }H^s,\qquad
 B_n\to B\ \text{in }H^{s+3/2},\qquad
 \sup_n\|B_n\|_{W^{1,\infty}}<\infty.
\]
For two such limits $u_1,u_2$, suppose that $R<\infty$ and
\[
 \|u_{a,i}\|_{H^s}+\|B_i\|_{H^{s+3/2}}
                  +\|B_i\|_{W^{1,\infty}}\leq R,\qquad i=1,2.
\]
Then
\begin{align*}
 &\|u_1-u_2\|_{C([a,T];H^s)}
       +\|u_1-u_2\|_{L^2([a,T]\times J)}\\
 &\qquad\leq C_{s,T-a,R,J}
       \bigl(\|u_{a,1}-u_{a,2}\|_{H^s}
                    +\|B_1-B_2\|_{H^{s+3/2}}\bigr).
\end{align*}
Estimates \eqref{pathdet4}--\eqref{tail4} hold on $[a,T]$ with initial
time $a$ and $V_T=(T-a)\|B'\|_\infty$.
\end{proposition}
\begin{proof}
First consider two smooth pairs $(u_{a,i},B_i)$ satisfying the bound
above. Proposition~\ref{det} gives global smooth solutions $u_i$.
Applying Proposition~\ref{pathdet} without jumps, with
$V_T^{(i)}=(T-a)\|B_i'\|_\infty$, gives
\[
 \sup_{a\leq t\leq T}\|u_i(t)\|_{H^s}\leq C_{s,T-a,R}.
\]
Set $w_i=u_i+B_i$ and $f_i=B_i^{(3)}+\frac12\partial_x(B_i^2)$. Then
\begin{align*}
 (w_i)_t+(w_i)_{xxx}+w_i(w_i)_x&=f_i,\\
 \|f_1-f_2\|_{H^{s-3/2}}
 &\leq C\big(\|B_1-B_2\|_{H^{s+3/2}}+\|B_1^2-B_2^2\|_2\big)\\
 &\leq C_R\|B_1-B_2\|_{H^{s+3/2}}.
\end{align*}
In particular,
\[
 \sup_{a\leq t\leq T}\|w_i(t)\|_{H^s}+\|f_i\|_{H^{s-3/2}}
 \leq C_{s,T-a,R}.
\]
By Lemma~\ref{forcedlocal} we may choose $h=h(s,T-a,R)>0$ so that
on each $I_k=[a+kh,(a+(k+1)h)\wedge T]$, $a+kh<T$,
\begin{align*}
 &\|w_1-w_2\|_{C(I_k;H^s)}+\|w_1-w_2\|_{L^2(I_k\times J)}\\
 &\qquad\leq C_{s,T-a,R,J}\big(\|w_1(a+kh)-w_2(a+kh)\|_{H^s}
                       +\|f_1-f_2\|_{H^{s-3/2}}\big).
\end{align*}
Iteration and $u_i=w_i-B_i$ give the asserted difference estimate
for smooth pairs.

Take $\phi_n(x)=n\phi(nx)$ with $\phi\in C_c^\infty$, $\phi\geq0$,
$\int\phi=1$. Then $B_n=\phi_n*B$ and $u_{a,n}=\phi_n*u_a$ satisfy
the convergence conditions and
\[
 \|B_n\|_{W^{1,\infty}}\leq\|B\|_{W^{1,\infty}},\qquad
 \|u_{a,n}\|_{H^{-1}}\leq\|u_a\|_{H^{-1}}.
\]
The difference estimate gives a limit $u$ in $C([a,T];H^s)$ and
in $L^2([a,T]\times J)$ for each $J$. On this cylinder,
\[
 u_n^2\to u^2,\qquad B_nu_n\to Bu\qquad\text{in }L^1.
\]
Thus $u$ solves \eqref{between}. Since $\|B_n'\|_\infty\leq
\|B'\|_\infty$, the same $\kappa_0$ in \eqref{kchoice4} works for
all $n$, and \eqref{pathdet4}--\eqref{tail4} pass to the limit.
Applying the smooth difference estimate to two mollified pairs and
passing to the limit proves the bound for general data. Comparing
any admissible smooth sequence with the mollified one proves
independence of the sequence. The limits on nested time intervals
agree by construction.
\end{proof}

\subsection{Construction of the global solution}\label{sec:global-sol}
\begin{proof}[Proof of Theorem~\ref{th1}]
\leavevmode\phantomsection\label{pf:th1}%
By (H) and the diffuseness of the time intensity, the event
$\Omega_0$ in \eqref{common-noise-event} has probability one.
Fix $\omega\in\Omega_0$.
Let $\Phi_B$ denote the flow of Proposition~\ref{forcedglobal} for
$s<0$ and of Proposition~\ref{det} for $s\geq0$. Starting from
$u(0)=u_0$, set
\begin{align*}
 u(t)&=\Phi_B(t-t_j)u(t_j),&&t_j\leq t<t_{j+1},\\
 u(t_{j+1})&=T_{\epsilon z_{j+1}}\Phi_B(t_{j+1}-t_j)u(t_j).
\end{align*}
We use this recursion on $\Omega_0$ simultaneously for all
$\epsilon\in\mathbb R$ and all admissible initial data. If there is
no next jump, the first line applies for all $t\geq t_j$.
Lemmas~\ref{flowbounds} and~\ref{negtransport} give boundedness
of each jump operator on $H^s$. For $0<s\leq1/2$ we interpolate
the $L^2$ and $H^1$ bounds. Since the number of jumps on $[0,T]$
is finite, the deterministic estimates imply
\[
 u\in D([0,T];H^s)\cap L^2_{\mathrm{loc}}([0,T]\times\mathbb R).
\]
The maps $(t,v)\mapsto\Phi_B(t)v$ and $(a,v)\mapsto T_av$ are
continuous. Thus $u(t)$ is a measurable function of the atoms in
$(0,t]\times\mathcal Z$. Integrating \eqref{between} on each interval
and summing the jumps gives the identity in Definition~\ref{def:solution}.

By deterministic uniqueness, two solutions driven by the same
$\mathcal N$ and agreeing at $t_j$ agree up to $t_{j+1}-$.
At a jump $t_{j+1}\leq T$,
\[
 \|(u_1-u_2)(t_{j+1})\|_{H^s}
 \leq\|T_{\epsilon z_{j+1}}\|_{H^s\to H^s}
      \|(u_1-u_2)(t_{j+1}-)\|_{H^s}.
\]
Induction gives pathwise uniqueness. For $s>1/2$ the same argument
applies to distributional solutions by Proposition~\ref{det}.
Continuity of each deterministic solution map in the uniform
$H^s$ norm and the jump bound give continuity in $d_{s,T}$.
For $s<0$, iteration of Proposition~\ref{forcedglobal} yields
\[
 d_{s,T}(u_1,u_2)\leq C_{T,\omega,R}\|u_{0,1}-u_{0,2}\|_{H^s},
 \qquad \|u_{0,i}\|_{H^s}\leq R.
\]
To obtain the a priori bounds for $s<0$, mollify $u_0$ and $\sigma$
as in the proof of Proposition~\ref{forcedglobal}. Then
\[
 u_{0,n}\to u_0\text{ in }H^s,\qquad
 \sigma_n\to\sigma\text{ in }H^{s+3/2}\cap L^\infty,\qquad
 \|\sigma_n'\|_\infty\leq\|\sigma'\|_\infty.
\]
Proposition~\ref{forcedglobal} and Lemma~\ref{negtransport} imply
$d_{s,T}(u_n,u)\to0$ by induction over the jumps. Since
$\|u_{0,n}\|_{H^{-1}}\leq\|u_0\|_{H^{-1}}$, the choice of $\kappa_0$
in \eqref{kchoice4} is uniform in $n$. Passing to the limit gives
\eqref{pathdet4}--\eqref{tail4}.
\end{proof}

\subsection{The \texorpdfstring{$H^{-1}$}{H(-1)} endpoint for zero signed first moment}\label{sec:endpoint}
\begin{proof}[Proof of Theorem~\ref{th2g}]
\leavevmode\phantomsection\label{pf:th2g}%
By \cite[Corollaries 5.2--5.3]{KillipVisan2019}, $\Phi_0$ extends
continuously to $H^{-1}$ and preserves $H^s$ for $-1\le s\le0$.
For $\omega\in\Omega_0$, $u_0\in H^{-1}$ and $\epsilon\in\mathbb R$,
define $u=u^\epsilon(\cdot;u_0)$ by \eqref{centered-recursion}
with the extended flow $\Phi_0$.
By Lemma~\ref{negtransport}, for $-1\leq s\leq0$,
\[
 \|u(t_{j+1})\|_{H^s}
 \leq e^{|\epsilon z_{j+1}|\|\sigma'\|_\infty/2}
 \|\Phi_0(t_{j+1}-t_j)u(t_j)\|_{H^s}.
\]
For $u_0\in H^s$ the finite recursion defines an adapted process in
$D([0,T];H^s)$. Take $u_{0,n}\in L^2$ converging to $u_0$ in $H^s$.
On each deterministic interval, continuity of $\Phi_0$ and
\cite[Proposition 7.2]{KillipVisan2019} give convergence in
$C_tH^s$ and locally in spacetime $L^2$. Applying the jump bound
at successive right endpoints yields
\[
 d_{s,T}(u_n,u)\longrightarrow0,\qquad
 u_n\longrightarrow u\quad\text{in }L^2_{\rm loc}([0,T]\times\mathbb R).
\]
In particular, on every compact spacetime set $K$,
\[
 \|u_n^2-u^2\|_{L^1(K)}\leq\|u_n-u\|_{L^2(K)}
 (\|u_n\|_{L^2(K)}+\|u\|_{L^2(K)})\longrightarrow0.
\]
We can now pass to the limit in \eqref{skdv-3}. Density of $L^2$
in $H^s$ gives uniqueness of the extension. For arbitrary convergent
$H^s$ data the same recursion gives continuity in $d_{s,T}$. If
$s<0$, Lemma~\ref{negtransport} also permits simultaneous mollification
of $\sigma$. We obtain \eqref{pathdet4}--\eqref{tail4} by passage
to the limit as in the proof of Theorem~\ref{th1}.

For sharpness, fix $T>0$ and $0<b<\min\{T,t_1\}$, with $t_1=\infty$
if there are no jumps. On $[0,b]$ the solution map coincides with
the KdV flow. For $\phi\in C_c^\infty((0,b)\times\mathbb R)$,
\[
 |\langle v,\phi\rangle|
 \leq\sup_{0\leq t\leq b}\|v(t)\|_{H^s}
                       \|\phi\|_{L^1(0,b;H^{-s})}.
\]
A continuous extension for $s<-1$ would give continuity of the
KdV flow on smooth data in the $H^s$ topology with values in
$\mathcal D'((0,b)\times\mathbb R)$, contrary to
\cite[Theorem~1.1]{Molinet2011}.
\end{proof}

The stability estimates below use several Sobolev indices.
We record that the constructions agree whenever the same initial
datum and coefficient are admissible at two indices.

\begin{proposition}[Consistency of the solution maps]
\label{flow-consistency}
Let $s_1\le s_2$ and let $u_0\in H^{s_2}$. For $i=1,2$, suppose the
hypotheses of Theorem~\ref{th1} or~\ref{th2g} hold at the Sobolev index
$s_i$, with the same $\epsilon$, $\sigma$ and Poisson random measure.
Denote by $u_i$ the solution constructed in $H^{s_i}$. Then, almost surely,
\[
 d_{s_1,T}(u_1,u_2)=0,\qquad T<\infty.
\]
In particular, when $m_1=0$, the solution of Theorem~\ref{th2g}
coincides with every solution supplied by Theorem~\ref{th1} for the
same initial data and coefficient.
\end{proposition}
\begin{proof}
Let $\Phi_i(t)$ be the deterministic solution map on $H^{s_i}$,
$i=1,2$, with $B=\epsilon m_1\sigma$. The deterministic maps satisfy
\begin{equation}\label{det-flow-consistency}
 \Phi_1(t)f=\Phi_2(t)f\quad\text{in }H^{s_1},
 \qquad f\in H^{s_2},\quad t\geq0.
\end{equation}
If $m_1=0$, approximate $f$ in $H^{s_2}$ by smooth Sobolev data $f_n$.
Use Proposition~\ref{det} at nonnegative indices and
\cite[Corollaries 5.2--5.3]{KillipVisan2019} at negative indices,
together with classical uniqueness for smooth data. This gives
\[
 \Phi_1(\cdot)f_n=\Phi_2(\cdot)f_n,\qquad
 \Phi_i(\cdot)f_n\longrightarrow\Phi_i(\cdot)f
 \quad\text{in }C([0,T];H^{s_i}),\quad i=1,2.
\]
The embedding $H^{s_2}\hookrightarrow H^{s_1}$ proves
\eqref{det-flow-consistency}.

If $m_1\ne0$, choose convolution approximations $f_n$ and $B_n$.
Let $v_n$ be the corresponding smooth solutions. For each negative
index $s_i$, Proposition~\ref{forcedglobal} gives
\[
 v_n\longrightarrow\Phi_i(\cdot)f
       \quad\text{in }C([0,T];H^{s_i}).
\]
For each nonnegative index $s_i$, the same convergence follows from
Proposition~\ref{det} and its coefficient-continuity argument. At
$s_i=0$, the coefficient approximation satisfies
\[
 B_n\to B\text{ in }L^2,\qquad
 B_n'\to B'\text{ a.e.},\qquad
 \|B_n'\|_\infty\leq\|B'\|_\infty.
\]
Thus both maps are limits of the same sequence in $C([0,T];H^{s_1})$,
which proves \eqref{det-flow-consistency}.

The operators $T_a$ at the two indices agree as distributional
operators. On each path with finitely many jumps in $[0,T]$,
\begin{align*}
 u_1(t_j)=u_2(t_j)
 &\ \Longrightarrow\ u_1(t)=u_2(t),
                  \quad t_j\leq t<t_{j+1},\\
 u_1(t_{j+1})-u_2(t_{j+1})
 &=T_{\epsilon z_{j+1}}
        [u_1(t_{j+1}-)-u_2(t_{j+1}-)]=0.
\end{align*}
Induction proves the assertion.
\end{proof}

\section{Spectral and orbital stability of multisolitons}\label{spectral-orbital}
We apply the signed expansion of Proposition~\ref{transport-second}
at two sets of spectral parameters. The endpoints $\gamma_j\pm r$
detect crossings of spectral windows. The points $\beta_j$ and
$\kappa_{\rm b}$ detect orbital proximity on a bounded set of potentials.

\subsection{Stability of selected negative eigenvalues}\label{sec:window-proof}
Theorem~\ref{specconf5} applies to general initial potentials in
\eqref{stability-data}, including point masses. We first establish the
spectral and probabilistic estimates needed for the proof.

\begin{example}\label{rough-data-example}
Let $u_0=6g\delta_0$ with $g>0$. Then $u_0\in H^{-3/4}$ and
$\mathcal H(-u_0/6)=-\partial_x^2-g\delta_0$ has one negative
eigenvalue, $-g^2/4$, with normalized eigenfunction
$\sqrt{g/2}\,e^{-g|x|/2}$. Estimate~\eqref{specconfbound5} applies
with $N=1$ and $\gamma_1=g/2$.
\end{example}

To relate the eigenvalue counts to the perturbation determinant,
we first extend the spectral parameter to the right half-plane.
Let $\mathbb H=\{\zeta\in\mathbb C:\Re \zeta>0\}$.
For $\zeta\in\mathbb H$, define
\[
 \widehat{R_{\zeta}^{1/2}f}(\xi)
      =(\xi^2+\zeta^2)^{-1/2}\widehat f(\xi),
 \qquad K_{\zeta}(q)=R_{\zeta}^{1/2}qR_{\zeta}^{1/2},
\]
using the square root that is positive for real $\zeta>0$.
For $\zeta\in\mathbb H$, $\xi^2+\zeta^2\notin(-\infty,0]$.
Hence these multipliers are analytic in $\zeta$. For each $k>0$,
\begin{equation}\label{complex-resolvent}
 K_{\zeta}(q)=S_{\zeta}K_k(q)S_{\zeta},\qquad
 \widehat{S_{\zeta}f}(\xi)
 =\frac{(\xi^2+k^2)^{1/2}}{(\xi^2+\zeta^2)^{1/2}}\widehat f(\xi),
 \qquad \sup_{\zeta\in E}\|S_{\zeta}\|<\infty
 \quad(E\Subset\mathbb H).
\end{equation}
Consequently,
\[
 \sup_{\zeta\in E}\|K_\zeta(q)\|_{\mathfrak S_2}
 \le C_{E,k}\|q\|_{H^{-1}},\qquad E\Subset\mathbb H.
\]
We write $\mathcal D_\zeta(q)=\det{}_2(I+K_\zeta(q))$.

\begin{lemma}[Schr\"odinger operators with $H^{-1}$ potentials]
\label{rough-spectrum}
Let $q\in H^{-1}(\mathbb R)$ be real. The form $\mathfrak h_q$
of Section~\ref{spectral-definition-section} is closed and bounded
below on $H^1(\mathbb R)$. Its associated self-adjoint operator
$\mathcal H(q)$ is bounded below and has
essential spectrum $[0,\infty)$. Its negative eigenvalues are simple
and can accumulate only at zero. The map $q\mapsto\mathcal H(q)$ is
continuous in the norm-resolvent sense on $H^{-1}$.
For $\kappa>0$,
\[
 \det{}_2(I+K_\kappa(q))=0
 \quad\Longleftrightarrow\quad
 -\kappa^2\in\sigma_{\rm p}(\mathcal H(q)).
\]
Every positive zero is simple. If $q:[a,b]\to H^{-1}$ is
continuous and $I\Subset(-\infty,0)$ is an open interval with
$\partial I\cap\sigma(\mathcal H(q(t)))=\varnothing$ for all $t$, then
\[
 \operatorname{rank}\mathbf1_I(\mathcal H(q(t)))
 =\operatorname{rank}\mathbf1_I(\mathcal H(q(a))),\qquad t\in[a,b].
\]
For every fixed such interval $I$, the eigenvalue-counting map
$q\mapsto\operatorname{rank}\mathbf1_I(\mathcal H(q))$ is Borel.
\end{lemma}

\begin{proof}
By \eqref{hsid4}, choose $k\ge1$ such that
$\|K_k(q)\|<1/2$. With $g=R_k^{-1/2}f$,
\[
 \mathfrak h_q[f,f]+k^2\|f\|_2^2
 =((I+K_k(q))g,g)\asymp\|f\|_{H^1_k}^2.
\]
Thus the form is closed and bounded below, with
\[
 (\mathcal H(q)+k^2)^{-1}
 =R_k^{1/2}(I+K_k(q))^{-1}R_k^{1/2}.
\]
Since $K_k(q)\in\mathfrak S_2$, the resolvent difference is compact.
Weyl's theorem gives $\sigma_{\rm ess}(\mathcal H(q))=[0,\infty)$.
On an $H^{-1}$ neighborhood of $q$, the same $k$ gives
\[
 \|K_k(v)-K_k(q)\|_{\mathfrak S_2}\le C_k\|v-q\|_{H^{-1}},
\]
so the resolvent formula proves norm-resolvent continuity.
The form factorization at $\kappa>0$ also gives
\[
 \ker(\mathcal H(q)+\kappa^2)
 =R_\kappa^{1/2}\ker(I+K_\kappa(q)),
\]
which is the required Birman--Schwinger equivalence.

For simplicity of the eigenvalues, set
$r=(1-\partial_x^2)^{-1}q\in H^1$ and $Q=-r'\in L^2$.
Then $q=Q'+r$.
An eigenfunction $f$ belongs to $H^1$. Its quasi-derivative
$f_1=f'-Qf$ belongs to $L^2$ and satisfies
\[
 \binom f{f_1}'=
 \begin{pmatrix}Q&1\\r-\mu-Q^2&-Q\end{pmatrix}
 \binom f{f_1}.
\]
For two eigenfunctions $f,g$ at $\mu$, the locally integrable
system above gives
\[
 (fg_1-f_1g)'=0,\qquad fg_1-f_1g\in L^1(\mathbb R).
\]
Thus the Wronskian vanishes. Uniqueness for the first-order system
implies linear dependence.

For an eigenvalue $-\beta^2$ with normalized eigenfunction $\psi$,
let $g=R_\beta^{-1/2}\psi$. Differentiation in the positive real
parameter gives
\[
 K_\beta(q)g=-g,\qquad
 K_\kappa'=-\kappa(R_\kappa K_\kappa+K_\kappa R_\kappa),\qquad
 (g,K_\beta'g)=2\beta\|\psi\|_2^2>0.
\]
Since the eigenvalue $-1$ is simple and its derivative is nonzero, $\beta$ is a simple
zero of $\mathcal D_\kappa(q)$.
Norm-resolvent continuity gives operator-norm continuity of the
spectral projection whenever the interval endpoints lie in the
resolvent set. Its finite rank is then constant along the path.
For Borel measurability, take $0\le f_n\in C_c(I)$ with
$f_n\uparrow\mathbf1_I$. For an orthonormal basis $(e_k)$,
\[
 \operatorname{rank}\mathbf1_I(\mathcal H(q))
 =\lim_{n\to\infty}\sum_{k=1}^\infty
       (f_n(\mathcal H(q))e_k,e_k),
\]
and each summand is continuous in $q$.
\end{proof}

\subsubsection{A scalar estimate for the stopped evolution}
We isolate the compensation argument so that the same estimate
applies to determinants, their logarithms and individual eigenvalues.
Write
\begin{equation}\label{tail-budget}
 \Psi(\epsilon)=\int_{\mathcal Z}\min\{|\epsilon z|^2,|\epsilon z|\}
                          \,\vartheta(dz),\qquad y_T=T\Psi(\epsilon).
\end{equation}
Under (H) this is finite, and $y_T\le x_T$ when $M_2<\infty$.

\begin{lemma}[Stopped scalar estimates]\label{lem:compensation}
Assume (H). Fix $0<a_0\le1$ and let
$E_\epsilon=\{z:|\epsilon z|>a_0\}$. Let $v$ be an adapted
c\`adl\`ag evolution with jumps $v(s)=T_{\epsilon z}v(s-)$
for $z\in E_\epsilon^c$ and no jumps for $z\in E_\epsilon$.
Let $\rho$ be a stopping time. Suppose the real functional $J$
obeys $dJ(v)=-\epsilon m_1 j(v)\,dt$ between jumps up to $\rho$,
in the absolutely continuous sense. Suppose $J$ is continuous, $j$ is Borel and the maps $(a,w)\mapsto T_aw$
are jointly measurable on the states considered. For each left
limit $w=v(s-)$, $0<s\le\rho$, suppose $J$ is defined along
$T_aw$, $|a|\le a_0$, and that a common constant $K$ satisfies
\begin{equation}\label{stopped-taylor}
 |j(w)|\le K,\qquad
 |J(T_aw)-J(w)|\le K|a|,\qquad
 |J(T_aw)-J(w)-a j(w)|\le K a^2 .
\end{equation}
Then
\begin{equation}\label{rough-mart}
 J(v(t\wedge\rho))-J(v(0))=M_t^J+B_t^J
\end{equation}
with a square-integrable martingale and a continuous drift satisfying
\begin{align}
 \mathbb E\sup_{t\le T}|M_t^J|^2\le C y_T,\qquad
 \sup_{t\le T}|B_t^J|&\le C y_T,\label{rough-mart-bound}\\
 \mathbb E\sup_{t\le T}|M_t^J|^4
      &\le C\bigl(y_T^2+T\Lambda_4(\epsilon)\bigr).
 \label{scalar-fourth}
\end{align}
Moreover,
\begin{equation}\label{scalar-omitted}
 \mathbb P\{\mathcal N((0,T]\times E_\epsilon)>0\}
 \le T\vartheta(E_\epsilon)
 \le\min\{a_0^{-2}y_T,a_0^{-4}T\Lambda_4(\epsilon)\}.
\end{equation}
Here $C$ depends only on $K,a_0$.
\end{lemma}

\begin{proof}
Set $g_s=j(v(s-))$ for $s\le\rho$, and
$G(s,z)=J(T_{\epsilon z}v(s-))-J(v(s-))$ for $s\le\rho$,
$z\in E_\epsilon^c$. Set both equal to zero off their respective
domains. These extensions are predictable because
$\mathbf1_{\{s\le\rho\}}$ is left continuous and adapted. In
particular the exit jump is included. Summing the increments gives
\eqref{rough-mart} with
\begin{align*}
 M_t^J&=\int_0^t\!\int_{\mathcal Z}
                 G(s,z)\,\widetilde{\mathcal N}(ds,dz),\\
 B_t^J&=\int_0^t\!\left[
    \int_{E_\epsilon^c}(G(s,z)-\epsilon z g_s)\,\vartheta(dz)
      -\epsilon g_s\int_{E_\epsilon}z\,\vartheta(dz)\right]ds .
\end{align*}
The final term in $B^J$ comes from retaining the full signed
moment between jumps. It would be lost by replacing $m_1$ with the
signed moment of the retained marks. With $x=|\epsilon z|$,
\[
 \int_{E_\epsilon^c}x^2\,d\vartheta\le\Psi(\epsilon),\qquad
 \int_{E_\epsilon}x\,d\vartheta\le a_0^{-1}\Psi(\epsilon).
\]
On $E_\epsilon$ we have $\min\{x^2,x\}\ge a_0^2$ and
$\min\{x^4,1\}\ge a_0^4$, proving \eqref{scalar-omitted}.
By \eqref{stopped-taylor}, $|B_t^J|\le C y_T$ for $t\le T$ and
$A_t=\int_0^t\int_{\mathcal Z}G^2\,d\vartheta\,ds\le K^2y_T$.
Doob's inequality and the Poisson isometry give \eqref{rough-mart-bound}.

Write $M=M^J$. The process $A$ is the predictable quadratic
variation of $M$. The product formula gives
\[
 M_t^2-A_t=\int_0^t\!\int_{\mathcal Z}
     (2M_{s-}G+G^2)\,\widetilde{\mathcal N}(ds,dz).
\]
The integrand is square integrable, since
\begin{align*}
 \mathbb E\int_0^T\!\!\int_{\mathcal Z}|2M_{s-}G+G^2|^2
                           \,\vartheta(dz)\,ds
 &\le 8\mathbb E\bigl[A_T\sup_{t\le T}|M_t|^2\bigr]
       +2K^4T\Lambda_4(\epsilon)\\
 &\le C\bigl(y_T^2+T\Lambda_4(\epsilon)\bigr).
\end{align*}
Apply Doob's inequality to $M^2-A$ and use
$\mathbb E\sup_{t\le T}|M_t|^4
 \le 2\mathbb E A_T^2+8\mathbb E|M_T^2-A_T|^2$.
This proves \eqref{scalar-fourth}.
\end{proof}

\subsubsection{Stopping the determinant and counting eigenvalues}\label{sec:count-proof}

\begin{proof}[Proof of Theorem~\ref{specconf5}]
\leavevmode\phantomsection\label{pf:specconf5}%
Put $q^\epsilon=-u^\epsilon/6$, $q_0=-u_0/6$ and
$h_\kappa(q)=\|K_\kappa(q)\|_{\mathfrak S_2}$.

\smallskip
\noindent\emph{Drift between jumps.}
For smooth KdV solutions, the conservation of
$\alpha_\kappa$ for sufficiently large real $\kappa$ gives
\[
 \mathcal D_\kappa(q(t))
 =e^{-\alpha_\kappa(q(t))}
 =e^{-\alpha_\kappa(q(a))}
 =\mathcal D_\kappa(q(a)).
\]
By \eqref{complex-resolvent}, $\zeta\mapsto\mathcal D_{\zeta}(q)$ is
analytic on $\mathbb H$. The identity theorem extends conservation
to every real $\kappa>0$.
Continuity in $H^{-1}$ and the smooth approximation of the KdV flow
in \cite{KillipVisan2019} give the same identity for $H^{-1}$ data.

For
\[
 (J,\mathfrak j)=(\mathcal D_\kappa,\mathfrak d_\kappa)
 \quad\text{or}\quad(\alpha_\kappa,\mathfrak a_\kappa),
\]
we first establish, on every interval $[a,b]$ between jumps,
\begin{equation}\label{rough-drift}
 J(q(t))-J(q(a))
 =-\epsilon m_1\int_a^t\mathfrak j(q(s))\,ds.
\end{equation}
For $J=\alpha_\kappa$, assume $h_\kappa(q)<1/4$ on the interval.
When $m_1=0$, the identity follows from KdV conservation and
continuity in $H^{-1}$.
When $m_1\ne0$, Proposition~\ref{forcedglobal} gives smooth
approximations satisfying
\[
 q_n\longrightarrow q\ \text{in }C([a,b];H^{-3/4}),\qquad
 \sigma_n\longrightarrow\sigma\ \text{in }H^{3/4},\qquad
 \|\sigma_n'-\sigma'\|_\infty\longrightarrow0.
\]
Take $\sigma_n$ to be spatial mollifications. The convergence in
$L^\infty$ follows from the Lipschitz continuity of $\sigma'$. For the logarithm,
$\sup_{[a,b]} h_\kappa(q_n)<1/4$ for all sufficiently large $n$.
With $A_n v=\partial_x(\sigma_n v)$, conservation for the unforced
flow and Proposition~\ref{transport-second} give
\[
 DJ(q_n)[-q_{n,xxx}+6q_nq_{n,x}]=0,\qquad
 DJ(q_n)[A_nq_n]=\mathfrak j^{(n)}(q_n).
\]
The second identity follows by differentiating
$J(T_r^{(n)}q_n)$ at $r=0$ for smooth $q_n$. Integration yields
\[
 J(q_n(t))-J(q_n(a))
 =-\epsilon m_1\int_a^t\mathfrak j^{(n)}(q_n(s))\,ds.
\]
The uniform convergence of the integrands follows from
Proposition~\ref{transport-second}. Passing to the limit gives
\eqref{rough-drift}.

\smallskip
\noindent\emph{Stopping in $H^{-1}$.}
Fix $\eta_{\rm s}=1/16$ and choose
$\kappa_0=C_0(1+\|q_0\|_{H^{-1}}^2)$ with an absolute
$C_0\ge1$ sufficiently large that
\[
 C_*h_{\kappa_0}(q_0)^2\le\tfrac14c_*\eta_{\rm s}^2,
\]
where $c_*,C_*$ are from \eqref{comp4}. Indeed,
\[
 h_\kappa(q_0)^2
 =\kappa^{-1}\|q_0\|_{-1,\kappa}^2
 \le\kappa^{-1}\|q_0\|_{H^{-1}}^2.
\]
Choose $0<a_0\leq\min\{1,a_\sigma\}$ with
$a_0\|\sigma'\|_\infty\leq\log(4/3)$. Put
$E_\epsilon=\{z:|\epsilon z|>a_0\}$. Let $\bar q$ be the solution
obtained by omitting the jumps in $E_\epsilon$ and retaining the
full drift $-\epsilon m_1A\bar q$. Set
\[
 \tau=\inf\{t\ge0:h_{\kappa_0}(\bar q(t))\ge\eta_{\rm s}\}.
\]
The process $h_{\kappa_0}(\bar q)$ is adapted and c\`adl\`ag.
Its first entrance time into $[\eta_{\rm s},\infty)$ is a stopping time by
the d\'ebut theorem. If $\tau<\infty$, right continuity gives
$h_{\kappa_0}(\bar q(\tau))\ge\eta_{\rm s}$.
For $0<s\le\tau$, Lemma~\ref{detcong} gives
\[
 h_{\kappa_0}(\bar q(s-))\le\eta_{\rm s},\qquad
 \sup_{|a|\le a_0}h_{\kappa_0}(T_a\bar q(s-))
 \le2\eta_{\rm s}=\tfrac18.
\]
Thus $h_{\kappa_0}(\bar q(t\wedge\tau))\le1/8$, including an
exit jump, and the logarithmic determinant is defined at every
stopped state. Moreover, \eqref{hsid4} gives
\begin{equation}\label{rough-stopping-ball}
 \|v\|_{H^{-1}}^2
 \le4\kappa_0^3h_{\kappa_0}(v)^2.
\end{equation}
Hence the stopped states and their transport segments lie in the
$H^{-1}$ ball of radius $R_0=\kappa_0^{3/2}$.

\smallskip
\noindent\emph{Compensation of the retained jumps.}
For $J=\alpha_{\kappa_0}$ or $J=\mathcal D_\kappa$ with $\kappa$
in a fixed compact subinterval of $(0,\infty)$,
Proposition~\ref{transport-second} gives \eqref{stopped-taylor}
with $j=\mathfrak j$ on the pre-jump states just described.
For $\alpha_{\kappa_0}$ the constant depends only on
$\|\sigma\|_{W^{2,\infty}}$. For the determinant it also depends
on the compact interval and $R_0$. By \eqref{rough-drift} we can
apply Lemma~\ref{lem:compensation} to $v=\bar q$ and $\rho=\tau$.
In the following estimates we use $y_T\le x_T$.

At an exit, \eqref{comp4} and the choice of $\kappa_0$ give
\[
 \alpha_{\kappa_0}(\bar q(\tau))
       -\alpha_{\kappa_0}(q_0)
 \ge\tfrac34c_*\eta_{\rm s}^2.
\]
Consequently, \eqref{rough-mart-bound} yields, for $x_T\le1$,
\begin{equation}\label{rough-exit}
 \mathbb P(\tau\le T)\le C(x_T+x_T^2)\le Cx_T.
\end{equation}
For $x_T>1$, the same bound follows from $\mathbb P(\tau\le T)\le1$.
Also,
\[
 \mathbb P\{\mathcal N((0,T]\times E_\epsilon)\ge1\}
 \le T\vartheta(E_\epsilon)\le a_0^{-2}x_T.
\]
On the complementary event, $q^\epsilon=\bar q$ on $[0,T]$.
If also $\tau>T$, \eqref{rough-stopping-ball} gives
\[
 \sup_{t\le T}\|u^\epsilon(t)\|_{H^{-1}}\le6R_0.
\]
This proves the first assertion in case (ii), with $R=6R_0$.
For $J=\alpha_{\kappa_0}$, Proposition~\ref{transport-second}
makes the probability constant uniform in $\kappa_0$. It depends
only on $\|\sigma\|_{W^{2,\infty}}$.

\smallskip
\noindent\emph{The $H^{-3/4}$ bound.}
In case (i), set $s=-3/4$ and use Lemma~\ref{weighted-det} with the same
$\kappa_0$. On an interval on which $h_{\kappa_0}(q)<1/4$,
\begin{equation}\label{weighted-drift}
 \mathcal V_s(q(t))-\mathcal V_s(q(a))
 =-\epsilon m_1\int_a^t\mathfrak v_s(q(r))\,dr.
\end{equation}
Integrate \eqref{rough-drift} in $\kappa$, using
$|\mathfrak a_\kappa(q)|\le C_\sigma h_\kappa(q)^2$ and
$q\in C(H^s)$. For rough data, pass to the limit by
\eqref{weighted-lip} and Lemma~\ref{weighted-det}.

Put
\[
 L=1+\mathcal V_s(q_0),\qquad
 \widehat q(t)=\bar q(t\wedge\tau),\qquad
 \tau_s=\inf\{t\ge0:\mathcal V_s(\widehat q(t))\ge2L\},\qquad
 \rho=\tau\wedge\tau_s.
\]
Since $h_{\kappa_0}(\widehat q)\le1/8$, the process
$\mathcal V_s(\widehat q)$ is defined, adapted and c\`adl\`ag.
For $t\le\rho$ and $|a|\le a_0$,
\[
 \mathcal V_s(\bar q(t-))\le2L,\qquad
 h_{\kappa_0}(T_a\bar q(t-))\le\tfrac18,\qquad
 \mathcal V_s(T_a\bar q(t-))\le C_\sigma L.
\]
Equations~\eqref{weighted-drift} and \eqref{weighted-taylor} verify
the hypotheses of Lemma~\ref{lem:compensation} for
$J=\mathcal V_s/L$ with a constant independent of $L$.
Multiplying \eqref{rough-mart} by $L$ gives
\[
 \mathcal V_s(\bar q(t\wedge\rho))-\mathcal V_s(q_0)=M_t^s+B_t^s,
 \quad
 \mathbb E\sup_{t\le T}|M_t^s|^2\le C_\sigma L^2x_T,\quad
 \sup_{t\le T}|B_t^s|\le C_\sigma Lx_T .
\]
Since $\widehat q$ is constant after $\tau$,
$\tau_s\le T$ implies $\tau_s\le\tau$ and
\[
 \mathcal V_s(\bar q(\tau_s))-\mathcal V_s(q_0)
 \ge2L-\mathcal V_s(q_0)\ge L.
\]
Doob's inequality and \eqref{rough-exit} imply
\[
 \mathbb P(\rho\le T)\le C_\sigma(x_T+x_T^2)
 \le C_\sigma x_T\quad(x_T\le1).
\]
For $x_T>1$ use $\mathbb P(\rho\le T)\le1$. On $\{\rho>T\}$,
\[
 \sup_{t\le T}\|\bar q(t)\|_{H^s}^2
 \le 2C_s\kappa_0^{-2s}L.
\]
Adding the probability of an omitted jump proves
\[
 \mathbb P\left(\sup_{t\le T}\|u^\epsilon(t)\|_{H^{-3/4}}
     >6(2C_s\kappa_0^{-2s}L)^{1/2}\right)
 \le \min\{1,C_\sigma\epsilon^2TM_2\}.
\]
Because $\mathcal V_s(q_0)\le C_s\|q_0\|_{H^s}^2$ and
$\kappa_0=C(1+\|q_0\|_{H^{-1}}^2)$, the radius depends only on
$\|u_0\|_{H^{-3/4}}$.

\smallskip
\noindent\emph{Control of the eigenvalue counts.}
For part (b), choose $0<r_*\le1$ so that
\[
 J_j=[\gamma_j-2r_*,\gamma_j+2r_*]\Subset(0,\infty)
\]
are disjoint and each contains only the zero $\gamma_j$ of
$\mathcal D_\kappa(q_0)$. The simplicity of these zeros gives $d>0$
such that
\begin{equation}\label{real-window-gap}
 \min_{\pm}|\mathcal D_{\gamma_j\pm r}(q_0)|\ge dr,
 \qquad 0<r\le r_*.
\end{equation}
Lemma~\ref{rough-spectrum} makes the eigenvalue counts Borel
functions of the potential. Composition with the adapted c\`adl\`ag
potential is progressive. Projecting the set of failures on
$[0,T]\times\Omega$ onto $\Omega$ gives an $\mathcal F_T$-measurable
event by the measurable projection theorem and completeness.

Fix $0<r\le r_*$ and put $\kappa_{j,\pm}=\gamma_j\pm r$.
For $x_T\le1$, the same estimates and a union bound give
\begin{align}
 &\mathbb P\left(
 \max_{j,\pm}\sup_{t\le T}
 |\mathcal D_{\kappa_{j,\pm}}(\bar q(t\wedge\tau))
          -\mathcal D_{\kappa_{j,\pm}}(q_0)|
       \ge dr/4\right)\nonumber\\
 &\hspace{35mm}\le Cx_T/r^2.\label{real-endpoint-bound}
\end{align}
Choose a constant $0<a_1\le a_0$ so small that $C a_1\le d/4$,
where $C$ is the uniform increment bound in \eqref{stopped-taylor}.
The event
\[
 G_r=\{|\epsilon z_j|\le a_1 r
             \text{ for every }t_j\le T\}
\]
satisfies
\begin{equation}\label{small-path-event}
 \mathbb P(G_r^c)
 \le T\vartheta\{|z|> a_1 r/|\epsilon|\}
 \le a_1^{-2}x_T/r^2.
\end{equation}
Let $\Omega_r$ be the intersection of
$\Omega_0\cap G_r\cap\{\tau>T\}$ with
\[
 \left\{\max_{j,\pm}\sup_{t\le T}
 |\mathcal D_{\kappa_{j,\pm}}(\bar q(t\wedge\tau))
       -\mathcal D_{\kappa_{j,\pm}}(q_0)|<dr/4\right\}.
\]
On $\Omega_r$, $\bar q=q^\epsilon$ and
$|\mathcal D_{\kappa_{j,\pm}}(q^\epsilon(t))|\geq3dr/4$ on $[0,T]$.
At each jump $t_k\leq T$ interpolate by
$T_{\theta\epsilon z_k}q^\epsilon(t_k-)$ for $0\leq\theta\leq1$.
By \eqref{stopped-taylor},
\[
 |\mathcal D_{\kappa_{j,\pm}}(T_{\theta\epsilon z_k}q^\epsilon(t_k-))|
 \geq 3dr/4-C|\epsilon z_k|\geq dr/2.
\]
Both endpoints of $I_j(r)$ therefore remain in the resolvent set
along the deterministic pieces and the inserted transport segments.
Along this continuous path in $H^{-1}$ the spectral projection
varies continuously in operator norm by Lemma~\ref{rough-spectrum}.
Its rank remains one, so the unique eigenvalue in $I_j(r)$ is
the branch issuing from $-\gamma_j^2$. In particular,
\[
 n_j(t,r)=n_j(0,r)=1,\qquad t\le T,\quad 1\le j\le N.
\]
This proves $\Omega_r\subset\mathcal E_{\mathrm{sp}}^\epsilon(T,r)$.
For $x_T\leq1$, \eqref{rough-exit}, \eqref{real-endpoint-bound}
and \eqref{small-path-event} give
\[
 \mathbb P\bigl((\mathcal E_{\mathrm{sp}}^\epsilon(T,r))^c\bigr)
 \leq\mathbb P(\Omega_r^c)\leq Cx_T/r^2.
\]
For $x_T>1$ take $C\geq1$ and use $r\leq1$. The convergence follows
from \eqref{specconfbound5}.
\end{proof}

\subsection{A finite determinant criterion for orbital stability}\label{sec:tests}
Theorem~\ref{specconf5} counts the selected eigenvalues but allows
additional bound states outside the selected windows. To exclude a nonvanishing contribution from an extra soliton or
from radiation, we proceed in two steps.
Lemma~\ref{orbital-det-compact} converts convergence of the
determinant as an analytic function into orbital convergence.
Theorem~\ref{orbital-finite-tests} then shows how $N+1$ scalar
tests force the required analytic convergence on bounded sets.
This order separates the loss of compactness under translations
from the use of the scattering formula.

In the potential variable $q=-u/6$, the target manifold is
\[
 \mathcal S_{\boldsymbol\beta}
       =-\tfrac16\mathcal M_{\boldsymbol\beta}.
\]
All potentials in $\mathcal S_{\boldsymbol\beta}$ have the same
determinant
\begin{equation}\label{target-det}
 D_{\boldsymbol\beta}(\zeta)
 =\prod_{j=1}^N\frac{\zeta-\beta_j}{\zeta+\beta_j}
                   \exp(2\beta_j/\zeta),\qquad \zeta\in\mathbb H.
\end{equation}
This formula follows from \cite[(2.12)]{KV2022}.
For real $\kappa>\max_j\beta_j$, put
\begin{equation}\label{target-alpha}
 A_{\boldsymbol\beta}(\kappa)
 =-\log D_{\boldsymbol\beta}(\kappa)
 =\sum_{j=1}^N
   \left[\log\frac{\kappa+\beta_j}{\kappa-\beta_j}
                         -\frac{2\beta_j}{\kappa}\right].
\end{equation}
Thus $A_{\boldsymbol\beta}(\kappa)=O_{\boldsymbol\beta}(\kappa^{-3})$.

In the notation of \cite{KV2022},
$\mathcal D_\zeta(q)=a_{\rm ren}(i\zeta;q)$. We follow the numbering
of arXiv:2009.06746v1 for the scattering identities, the profile
decomposition and the variational characterization
\cite[Theorem~1.4 and Propositions~3.1 and~4.1]{KV2022}.
As in \cite[Section~5]{KV2022}, the key step is to identify which
profiles carry the prescribed zeros. We do this at a finite stage of
the decomposition by estimating the operator norm of the remainder.

\begin{lemma}[Compactness at a multisoliton determinant]
\label{orbital-det-compact}
Let $(q_n)$ be a bounded sequence of real potentials in
$H^{-1}(\mathbb R)$.  If
\begin{equation}\label{orbital-det-convergence}
 \mathcal D_{\zeta}(q_n)\longrightarrow D_{\boldsymbol\beta}(\zeta)
 \quad\text{locally uniformly for }\zeta\in\mathbb H,
\end{equation}
then
\[
 \inf_{p\in\mathcal S_{\boldsymbol\beta}}
       \|q_n-p\|_{H^{-1}}\longrightarrow0.
\]
\end{lemma}

\begin{proof}
We prove convergence along a further subsequence of any given
subsequence. Let $R$ bound the sequence in $H^{-1}$. For every
sufficiently large fixed $\kappa$, \eqref{hsid4} gives
\[
 \sup_n\|K_\kappa(q_n)\|_{\mathfrak S_2}\le\tfrac14.
\]
The real logarithm in \eqref{orbital-det-convergence} gives
\begin{equation}\label{orbital-alpha-convergence}
 \alpha_\kappa(q_n)\longrightarrow
                          A_{\boldsymbol\beta}(\kappa).
\end{equation}
In particular, by \eqref{hsid4}--\eqref{comp4},
\begin{align*}
 \limsup_{n\to\infty}
 \int_{|\xi|>2\kappa}
       \frac{|\widehat q_n(\xi)|^2}{1+\xi^2}\,d\xi
 &\le 2\limsup_{n\to\infty}\|q_n\|_{-1,\kappa}^2\\
 &\le C\kappa A_{\boldsymbol\beta}(\kappa)
      =O_{\boldsymbol\beta}(\kappa^{-2}).
\end{align*}
Given a tolerance, first choose $\kappa$ large and then $n_0$ so that
the tail at $2\kappa$ is below that tolerance for every $n\ge n_0$.
Increasing the frequency cutoff takes care of $n<n_0$. Consequently,
\begin{equation}\label{orbital-equicont}
 \lim_{L\to\infty}\sup_n
 \int_{|\xi|>L}\frac{|\widehat q_n(\xi)|^2}{1+\xi^2}\,d\xi=0.
\end{equation}
This is equicontinuity under translations in $H^{-1}$, as required
by \cite[Proposition~4.1]{KV2022}.

Pass to a subsequence and let $J_*\in\{0,1,\ldots\}\cup\{\infty\}$
denote the number of nonzero profiles. For every finite
$0\leq J\leq J_*$, the decomposition has real profiles
$\phi^j\in H^{-1}$, shifts with $|x_n^i-x_n^j|\to\infty$ for
$i\ne j$, and a remainder $r_n^J$ such that
\[
 q_n=\sum_{j=1}^J\phi^j(\cdot-x_n^j)+r_n^J.
\]
For each such $J$ and sufficiently large fixed $\kappa$, the
decoupling in \cite[Proposition~4.1, (4.2)]{KV2022} gives
\begin{equation}\label{orbital-alpha-decoupling}
 \alpha_\kappa(q_n)
 -\sum_{j=1}^J\alpha_\kappa(\phi^j)
 -\alpha_\kappa(r_n^J)\longrightarrow0,
\end{equation}
and \cite[Proposition~4.1, (4.1)]{KV2022} gives, at a fixed sufficiently
large real parameter $k_0$,
\begin{equation}\label{orbital-small-remainder}
 \lim_{J\to J_*}\limsup_{n\to\infty}
       \|K_{k_0}(r_n^J)\|_{\mathfrak S_4}=0.
\end{equation}
Extraction of the $j$th profile in the proof of
\cite[Proposition~4.1]{KV2022} gives, with $r_n^0=q_n$,
\[
 \alpha_\kappa(r_n^{j-1})-\alpha_\kappa(\phi^j)
                         -\alpha_\kappa(r_n^j)\longrightarrow0
\]
by the trace decoupling and weak convergence in
\cite[(4.12) and (4.14)]{KV2022}. Indeed, for fixed $J$ the finitely
many profiles and remainder sequences are bounded in $H^{-1}$.
For sufficiently large $\kappa$, \eqref{hsid4} bounds their
Hilbert--Schmidt norms by $1/2$, so the trace series have uniformly
summable tails. Summing for $1\le j\le J$ gives
\eqref{orbital-alpha-decoupling}. Since $K_{k_0}(r_n^J)$ is self-adjoint,
$\operatorname{tr}(K_{k_0}(r_n^J)^4)=\|K_{k_0}(r_n^J)\|_{\mathfrak S_4}^4$.
Thus \eqref{orbital-small-remainder} follows from \cite[(4.1)]{KV2022},
with the terminal remainder used if $J_*<\infty$.

Take disjoint closed discs around $\beta_1,\ldots,\beta_N$,
contained in $\mathbb H$, and denote their union by $E$.  Analytic
resolvent conjugation gives
\[
 K_{\zeta}(r)=S_{\zeta}K_{k_0}(r)S_{\zeta},
 \qquad S_{\zeta}=R_{\zeta}^{1/2}R_{k_0}^{-1/2},
 \qquad \sup_{\zeta\in E}\|S_{\zeta}\|<\infty.
\]
By \eqref{orbital-small-remainder}, we may fix a finite $J$
such that, for all sufficiently large $n$,
\begin{equation}\label{orbital-residual-op}
 \sup_{\zeta\in E}\|K_{\zeta}(r_n^J)\|_{\rm op}<\tfrac12.
\end{equation}
For this fixed $J\ge0$, the sequence $(r_n^J)$ is bounded in
$H^{-1}$. Its determinants form a normal family since
\[
 |\mathcal D_\zeta(r_n^J)|
 \le\exp\!\left(\tfrac12\|K_\zeta(r_n^J)\|_{\mathfrak S_2}^2\right),
 \qquad
 \sup_n\sup_{\zeta\in E'}\|K_\zeta(r_n^J)\|_{\mathfrak S_2}<\infty
 \quad(E'\Subset\mathbb H).
\]
Along a further subsequence,
\[
 \mathcal D_\zeta(r_n^J)\longrightarrow F(\zeta)
 \quad\text{locally uniformly on }\mathbb H.
\]
Furthermore,
\eqref{orbital-residual-op} and the logarithmic series give
\[
 |\log\mathcal D_{\zeta}(r_n^J)|
 \le\sum_{m\ge2}\frac1m
       \|K_{\zeta}(r_n^J)\|_{\mathfrak S_2}^2
       \|K_{\zeta}(r_n^J)\|_{\rm op}^{m-2}
 \le C_{E,J},
\]
so $|\mathcal D_{\zeta}(r_n^J)|\ge e^{-C_{E,J}}$ on $E$.

Exponentiating \eqref{orbital-alpha-decoupling} and using
\eqref{orbital-alpha-convergence} proves, first on a large
real interval and then by the identity theorem on $\mathbb H$,
\begin{equation}\label{orbital-profile-factorization}
 D_{\boldsymbol\beta}(\zeta)
      =F(\zeta)\prod_{j=1}^J\mathcal D_{\zeta}(\phi^j).
\end{equation}
Since $F$ has no zeros on $E$ and each $\beta_m$ is a simple
zero of $D_{\boldsymbol\beta}$, we have $J\geq1$. The sets
\[
 B_j=\{\beta_m:\mathcal D_{\beta_m}(\phi^j)=0\},\qquad 1\le j\le J,
\]
are pairwise disjoint with union $\{\beta_1,\ldots,\beta_N\}$.

Choose a fixed real $\kappa$ large enough that all profiles and the
bounded remainder sequence lie in the domain of
\eqref{comp4}.  By \eqref{orbital-alpha-decoupling},
\eqref{orbital-alpha-convergence}, and positivity,
\[
 \sum_{j=1}^J\alpha_\kappa(\phi^j)
              \le A_{\boldsymbol\beta}(\kappa).
\]
On the other hand, \cite[Corollary 2.4]{KV2022}, applied to the
exact zeros in $B_j$, yields
\[
 \alpha_\kappa(\phi^j)
 \ge\sum_{\beta\in B_j}
       \left[\log\frac{\kappa+\beta}{\kappa-\beta}
                           -\frac{2\beta}{\kappa}\right].
\]
Summing over $j$ gives equality. Therefore
\[
 \alpha_\kappa(\phi^j)
 =\sum_{\beta\in B_j}
   \left[\log\frac{\kappa+\beta}{\kappa-\beta}
                      -\frac{2\beta}{\kappa}\right].
\]
Here we take $\kappa$ large enough also to exceed
$1+\max_{j\le J}\|\phi^j\|_{H^{-1}}^2$, as required by
\cite[Theorem~1.4]{KV2022}. By \eqref{comp4}, $B_j=\varnothing$
would imply $\phi^j=0$.
Hence every $B_j$ is nonempty, and \cite[Theorem~1.4]{KV2022}
identifies $\phi^j$ as a multisoliton with spectral parameters $B_j$.

The same equality and \eqref{orbital-alpha-decoupling} imply
$\alpha_\kappa(r_n^J)\to0$.  At this fixed $\kappa$,
\eqref{hsid4}--\eqref{comp4} imply
$r_n^J\to0$ in $H^{-1}$. Passing to a further subsequence and
relabeling the finitely many profiles, we may assume
$x_n^1<\cdots<x_n^J$ and $x_n^j-x_n^i\to+\infty$ for $i<j$.
By \cite[Proposition~3.1]{KV2022}, there are
$p_n\in\mathcal S_{\boldsymbol\beta}$ such that
\[
 \left\|p_n-\sum_{j=1}^J\phi^j(\cdot-x_n^j)\right\|_2\to0.
\]
Together with $r_n^J\to0$ in $H^{-1}$, this proves the claim.
\end{proof}

\begin{remark}
Under the hypotheses of Lemma~\ref{orbital-det-compact},
Hurwitz's theorem and the simplicity of the target zeros give
\[
 \mathcal D_{\beta_{j,n}}(q_n)=0,\qquad
 \beta_{j,n}>0,\qquad \beta_{j,n}\to\beta_j.
\]
Indeed, a small disc centered at $\beta_j$ contains exactly one
zero for large $n$, counted with multiplicity. The determinant
satisfies $\mathcal D_{\bar\zeta}(q_n)=\overline{\mathcal D_\zeta(q_n)}$
for real $q_n$, so this zero is real. The exact parameters
$\beta_j$ enter the limiting profiles through
\eqref{orbital-profile-factorization}.
\end{remark}

For a single prescribed accuracy, compactness and the identity
theorem already give a finite set of tests. This would suffice for
the fixed-tolerance probability estimate. The scattering formula
shows that the same $N+1$ points work at every
accuracy. The last part of the theorem proves optimality in this
class of observations.

\begin{theorem}[Optimal number of fixed real determinant evaluations]
\label{orbital-finite-tests}
Fix $0\le R<\infty$, distinct positive parameters $\boldsymbol\beta$
and $\kappa_{\rm b}>1+16R^2+2\max_j\beta_j$. For $a>0$, say that a finite set
$\mathcal K\subset(0,\infty)$ detects proximity to accuracy $a$ on the closed
radius-$R$ ball if there is an $\eta>0$ such that every real $q$
with $\|q\|_{H^{-1}}\le R$ satisfies
\begin{equation}\label{orbital-finite-criterion}
 \big|\mathcal D_\kappa(q)-D_{\boldsymbol\beta}(\kappa)\big|<\eta
 \ \text{for all }\kappa\in\mathcal K
 \quad\Longrightarrow\quad
 \inf_{p\in\mathcal S_{\boldsymbol\beta}}\|q-p\|_{H^{-1}}<a .
\end{equation}
\begin{compactenum}[(i)]
 \item For each $a>0$, the set
 $\{\kappa_{\rm b}+1/\ell:1\le\ell\le L\}$ detects proximity to accuracy $a$
 for some finite $L=L(R,a,\boldsymbol\beta,\kappa_{\rm b})$.
 \item The set $\{\beta_1,\ldots,\beta_N,\kappa_{\rm b}\}$ detects proximity
 to every accuracy $a>0$.
 \item Suppose $p_*\in\mathcal S_{\boldsymbol\beta}$ and
 $\|p_*\|_{H^{-1}}<R$. For every fixed set $\mathcal K$ of at most
 $N$ positive real points there exist exact $(N+1)$-soliton potentials
 $q$ arbitrarily close to $p_*$ in the ball such that
 \[
  \mathcal D_\kappa(q)=D_{\boldsymbol\beta}(\kappa)
      \quad(\kappa\in\mathcal K),\qquad
  \inf_{p\in\mathcal S_{\boldsymbol\beta}}\|q-p\|_{H^{-1}}>0.
 \]
 Thus no such set detects proximity to every accuracy.
\end{compactenum}
\end{theorem}

\begin{proof}
Choose $R_*>R$ such that $\kappa_{\rm b}>1+16R_*^2$.
By \eqref{complex-resolvent} and the bounds on $F$
and $DF$ in the proof of Proposition~\ref{transport-second}, for
$\|v\|_{H^{-1}},\|w\|_{H^{-1}}\le R_*$ and $E\Subset\mathbb H$,
\[
 \sup_{\zeta\in E}|\mathcal D_\zeta(v)|\le e^{C_E R_*^2},\qquad
 \sup_{\zeta\in E}|\mathcal D_\zeta(v)-\mathcal D_\zeta(w)|
 \le C_{E,R_*}\|v-w\|_{H^{-1}}.
\]
Thus the determinants form a normal family. Write
$d(q)=\inf_{p\in\mathcal S_{\boldsymbol\beta}}\|q-p\|_{H^{-1}}$.

\smallskip
\noindent\emph{Tests depending on the accuracy.}
Fix $a>0$. If (i) fails, take $q_n$ in the radius-$R$ ball with $d(q_n)\ge a$
and test errors less than $1/n$ for $L=n$. A subsequential locally
uniform limit agrees with $D_{\boldsymbol\beta}$ at each
$\kappa_{\rm b}+1/\ell$. These points accumulate at
$\kappa_{\rm b}\in\mathbb H$, so the identity theorem and
Lemma~\ref{orbital-det-compact} contradict $d(q_n)\ge a$.

\smallskip
\noindent\emph{A common set of test points.}
If (ii) fails for some $a>0$, take $q_n$ in the same ball with $d(q_n)\ge a$ and
the $N+1$ errors tending to zero. Choose real Schwartz functions
$f_n$ with $\|f_n-q_n\|_{H^{-1}}<\min\{1/n,R_*-R\}$. Then
$d(f_n)\ge a-1/n$ and the errors for $f_n$ still tend to zero.
After passing to a subsequence,
\[
 \mathcal D_\zeta(f_n)\longrightarrow D_\infty(\zeta)
 \quad\text{locally uniformly on }\mathbb H,\qquad
 D_\infty(\beta_j)=0,\quad
 D_\infty(\kappa_{\rm b})=D_{\boldsymbol\beta}(\kappa_{\rm b})>0.
\]
Since $D_\infty\not\equiv0$, choose pairwise disjoint closed discs in
$\mathbb H$ about the $\beta_j$, with $D_\infty$ nonzero on their boundaries
and no other zeros of $D_\infty$ inside. By Rouch\'e's theorem,
for large $n$ the two functions $\mathcal D_\zeta(f_n)$ and $D_\infty$
have the same number of zeros in each disc, counted with multiplicity.
Choose a zero $\beta_{j,n}$ of $\mathcal D_\zeta(f_n)$ in the $j$th
disc. Every limit point in that disc is a zero of $D_\infty$,
so $\beta_{j,n}\to\beta_j$.

For real Schwartz $f_n$, \cite[(1.8) and Proposition~2.2]{KV2022}
give
\[
 \mathcal D_\zeta(f_n)
 =a(i\zeta;f_n)\exp\left(-\frac{1}{2\zeta}\int_{\mathbb R} f_n(x)\,dx\right).
\]
The zeros of $a(k;f_n)$ in the upper half-plane are simple and
purely imaginary. Thus all zeros of $\mathcal D_\zeta(f_n)$ in
$\mathbb H$ are simple and positive real.
Let $\mathcal B_n$ be the full set of positive zeros, and put
$B_n=\{\beta_{1,n},\ldots,\beta_{N,n}\}$ and
$\boldsymbol\beta_n=(\beta_{1,n},\ldots,\beta_{N,n})$.
By \eqref{hsid4}, for $\kappa\ge\kappa_{\rm b}$,
\[
 \|K_\kappa(f_n)\|\le h_\kappa(f_n)
 \le R_*/\sqrt{\kappa_{\rm b}}<1/4 .
\]
Hence $\mathcal B_n\subset(0,\kappa_{\rm b})$ and
$\mathcal D_\kappa(f_n)>0$ on $[\kappa_{\rm b},\infty)$.

For $0<\gamma<\kappa$ set
$r_\gamma(\kappa)=\log((\kappa+\gamma)/(\kappa-\gamma))-2\gamma/\kappa$.
Since $\kappa_{\rm b}>1+\|f_n\|_{H^{-1}}^2$, the scattering formula
\cite[(2.14), (2.17) and (2.19)]{KV2022} gives a finite positive measure
$\nu_n$, independent of $\kappa$, such that for $\kappa\ge\kappa_{\rm b}$,
\begin{align*}
 E_n(\kappa)&:=\alpha_\kappa(f_n)-A_{\boldsymbol\beta_n}(\kappa)\\
 &=\sum_{\gamma\in\mathcal B_n\setminus B_n}r_\gamma(\kappa)
 +\int_{\mathbb R}\frac{t^2}{\kappa(t^2+\kappa^2)}\,d\nu_n(t).
\end{align*}
Only the $N$ selected zeros have been subtracted. Every other zero,
including any further zero in one of the chosen discs, contributes
to $E_n$. We have
\[
 r_\gamma'(\kappa)=-\frac{2\gamma^3}{\kappa^2(\kappa^2-\gamma^2)},
 \quad \lim_{\kappa\to\infty}r_\gamma(\kappa)=0,\qquad
 \partial_\kappa\frac{t^2}{\kappa(t^2+\kappa^2)}
 =-\frac{t^2(t^2+3\kappa^2)}{\kappa^2(t^2+\kappa^2)^2}.
\]
Both contributions are nonnegative and nonincreasing. Thus
\begin{equation}\label{excess-monotone}
 0\le E_n(\kappa)\le E_n(\kappa_{\rm b}),\qquad\kappa\ge\kappa_{\rm b}.
\end{equation}
At $\kappa_{\rm b}$, continuity of the real logarithm gives
$\alpha_{\kappa_{\rm b}}(f_n)\to A_{\boldsymbol\beta}(\kappa_{\rm b})$.
By convergence of the selected zeros, the right-hand side of
\eqref{excess-monotone} tends to zero. For each $\kappa\ge\kappa_{\rm b}$
we conclude that $\alpha_\kappa(f_n)\to A_{\boldsymbol\beta}(\kappa)$,
so $D_\infty(\kappa)=D_{\boldsymbol\beta}(\kappa)$.
The identity theorem gives equality on $\mathbb H$. Now
Lemma~\ref{orbital-det-compact} yields $d(f_n)\to0$, contradicting
$d(f_n)\ge a-1/n$.

\smallskip
\noindent\emph{Necessity of $N+1$ fixed real values.}
For (iii), enlarge $\mathcal K$ if necessary to consist of $N$
distinct positive numbers $k_1,\ldots,k_N$. With
$\mathbf b=(b_1,\ldots,b_N)$ near $\boldsymbol\beta$, set
\[
 f_k(b)=\frac{k-b}{k+b}e^{2b/k},\qquad
 F_i(\mathbf b,\gamma)
    =f_{k_i}(\gamma)\prod_{j=1}^N f_{k_i}(b_j).
\]
These functions are smooth near $(\boldsymbol\beta,0)$ and
$F_i(\boldsymbol\beta,0)=D_{\boldsymbol\beta}(k_i)$.
We claim that the Jacobian in $\mathbf b$ is invertible there.
If $k_i=\beta_j$, the only nonzero entry of row $i$ is
\[
 \partial_{b_j}F_i(\boldsymbol\beta,0)
   =-\frac{e^2}{2k_i}\prod_{\ell\ne j} f_{k_i}(\beta_\ell).
\]
These entries occupy distinct columns. Expand along the corresponding
rows before factoring any determinant values. For each remaining row,
\begin{equation}\label{sample-Jacobian}
 \partial_{b_j}F_i(\boldsymbol\beta,0)
   =D_{\boldsymbol\beta}(k_i)
      \frac{-2\beta_j^2}{k_i(k_i^2-\beta_j^2)} .
\end{equation}
Removing nonzero row and column factors leaves a Cauchy matrix
$((k_i^2-\beta_j^2)^{-1})_{ij}$ on the remaining indices. Its two
sets of nodes are disjoint and each has distinct entries, so its
determinant is nonzero. This also proves the claim if all rows were
removed, with the empty determinant equal to one.

The implicit function theorem now gives $\mathbf b(\gamma)$ with
$\mathbf b(0)=\boldsymbol\beta$ and
$F_i(\mathbf b(\gamma),\gamma)=D_{\boldsymbol\beta}(k_i)$ for every
$i$. For sufficiently small $\gamma>0$ all $N+1$ parameters are
positive and distinct. Use these parameters in
\eqref{multi-tau-positive} at $t=0$, keeping the phases of $p_*$
and fixing the additional phase at zero. The resulting potential
$p_\gamma$ has the required values by \eqref{target-det}.

On each compact interval the extra exponential tends to one and
its interaction factors tend to one. The new $\tau$ function and
its first two derivatives therefore converge locally uniformly to
twice their original values. Hence $p_\gamma\to p_*$ locally
uniformly. By \cite[(2.11)]{KV2022},
\[
 \|p_\gamma\|_2^2
   =\tfrac{16}{3}\left(\sum_j b_j(\gamma)^3+\gamma^3\right)
   \longrightarrow\|p_*\|_2^2.
\]
Testing first against compactly supported smooth functions and
then using the uniform $L^2$ bound gives weak convergence in $L^2$. Convergence of the norms then gives strong convergence
in $L^2$ and in $H^{-1}$. In particular $p_\gamma$ belongs to the
ball for all sufficiently small $\gamma>0$.

Fix one such $\gamma<\min_j\beta_j$. Now
$\mathcal D_\gamma(p_\gamma)=0$, whereas
$\mathcal D_\gamma(p)=D_{\boldsymbol\beta}(\gamma)\ne0$ for all
$p\in\mathcal S_{\boldsymbol\beta}$. Continuity at $p_\gamma$ gives
$d(p_\gamma)>0$. Taking $a=d(p_\gamma)/2$ disproves
\eqref{orbital-finite-criterion} for this set of points, however
small $\eta$ is. This proves (iii).
\end{proof}

The order of the quantifiers matters. In (ii) the points are fixed
before $a$ is specified. In (iii) the indistinguishable potential,
and hence the obstructing accuracy, can depend on those points.
The lower bound concerns only positive real evaluations. It makes
no assertion about derivatives, complex values or points chosen
separately for each accuracy.

\subsection{Uniform estimates near the multisoliton manifold}\label{sec:orbit-proof}

We now apply the criterion to the stopped evolution. The
stopping threshold must work for every initial phase and,
in case \eqref{stability-data}(i), must be independent of the
initial $H^{-3/4}$ norm. We therefore choose it using only the
common $L^2$ mass of the target profiles and the initial
$H^{-1}$ distance.

\begin{proof}[Proof of Theorem~\ref{orbital-long}]
\leavevmode\phantomsection\label{pf:orbital-long}%
Set $q^\epsilon=-u^\epsilon/6$ and $q_0=-u_0/6$.
The multisoliton $L^2$ identity in \cite[(2.11)]{KV2022} gives
\[
 \sup_{p\in\mathcal S_{\boldsymbol\beta}}\|p\|_{H^{-1}}^2
 \le\sup_{p\in\mathcal S_{\boldsymbol\beta}}\|p\|_2^2
 =\frac{16}{3}\sum_{j=1}^N\beta_j^3.
\]
Consequently, after requiring $\delta\le1$, all admitted $q_0$
lie in a fixed $H^{-1}$ ball of radius $B_{\boldsymbol\beta}$.

Use the $H^{-1}$ stopping construction in the proof of
Theorem~\ref{specconf5}, choosing the same sufficiently large
$\kappa_0=C_0(1+B_{\boldsymbol\beta}^2)$ for all these initial
data.  Remove the jumps with $|\epsilon z|>a_0$, retaining the
original compensating coefficient $\epsilon m_1\sigma$, and
write $\bar q$ for this auxiliary solution.  Stop at
\[
 \tau=\inf\{t\ge0:
      \|K_{\kappa_0}(\bar q(t))\|_{\mathfrak S_2}\ge1/16\}.
\]
By \eqref{rough-stopping-ball}, the stopped potentials lie in
an $H^{-1}$ ball of radius $R$ depending only on
$\boldsymbol\beta$. Moreover,
\begin{equation}\label{orbital-common-stop}
 \mathbb P\{\tau\le T\}
 +\mathbb P\{\mathcal N((0,T]\times\{|\epsilon z|>a_0\})\ge1\}
 \le C_{\boldsymbol\beta,\sigma}\epsilon^2TM_2.
\end{equation}
This $O(x_T)$ bound suffices for \eqref{orbital-long-bound}. For
\eqref{orbital-fourth} we re-estimate both events below using
\eqref{scalar-fourth} and the fourth-power bound in \eqref{scalar-omitted}.
On their complement,
$q^\epsilon=\bar q$ and
$\sup_{t\le T}\|q^\epsilon(t)\|_{H^{-1}}\le R$.
Here $\kappa_0$ controls the norm up to $\tau$. We now choose the
large test point $\kappa_{\rm b}$ for orbital proximity on this ball.
Enlarge $R$ to include the radius-$B_{\boldsymbol\beta}$ ball.
Fix $\kappa_{\rm b}=2+16R^2+2\max_j\beta_j$ and set
\[
 \mathcal K=\{\kappa_1,\ldots,\kappa_L\}
    =\{\beta_1,\ldots,\beta_N,\kappa_{\rm b}\},\qquad L=N+1 .
\]
To track the dependence on $\alpha$, let
$d(q)=\inf_{p\in\mathcal S_{\boldsymbol\beta}}\|q-p\|_{H^{-1}}$
and set, with $\inf\varnothing=+\infty$,
\begin{equation}\label{orbital-gap}
 \eta_R(a)=\min\left\{1,\,
 \inf_{\substack{q\ \mathrm{real},\ \|q\|_{H^{-1}}\le R\\d(q)\ge a}}
 \max_{\kappa\in\mathcal K}
 |\mathcal D_\kappa(q)-D_{\boldsymbol\beta}(\kappa)|\right\}.
\end{equation}
Theorem~\ref{orbital-finite-tests}(ii) gives $\eta:=\eta_R(\alpha/12)>0$.
By \eqref{hsid4} and the derivative bound for $\det{}_2$, the tests
have a common Lipschitz constant $L_*\ge1$ on this ball, independent
of $\sigma$. Since their errors vanish on $\mathcal S_{\boldsymbol\beta}$
and $6d(q_0)=d_{-1}(u_0,\mathcal M_{\boldsymbol\beta})$, taking
$\delta=\min\{1,3\eta/(2L_*)\}$ gives
\begin{equation}\label{orbital-initial-det}
 d_{-1}(u_0,\mathcal M_{\boldsymbol\beta})<\delta
 \quad\Longrightarrow\quad
 \max_{\ell\le L}
 |\mathcal D_{\kappa_\ell}(q_0)
            -D_{\boldsymbol\beta}(\kappa_\ell)|<\eta/4.
\end{equation}

For $x_T=\epsilon^2TM_2\leq1$, apply \eqref{rough-mart}
and \eqref{rough-mart-bound} to each $\mathcal D_{\kappa_\ell}$.
Chebyshev's inequality and summation over $\ell$ give
\begin{align}
 &\mathbb P\!\left\{
 \max_{\ell\le L}\sup_{t\le T}
 |\mathcal D_{\kappa_\ell}(\bar q(t\wedge\tau))
            -\mathcal D_{\kappa_\ell}(q_0)|\ge\eta/2\right\}
 \nonumber\\
 &\hspace{25mm}\le C_{\boldsymbol\beta,\sigma}\eta^{-2}
                   (x_T+x_T^2)
 \le 2C_{\boldsymbol\beta,\sigma}\eta^{-2}x_T.
 \label{orbital-finite-mart}
\end{align}
Outside the events in \eqref{orbital-common-stop} and
\eqref{orbital-finite-mart}, the norm bound and
\eqref{orbital-initial-det} imply the hypotheses of
\eqref{orbital-finite-criterion} at every $t\le T$.
Thus
\[
 d_{-1}(u^\epsilon(t),\mathcal M_{\boldsymbol\beta})
 =6\inf_{p\in\mathcal S_{\boldsymbol\beta}}
       \|q^\epsilon(t)-p\|_{H^{-1}}
 <\alpha/2\qquad(0\le t\le T).
\]
The distance is Lipschitz, so its supremum along a c\`adl\`ag path
is measurable. Taking the supremum and combining the exceptional
probabilities proves \eqref{orbital-long-bound} for $x_T\le1$.
Applying the estimate for each fixed $\alpha>0$ gives convergence
in probability.

For the finer bound we estimate the stopping event anew. Take
$J=\alpha_{\kappa_0}$ or $J=\mathcal D_{\kappa_\ell}$. For $x_T\le1$,
\eqref{rough-mart-bound} gives $\sup_{t\le T}|B_t^J|^4\le Cx_T^2$.
Thus \eqref{scalar-fourth} implies, for $b>0$,
\[
 \mathbb P\left\{\sup_{t\le T}|J(\bar q(t\wedge\tau))-J(q_0)|\ge b\right\}
 \le C b^{-4}\bigl(x_T^2+T\Lambda_4(\epsilon)\bigr).
\]
Take $b=\tfrac34c_*\eta_{\rm s}^2$ for $\alpha_{\kappa_0}$ and
$b=\eta/2$ for each determinant. Summing and using the fourth-power
bound in \eqref{scalar-omitted} proves \eqref{orbital-fourth} without
incurring an exceptional probability of order $x_T$. For $x_T>1$ both
bounds follow by taking $C\ge1$. In particular, for the above $\delta$,
\[
 P_\alpha^\epsilon(T)\le C_{\boldsymbol\beta,\sigma}
 \min\!\left\{\eta^{-2}x_T,\,
        \eta^{-4}\bigl(x_T^2+T\Lambda_4(\epsilon)\bigr)\right\}.
\]
All dependence on $\alpha$ enters through \eqref{orbital-gap}.
The compactness argument gives positivity of this quantity for
each $a>0$ but no power law as $a\downarrow0$.

For fixed $\vartheta$ with $0<M_2<\infty$,
\[
 \frac{x_T^2+T\Lambda_4(\epsilon)}{x_T}
 =x_T+\frac{1}{M_2}\int_{\mathcal Z}
      \frac{\min\{|\epsilon z|^4,1\}}{\epsilon^2}\,\vartheta(dz)
 \longrightarrow0
\]
as $\epsilon\to0$ and $x_T\to0$, by dominated convergence with
majorant $z^2$ in the integral.
\end{proof}

\begin{corollary}[Spectral windows about prescribed parameters]
\label{target-windows}
Assume (H), $M_2<\infty$ and either alternative in
\eqref{stability-data}. There exist $c_{\boldsymbol\beta}>0$,
$r_{\boldsymbol\beta}\in(0,1]$ and
$C=C(\boldsymbol\beta,\|\sigma\|_{W^{2,\infty}})$ such that, if
\[
 0<r\le r_{\boldsymbol\beta},\qquad
 d_{-1}(u_0,\mathcal M_{\boldsymbol\beta})<c_{\boldsymbol\beta}r,
\]
then for every $T>0$ and $0<|\epsilon|\le1$, with probability at least
$1-\min\{1,C\epsilon^2TM_2/r^2\}$, each interval
\[
 \bigl(-(\beta_j+r)^2,-(\beta_j-r)^2\bigr),\qquad 1\le j\le N,
\]
contains exactly one eigenvalue of $\mathcal H(-u^\epsilon(t)/6)$
throughout $[0,T]$. On the same event, the count remains one
on every inserted transport segment, and the endpoints stay in
the resolvent set along the entire path.
\end{corollary}
\begin{proof}
By \eqref{target-det} the zeros $\beta_j$ are simple. Choose
$r_{\boldsymbol\beta}<\tfrac12\min_j\beta_j$ so that the windows are
disjoint and $|D_{\boldsymbol\beta}(\beta_j\pm r)|\ge 2dr$
for some $d>0$. On the ball of radius $B_{\boldsymbol\beta}$ from
Theorem~\ref{orbital-long}, the determinants at $\beta_j\pm r$
have a common Lipschitz constant $L>0$ by \eqref{complex-resolvent}
and the derivative bound for $\det{}_2$. Choose
$c_{\boldsymbol\beta}\le\min\{1,6d/L\}$ and
$p\in\mathcal S_{\boldsymbol\beta}$ with
$6\|q_0-p\|_{H^{-1}}<c_{\boldsymbol\beta}r$, where $q_0=-u_0/6$.
Along $q_\theta=(1-\theta)p+\theta q_0$, $0\le\theta\le1$,
\[
 |\mathcal D_{\beta_j\pm r}(q_\theta)|
 \ge 2dr-L\|q_0-p\|_{H^{-1}}\ge dr.
\]
Lemma~\ref{rough-spectrum} gives rank one at $q_0$. Since
$\beta_j\pm r$ range over a compact subset of $(0,\infty)$,
\eqref{stopped-taylor} holds uniformly on the stopped ball in
\eqref{orbital-common-stop}. The endpoint estimates
\eqref{real-endpoint-bound}--\eqref{small-path-event} and the jump
interpolation in Theorem~\ref{specconf5} now apply with this $d$
and constants independent of $q_0$ and $r$.
\end{proof}

\section{Sharpness of the orbital estimates}\label{sec:limits}
A single large jump tests the power of $|\epsilon|$ at fixed time.
Repeated passages of a solitary wave through a periodic field test
the time scale with bounded marks.

\subsection{Sharpness at fixed times}\label{sec:sharpness}
For the dyadic measure \eqref{dyadic-law}, the upper bound is
determined by $\Lambda_4(\epsilon)$. For the lower bound we look
only at the first jump. We select a fixed interval of scaled marks
$\epsilon z$ for which the pairing with $Q_0$ increases beyond
its maximum on the manifold.

\begin{proof}[Proof of Proposition~\ref{prop:sharp}]
\leavevmode\phantomsection\label{pf:prop:sharp}%
The measure in \eqref{dyadic-law} satisfies
\[
 \lambda=\sum_{k\ge1}\frac{4^{-k}}{k^2}<\infty,\qquad
 M_1=\sum_{k\ge1}\frac{2^{-k}}{k^2}<\infty,\qquad
 m_1=0,\qquad M_2=\sum_{k\ge1}\frac1{k^2}<\infty .
\]
Thus Theorem~\ref{orbital-long} applies under \eqref{stability-data}(ii) with initial
distance zero. Write $h=|\epsilon|$ and $m=\lfloor\log_2(1/h)\rfloor$.
For $m\ge2$, splitting the first sum at $m/2$ gives
\begin{align*}
 \Lambda_4(\epsilon)
 &=h^4\sum_{k=1}^m\frac{4^k}{k^2}
       +\sum_{k>m}\frac{4^{-k}}{k^2}\\
 &\le C h^4\left(2^m+\frac{4^m}{m^2}\right)
                +C\frac{4^{-m}}{m^2}
 \le C\frac{h^2}{m^2}.
\end{align*}
Here $2^{-m-1}<h\le2^{-m}$ and $m^2 2^{-m}$ is bounded.
Since $x_T^2=O_T(h^4)$, \eqref{orbital-fourth} proves the upper bound.

For the lower bound let $Q(t)$ be the deterministic solution from
$Q_0$, and put $\xi=\operatorname{sgn}I_0$. By
\cite[(1.2) and (2.11)]{KV2022} and the normalization $p=-U/6$,
\[
 \|U\|_2^2=36\|p\|_2^2=192\sum_{j=1}^N\beta_j^3=:L_{\boldsymbol\beta}^2,
 \qquad U\in\mathcal M_{\boldsymbol\beta}.
\]
Define $f(a,t)=(T_{\xi a}Q(t),Q_0)$. As $Q_0\in H^1$ and
$AQ_0\in L^2$, Lemma~\ref{flowbounds} and integration by parts give
\[
 f(0,0)=L_{\boldsymbol\beta}^2,\qquad
 \partial_a f(0,0)=\xi(AQ_0,Q_0)
 =-\xi\int_{\mathbb R}\sigma Q_0Q_0'\,dx
 =\tfrac12|I_0|>0 .
\]
Choose $0<a_\circ<1/2$ so that
$f(a,0)\ge L_{\boldsymbol\beta}^2+a|I_0|/4$ for $0\le a\le2a_\circ$.
By \eqref{flowL2} and continuity of $Q$ in $L^2$, there exists
$t_*>0$ such that for $0\le t\le t_*$,
\[
 \sup_{0\le a\le2a_\circ}|f(a,t)-f(a,0)|
 \le e^{a_\circ\|\sigma'\|_\infty}\|Q(t)-Q_0\|_2\|Q_0\|_2
 \le a_\circ|I_0|/8 .
\]
For all $U\in\mathcal M_{\boldsymbol\beta}$,
$(U,Q_0)\le L_{\boldsymbol\beta}^2$. Testing against $Q_0$ yields
\[
 \|T_{\xi a}Q(t)-U\|_{H^{-1}}
 \ge\frac{f(a,t)-(U,Q_0)}{\|Q_0\|_{H^1}}
 \ge\frac{a_\circ|I_0|}{8\|Q_0\|_{H^1}}=:\alpha_\circ
 \quad(a_\circ\le a\le2a_\circ,\ 0\le t\le t_*).
\]

For any jump measure $\nu$ satisfying (H) with zero signed first
moment and $\lambda_\nu=\nu(\mathcal Z)>0$, write
$P_{\alpha,\nu}^\epsilon(T)$ for the corresponding exit probability.
Before the first jump the solution equals $Q(t)$. If
$t_1\le T\wedge t_*$ and $a_\circ\le\xi\epsilon z_1\le2a_\circ$,
then $u^\epsilon(t_1)=T_{\epsilon z_1}Q(t_1)$ has distance at least
$\alpha_\circ$ from the manifold. The first jump has joint law
$e^{-\lambda_\nu t}\,dt\,\nu(dz)$, so for $0<\alpha\le\alpha_\circ$,
\begin{equation}\label{first-jump-lower}
 P_{\alpha,\nu}^\epsilon(T)\ge
 \frac{1-e^{-\lambda_\nu(T\wedge t_*)}}{\lambda_\nu}
 \nu\{z:a_\circ\le\xi\epsilon z\le2a_\circ\}.
\end{equation}
For $\nu=\vartheta$ and $0<h<a_\circ$, take
$n=\lceil\log_2(a_\circ/h)\rceil$. Then $a_\circ\le h2^n<2a_\circ$,
so the mark $\xi\operatorname{sgn}(\epsilon)2^n$ contributes
$4^{-n}/(2n^2)$ to the measure in \eqref{first-jump-lower}. Since
$4^{-n}\ge h^2/(4a_\circ^2)$ and $n\sim\log_2(1/h)$,
this gives the lower bound in \eqref{sharp-prob}.
\end{proof}

\begin{remark}[Dependence on the jump measure]\label{rem:no-modulus}
Fix $Q_0,\sigma,T$ as in Proposition~\ref{prop:sharp} and take
$0<\alpha\le\alpha_\circ$. Given any positive function
$\rho(h)\to0$ as $h\downarrow0$, choose a strictly increasing
sequence $b_n\ge 2^n$ with $\rho(a_\circ/b_n)\le n^{-4}$. Put
\[
 \vartheta_\rho=\frac12\sum_{n\ge1}
             \frac{\delta_{b_n}+\delta_{-b_n}}{n^2b_n^2}.
\]
This fixed measure satisfies (H) and has the same $m_1,M_2$ as
\eqref{dyadic-law}. For $\epsilon_n=a_\circ/b_n$ the mark $\xi b_n$
belongs to the set in \eqref{first-jump-lower}. With
$\lambda_\rho=\vartheta_\rho(\mathcal Z)$ we obtain
\[
 \frac{P_{\alpha,\vartheta_\rho}^{\epsilon_n}(T)}
      {\epsilon_n^2\rho(\epsilon_n)}
 \ge\frac{1-e^{-\lambda_\rho(T\wedge t_*)}}
          {2\lambda_\rho a_\circ^2}\,
      \frac{1}{n^2\rho(\epsilon_n)}
 \longrightarrow\infty .
\]
\end{remark}

\subsection{The critical time scale under periodic transport}\label{sec:critical}
We use the determinant at the unperturbed eigenvalue. Its transport
derivative may vanish at particular phases. We show that averaging
its square over one period gives a strictly positive lower bound
independent of the initial phase.

\begin{proof}[Proof of Proposition~\ref{prop:critical}]
\leavevmode\phantomsection\label{pf:prop:critical}%
Write $p_y=-Q_y/6$, $q(t)=-u^\epsilon(t)/6$ and
$d(v)=\inf_y\|v-p_y\|_{H^{-1}}$. Then
$\tau_r=\inf\{t\ge0:d(q(t))\ge r/6\}$ is a stopping time by
adaptedness, right continuity and the d\'ebut theorem. Here $m_1=0$
and $M_2=1$. By Theorem~\ref{orbital-long}, for some $C_r\ge1$
independent of the initial phase,
\[
 \mathbb P\{\tau_r\le T\}\le P_r^\epsilon(T)\le C_r h^2 T .
\]
Taking $T=(2C_r h^2)^{-1}$ gives $\mathbb E\tau_r\ge T/2$.

\smallskip
\noindent\emph{Transport derivative on the orbit.}
Set $F(v)=\mathcal D_\beta(v)$ and $g(v)=\mathfrak d_\beta(v)$.
Both are Lipschitz on bounded $H^{-1}$ balls, by
\eqref{hsid4} and Proposition~\ref{transport-second}, and
$F(p_y)=0$. Let $-\beta(a)^2$ be the eigenvalue of
$\mathcal H(T_ap_y)$ continuing $-\beta^2$ near $a=0$.
The normalized bound state at $a=0$ is
$\psi_y(x)=(\beta/2)^{1/2}\operatorname{sech}(\beta(x-y))$.
Thus $\psi_y^2=Q_y/(24\beta)$ and
$|\psi_y'|^2-\beta^2|\psi_y|^2=-Q_y^2/(288\beta)$.
Proposition~\ref{rough-eigen-transport}, which applies to
$\sigma\in W^{2,\infty}$, gives
\[
 -2\beta\beta'(0)=B_\sigma(p_y)
 =-\frac{1}{288\beta}\int_{\mathbb R}\sigma'(x)Q_y(x)^2\,dx .
\]
To differentiate $\mathcal D_{\beta(a)}(T_ap_y)=0$, use
\eqref{D-second} at $\kappa=\beta(a)$. The remainder is uniform for
$\kappa$ near $\beta$ by \eqref{hsid4}, and
$\mathfrak d_\kappa(p_y)$ is continuous in $\kappa$ by \eqref{E1-form}
and norm continuity of the resolvent multipliers. As
$D_{(\beta)}'(\beta)=e^2/(2\beta)$ by \eqref{target-det}, we obtain
\begin{equation}\label{periodic-response}
 G(y):=g(p_y)=-D_{(\beta)}'(\beta)\beta'(0)
 =-\frac{e^2}{1152\beta^3}\int_{\mathbb R}\sigma'(x)Q_0(x-y)^2\,dx .
\end{equation}

\smallskip
\noindent\emph{Nonvanishing of the periodic response.}
For $k>0$ put $s=k/(2\beta)$. By evenness the cosine integral equals
the integral against $e^{ikx}$. Substituting $t=e^{2\beta x}$ and
evaluating Euler's beta integral gives
\begin{align}
 I(k)&:=\int_{\mathbb R}\cos(kx)Q_0(x)^2\,dx
   =1152\beta^3\int_0^\infty\frac{t^{1+is}}{(1+t)^4}\,dt \nonumber\\
 &=192\beta^3|\Gamma(2+is)|^2
   =\frac{24\pi k(4\beta^2+k^2)}{\sinh(\pi k/(2\beta))}>0 .
 \label{periodic-fourier}
\end{align}
The last equality uses $|\Gamma(1+is)|^2=\pi s/\sinh(\pi s)$.
In particular, for $\sigma(x)=\sin(kx)$ the integral in
\eqref{periodic-response} is $kI(k)\cos(ky)$.

For a locally integrable $P$-periodic function $f$ write
$f_n=P^{-1}\int_0^P f(y)e^{-ik_ny}\,dy$, where $k_n=2\pi n/P$.
Since $\sigma$ is nonconstant, $\sigma_n\ne0$ for some $n\ne0$.
By Fubini's theorem, applicable since $\sigma'$ is bounded and
$Q_0^2\in L^1$, the corresponding coefficient of $G$ is
\[
 G_n=-\frac{e^2}{1152\beta^3}\,ik_n\sigma_n I(|k_n|)\ne0.
\]
Hence, with $L=P/c_0$,
\begin{equation}\label{periodic-average}
 \int_0^L g(p_{y+c_0s})^2\,ds
 =\frac1{c_0}\int_0^P G(v)^2\,dv=:2b>0
 \qquad\text{for every }y\in\mathbb R .
\end{equation}

\smallskip
\noindent\emph{A lower bound up to the first exit.}
Let $\Phi_q(s)$ denote the unperturbed KdV flow in the potential
variable. It is continuous from $H^{-1}$ to $C([0,L];H^{-1})$
and commutes with translations. In particular
$\Phi_q(s)p_y=p_{y+c_0s}$. Continuity at $p_0$ and translation
invariance of the norm imply that, if $\|w-p_y\|_{H^{-1}}$ is
small, the trajectories are uniformly close on $[0,L]$, with
the same tolerance for every $y$. By the Lipschitz bound for $g$
and \eqref{periodic-average}, we can choose $r_0>0$ so that
\[
 d(w)<r_0/6
 \quad\Longrightarrow\quad
 \int_0^L g(\Phi_q(s)w)^2\,ds\ge b.
\]
In particular $b$ is independent of $0<r\le r_0$.

Fix $n\ge1$ and set $S_n=\tau_r\wedge nL$. On $\{\tau_r>jL\}$
the state at $jL$ satisfies the last hypothesis. Given $\mathcal F_{jL}$, the probability of no
jump in $(jL,(j+1)L]$ is $e^{-L}$. Indeed, with
$H_s=\mathbf1_{\{N_{jL+s}=N_{jL}\}}$, we have
$dH_s=-H_{s-}\,dN_{jL+s}$. Compensation at rate one makes
$e^sH_s$ a martingale on $[0,L]$ in the shifted filtration.
Let $A_j=\{N_{(j+1)L}=N_{jL}\}$. On $\{\tau_r>jL\}\cap A_j$
a full block contributes at least $b$. Among blocks starting before
$S_n$, at most one is cut short by exit. Thus, pathwise,
\[
 \int_0^{S_n}g(q(s-))^2\,ds
 \ge b\sum_{j=0}^{n-1}\mathbf1_{\{\tau_r>jL\}}\mathbf1_{A_j}-b .
\]
Only survival up to the \emph{start} of a block is used in the
indicator. Conditioning on $\mathcal F_{jL}$ in each summand gives
\begin{align}
 \mathbb E\int_0^{S_n}g(q(s-))^2\,ds
 &\ge b e^{-L}\sum_{j=0}^{n-1}\mathbb P\{\tau_r>jL\}-b \nonumber\\
 &\ge \lambda_*\,\mathbb E S_n-b,\qquad
       \lambda_*:=b e^{-L}/L>0 .
 \label{critical-block}
\end{align}
The second inequality uses
$S_n\le L\sum_{j=0}^{n-1}\mathbf 1_{\{\tau_r>jL\}}$.

\smallskip
\noindent\emph{The stopped square of the determinant.}
All left limits up to $\tau_r$ lie in a fixed $H^{-1}$ ball and
satisfy $|F|\le Cr$. For such a state $v$, write
$\Delta_\pm=F(T_{\pm h}v)-F(v)$. By \eqref{D-second},
$\Delta_\pm=\pm h g(v)+O(h^2)$ uniformly. Hence
\begin{align*}
 \tfrac12\sum_{\pm}\bigl[F(T_{\pm h}v)^2-F(v)^2\bigr]
 &=F(v)(\Delta_++\Delta_-)+\tfrac12(\Delta_+^2+\Delta_-^2)\\
 &\ge h^2\bigl[g(v)^2-C(r+h)\bigr].
\end{align*}
At a continuous exit $|F|\le Cr$, and at an exit jump
$|F|\le C(r+h)$. Between jumps $F$ is conserved by \eqref{rough-drift}.
Since $F(q(0))=0$, compensating the bounded increments of $F^2$
with the predictable indicator $\mathbf1_{\{s\le S_n\}}$ and using
\eqref{critical-block} gives
\[
 C(r+h)^2\ge\mathbb E F(q(S_n))^2
 \ge h^2\bigl[(\lambda_*-C(r+h))\mathbb E S_n-b\bigr].
\]
The constants are independent of $r,h,n,y$. For fixed $\beta,P,\sigma$,
first decrease $r_0$ and then choose $h_0\le1$ so that
$C(r_0+h_0)\le\lambda_*/2$. It follows that
\[
 \mathbb E S_n\le\frac{2}{\lambda_*}
     \left[b+C\frac{(r+h)^2}{h^2}\right]\le C'(1+r^2h^{-2}).
\]
Monotone convergence as $n\to\infty$ gives \eqref{critical-mean}.
Markov's inequality yields
$\mathbb P\{\tau_r>c h^{-2}\}\le C'(h^2+r^2)/c$,
which proves \eqref{critical-prob}.
\end{proof}

\begin{remark}[Heavy-tailed marks and arbitrary initial phase]\label{dyadic-periodic}
Let $u_0=Q_y$, let $\sigma$ be as in
Proposition~\ref{prop:critical} and take the dyadic measure
\eqref{dyadic-law}. For every fixed
$T>0$ there is an $\alpha_*(T)>0$ such that \eqref{sharp-prob} holds
for every fixed $0<\alpha\le\alpha_*(T)$, with constants independent
of $y$. The initial pairing in \eqref{mass-nondeg} may vanish.

Indeed, \eqref{periodic-fourier} and the formula for $G_n$ show that
the Fourier coefficients of $G$ decay exponentially. Thus $G$ is real
analytic and, by \eqref{periodic-average}, cannot vanish on an interval.
Compactness and uniform continuity give
\[
 2m_T:=\min_{0\le y\le P}\max_{0\le t\le T}|G(y+c_0t)|>0
\]
and intervals $J_y\subset[0,T]$ of uniformly positive length on
which $|G(y+c_0t)|\ge m_T$. Before the first jump the potential
equals $p_{y+c_0t}$ since $m_1=0$. With $F=\mathcal D_\beta$,
\eqref{D-second} gives, for sufficiently small fixed $a>0$,
\[
 |F(T_b p_{y+c_0t})|\ge a m_T/2
 \qquad(t\in J_y,\ a\le |b|\le 2a).
\]
By Lemma~\ref{negtransport} these potentials and the orbit lie
in a common $H^{-1}$ ball. Let $K\ge1$ be a Lipschitz constant for
$F$ there. Since $F(p_v)=0$ for every $v$ and $Q_v=-6p_v$,
\[
 d_{-1}(T_bQ_{y+c_0t},\mathcal M_{(\beta)})
 \ge \frac{6}{K}|F(T_b p_{y+c_0t})|
 \ge \frac{3a m_T}{K}=:\alpha_*(T).
\]

Set $n=\lceil\log_2(a/|\epsilon|)\rceil$. For $0<|\epsilon|<a$,
we have $a\le|\epsilon|2^n<2a$. With $\lambda=\vartheta(\mathcal Z)$,
the first jump therefore gives, for $0<\alpha\le\alpha_*(T)$,
\[
 P_\alpha^\epsilon(T)\ge
 \mathbb P\{t_1\in J_y,\ |z_1|=2^n\}
 \ge e^{-\lambda T}|J_y|\,\frac{4^{-n}}{n^2}.
\]
Since $4^{-n}\ge\epsilon^2/(4a^2)$ and $n\sim\log_2(1/|\epsilon|)$,
this yields the lower bound in \eqref{sharp-prob}. The upper bound
in Section~\ref{sec:sharpness} is uniform in $y$ by
Theorem~\ref{orbital-long}.
\end{remark}

\smallskip
\noindent\emph{Use of AI in the periodic transport calculations.}
ChatGPT (OpenAI) assisted with the evaluation of
\eqref{periodic-fourier}, the extension from sinusoidal to general
nonconstant periodic fields and the deductions in
Remarks~\ref{dyadic-periodic} and~\ref{periodic-variance}.

\section{Modulation of solitary waves}\label{solitary-modulation}
The orbital distance in Theorem~\ref{orbital-long} is invariant
under translations. To recover the position of a single wave we use
\eqref{orth1} to fix a moving frame. A coercive functional controls
the speed and the $H^1$ remainder up to exit
(Theorem~\ref{tm2}). Differentiating the modulation map then gives
the first-order displacement on fixed intervals (Theorem~\ref{th3}).

We assume (H), $u_0=\varphi_{c_0}$ and $\sigma\in H^2$ unless stated
otherwise, with the notation of Section~\ref{one-wave-results}.

\subsection{Modulation parameters and coercivity}
To construct the map $\Gamma$ in \eqref{chart}, define
\[
 \mathcal F(v,c,x)=
 \begin{pmatrix}
 (v(\cdot+x)-\varphi_c,\varphi)\\
 (v(\cdot+x)-\varphi_c,\varphi')
 \end{pmatrix}.
\]
At $(v,c,x)=(\varphi,c_0,0)$,
\[
 D_{(c,x)}\mathcal F(\varphi,c_0,0)
 =\begin{pmatrix}-(g_0,\varphi)&0\\0&\|\varphi'\|_2^2\end{pmatrix},
 \qquad (g_0,\varphi)=\frac12\partial_c\|\varphi_c\|_2^2\big|_{c=c_0}>0.
\]
The implicit function theorem, translation invariance, and
\[
 \inf_{|y-z|\ge\gamma}\|\varphi^y-\varphi^z\|_2>0
 \qquad(\gamma>0)
\]
give a unique choice of parameters close to each translate. To see that the choices agree, fix a uniqueness neighborhood
in $(c,x)$ at $(c_0,0)$. If $v$ is within $\delta_0$ of both
$\varphi^y$ and $\varphi^z$, the displayed separation bound makes
$|y-z|$ arbitrarily small as $\delta_0$ decreases. Both local
solutions then lie in the same translated uniqueness neighborhood.
After reducing $\delta_0$,
\[
 |C_*(v)-c_0|+|X_*(v)-y|\leq C\|v-\varphi^{y}\|_2
 \quad\text{if }\|v-\varphi^{y}\|_{H^1}<\delta_0.
\]
Smooth dependence of $\varphi_c(\cdot-y)$ on $(c,y)$ in $H^1$
gives $R(v)\le K_0d(v)$. Conversely,
$d(v)\le\|h(v)\|_{H^1}+C|C_*(v)-c_0|$, proving \eqref{chart}.

\begin{lemma}[Coercivity]\label{coercive}
There exist $K>0$, $\delta_0>0$, and constants $0<k_*\le K_*<\infty$
such that the functional
\begin{equation}\label{Lyap}
 \mathcal V(v)=H(v)+c_0m(v)-H(\varphi)-c_0m(\varphi)
                   +K(m(v)-m(\varphi))^2
\end{equation}
satisfies
\begin{equation}\label{coerc}
 k_*d(v)^2\leq\mathcal V(v)\leq K_*d(v)^2,\qquad v\in\mathcal U.
\end{equation}
\end{lemma}
\begin{proof}
The one-dimensional Sturm oscillation theorem and the profile equation give
\[
 \ker\mathcal L=\operatorname{span}\{\varphi'\},\qquad
 n_-(\mathcal L)=1,\qquad
 \mathcal L\varphi'=0,\qquad \mathcal L g_0=-\varphi.
\]
In particular,
\[
 (\mathcal L g_0,g_0)=-(\varphi,g_0)=-D<0,\qquad D=(g_0,\varphi)>0.
\]
The form of $\mathcal L$ is coercive on
\[
 \mathcal X=\{h\in H^1:(h,\varphi')=(h,\varphi)=0\}:
 \qquad (\mathcal Lh,h)\geq c\|h\|_{H^1}^2.
\]
Indeed,
\[
 (\mathcal Lg_0,h)=-(\varphi,h)=0\quad(h\in\mathcal X),\qquad
 (\mathcal Lg_0,g_0)<0,\qquad n_-(\mathcal L)=1,
\]
so $(\mathcal Lh,h)\ge0$ on $\mathcal X$. If equality holds, polarization gives
\[
 \mathcal Lh\in\operatorname{span}\{\varphi',\varphi\},\qquad
 (\mathcal Lh,\varphi')=(\mathcal Lh,g_0)=0.
\]
Since $(\varphi,g_0)=D>0$ and
$(\varphi',g_0)=(\varphi',\varphi)=0$, we obtain $\mathcal Lh=0$ and $h=0$.
The compactness of multiplication by $\varphi:H^1\to H^{-1}$ and
$\operatorname{spec}_{\mathrm{ess}}(\mathcal L)=[c_0,\infty)$ give the
positive $H^1$ bound.

For $(k,\varphi')=0$, write
\[
 k=k_\perp+\ell g_0,\qquad
 \ell=\frac{(k,\varphi)}{D},\qquad k_\perp\in\mathcal X.
\]
Then
\[
 \frac12(\mathcal Lk,k)+K(k,\varphi)^2
 =\frac12(\mathcal Lk_\perp,k_\perp)
   +\left(KD^2-\frac D2\right)\ell^2.
\]
Choose $K>(2D)^{-1}$. For $v\in\mathcal U$, set
$k=v(\cdot+X_*(v))-\varphi$. Translation invariance and
$H'(\varphi)+c_0m'(\varphi)=0$ give
\[
 \mathcal V(v)
 =\frac12(\mathcal Lk,k)+K(k,\varphi)^2
   +O(\|k\|_{H^1}^3).
\]
The form estimate and $\|k\|_{H^1}\asymp d(v)$ imply
\eqref{coerc} after reducing $\delta_0$.
\end{proof}

\subsection{The Lyapunov functional under transport}\label{app:lyap}
For a differentiable functional $J$, set
\[
 D_AJ(v)=\left.\frac{d}{da}J(T_av)\right|_{a=0}.
\]
For smooth $v$,
\[
 D_Am(v)=\int v(\sigma v)_x,\qquad
 D_AH(v)=\int v_x(\sigma v)_{xx}-\tfrac12\int v^2(\sigma v)_x.
\]
Integration by parts gives
\begin{align}\label{transportderiv}
 D_Am(v)&=\tfrac12\int\sigma'v^2,\nonumber\\
 D_AH(v)&=\tfrac32\int\sigma'v_x^2+\int\sigma''vv_x-\tfrac13\int\sigma'v^3.
\end{align}
For $J=m,H,\mathcal V$ and $\|v\|_{H^1},\|w\|_{H^1}\le R$,
\[
 |D_AJ(v)-D_AJ(w)|\le C_R\|\sigma\|_{H^2}\|v-w\|_{H^1}.
\]
Smooth approximation and Lemma~\ref{flowbounds} therefore give
\[
 \frac{d}{da}J(T_av)=D_AJ(T_av),
 \qquad v\in H^1,\quad\sigma\in H^2.
\]

On a jump-free interval $[a,b]$, approximate the initial datum in
$H^1$ and $\sigma$ in $H^2$ by smooth functions. Proposition~\ref{det}
gives convergence of $u_n$ to $u$ in $C([a,b];H^1)$. The expressions
in \eqref{transportderiv} are continuous in both arguments on bounded
sets, so $D_{A_n}J(u_n)\to D_AJ(u)$ uniformly in time. For the smooth
approximants only the transport drift contributes to the variation
of $J$. Integrating and passing to the limit gives
\begin{equation}\label{Vdrift}
 J(u(t))-J(u(a))
 =-\epsilon m_1\int_a^tD_AJ(u(r))\,dr,
 \qquad J=m,H,\mathcal V.
\end{equation}

Since
\[
 \mathcal V'(\varphi^y)=0,\qquad A\varphi^y\in H^1,\qquad
 D_A\mathcal V(\varphi^y)=0,
\]
the preceding Lipschitz estimate and \eqref{coerc} yield, uniformly in $y$,
\begin{equation}\label{DVbound}
 |D_A\mathcal V(v)|\leq C d(v)\leq C\sqrt{\mathcal V(v)},\qquad v\in\mathcal U.
\end{equation}
If additionally $\sigma\in H^3\cup W^{3,\infty}$, the smooth
approximations satisfy the uniform bound
\begin{equation}\label{D2bound}
 |D_A^2\mathcal V(v)|\leq C_R,\qquad \|v\|_{H^1}\leq R.
\end{equation}
Indeed, applying $D_A$ to \eqref{transportderiv} and integrating by parts gives
\begin{align*}
 D_A^2m(v)&=\frac12\int\big[(\sigma')^2-\sigma\sigma''\big]v^2,\\
 D_A^2H(v)&=\frac32\int\big[3(\sigma')^2-\sigma\sigma''\big]v_x^2 +\int(5\sigma'\sigma''-\sigma\sigma^{(3)})vv_x
      +\int(\sigma'')^2v^2\\
 &\quad-\frac13\int\big[2(\sigma')^2-\sigma\sigma''\big]v^3,\\
 D_A^2\mathcal V(v)&=D_A^2H(v)+c_0D_A^2m(v)\\
 &\quad+2K\left[(D_Am(v))^2+(m(v)-m(\varphi))D_A^2m(v)\right].
\end{align*}
For the term containing the third derivative, H\"older's inequality gives
\begin{equation}\label{third-coefficient}
 \left|\int\sigma\sigma^{(3)}vv_x\right|
 \le \|\sigma\|_\infty\|v_x\|_2
 \begin{cases}
 \|\sigma^{(3)}\|_2\|v\|_\infty,
       &\sigma\in H^3,\\
 \|\sigma^{(3)}\|_\infty\|v\|_2,
       &\sigma\in W^{3,\infty}.
 \end{cases}
\end{equation}
The remaining terms satisfy \eqref{D2bound} by
$H^3\hookrightarrow W^{2,\infty}$ and $H^1\hookrightarrow L^\infty$.
For smooth $v$ and $\sigma$,
\[
 \mathcal V(T_av)-\mathcal V(v)-aD_A\mathcal V(v)
 =a^2\int_0^1(1-r)D_A^2\mathcal V(T_{ra}v)\,dr.
\]
Choose mollifications $\sigma_n\to\sigma$ in $H^2$, with
\[
 \sup_n\|\sigma_n\|_{H^3}\le\|\sigma\|_{H^3}
 \quad\text{if }\sigma\in H^3,\qquad
 \sup_n\|\sigma_n\|_{W^{3,\infty}}\le\|\sigma\|_{W^{3,\infty}}
 \quad\text{otherwise}.
\]
The uniform bound \eqref{D2bound}, approximation in $H^1$, and
Lemma~\ref{flowbounds} give
\begin{equation}\label{VTaylor}
 |\mathcal V(T_av)-\mathcal V(v)-aD_A\mathcal V(v)|\leq C_R a^2
 \quad (\|v\|_{H^1}\leq R,\ |a|\leq1),
\end{equation}
where $\sup_{|a|\le1}\|T_av\|_{H^1}\le C_R$ by \eqref{flowHs}.

\subsection{Exit from the modulation neighborhood}\label{sec:mod-exit}
\begin{proof}[Proof of Theorem~\ref{tm2}]
\leavevmode\phantomsection\label{pf:tm2}%
Choose $\alpha_0>0$ so that $K_0\alpha_0<\delta_0/4$. By
\eqref{chart}, for $0<\alpha\le\alpha_0$,
\[
 \overline{\mathcal U_\alpha}\subset
 \{v:d(v)\le K_0\alpha\}\subset\mathcal U,\qquad
 R(v)=\alpha\quad(v\in\partial\mathcal U_\alpha).
\]
Since $u^\epsilon$ is adapted and c\`adl\`ag, the first exit
$\tau_\alpha^\epsilon$ from $\mathcal U_\alpha$ is a stopping time
by the d\'ebut theorem. For $t<\tau_\alpha^\epsilon$ we have
\[
 (c^\epsilon,x^\epsilon)=\Gamma(u^\epsilon),\qquad
 \epsilon\eta^\epsilon=h(u^\epsilon).
\]
Since the defining equations pair $v$ with smooth translates,
$\Gamma$ extends smoothly to an $H^{-2}$ neighborhood of each
$\varphi^y$. Between jumps $u^\epsilon\in C^1(H^{-2})$, hence
$\Gamma(u^\epsilon)\in C^1$. At $t_j<\tau_\alpha^\epsilon$,
\[
 \Gamma(u^\epsilon(t_j))
 =\Gamma(T_{\epsilon z_j}u^\epsilon(t_j-)).
\]
The parameters are adapted, c\`adl\`ag, and locally of finite variation.
Equations~\eqref{decomp}--\eqref{orth1x} follow from \eqref{chart}.

\smallskip
\noindent\emph{Exit bound for $\sigma\in H^2$.}
Let $\delta>0$. Between jumps and before exit, \eqref{DVbound}
and \eqref{Vdrift} give
\[
 \frac{d}{dt}\sqrt{\mathcal V(u^\epsilon(t))+\delta}
 \leq C\epsilon|m_1|.
\]
Interpolate each jump by
$r\mapsto T_{r\epsilon z_j}u^\epsilon(t_j-)$, $0\le r\le1$,
and consider the first exit of the resulting continuous path from
$\mathcal U_\alpha$. This exit can occur within a transport segment
even when both endpoints lie in $\mathcal U_\alpha$. Up to this
exit, \eqref{DVbound} gives
\[
 \left|\frac{d}{dr}\sqrt{\mathcal V(T_{r\epsilon z_j}u^\epsilon(t_j-))+\delta}\right|
 \leq C\epsilon|z_j|.
\]
Integration along this path followed by $\delta\downarrow0$ gives
\[
 \sqrt{\mathcal V}\leq C\epsilon\left(|m_1|T+\sum_{t_j\leq T}|z_j|\right)
\]
up to its first exit. If $\tau_\alpha^\epsilon\le T$, the
interpolation of $u^\epsilon|_{[0,T]}$ meets
$\partial\mathcal U_\alpha$. Since
$\mathcal V\ge k_*\alpha^2/K_0^2$ on $\partial\mathcal U_\alpha$,
\[
 \{\tau_\alpha^\epsilon\leq T\}
 \subseteq
 \left\{\epsilon\left(|m_1|T+\sum_{t_j\leq T}|z_j|\right)
       \geq c\alpha\right\}.
\]
If $M_2<\infty$, then
\[
 \mathbb E\left(|m_1|T+\sum_{t_j\leq T}|z_j|\right)^2
 = TM_2+T^2(M_1+|m_1|)^2,
\]
and Chebyshev's inequality gives \eqref{exit}.

\smallskip
\noindent\emph{Exit bound by compensation.}
Assume $M_2<\infty$ and, in addition to $\sigma\in H^2$, either
$\sigma\in H^3$ or $\sigma\in W^{3,\infty}$.
By \eqref{flowHs} and \eqref{flowQ},
\begin{align*}
 d(T_av)
 &\leq\inf_y\bigl(\|T_a(v-\varphi^{y})\|_{H^1}
                         +\|T_a\varphi^{y}-\varphi^{y}\|_{H^1}\bigr)\\
 &\leq e^{C|a|}\bigl(d(v)+C|a|\bigr).
\end{align*}
Choose $a_*\in(0,1]$ so that
\[
 e^{Ca_*}(K_0\alpha_0+Ca_*)<\delta_0.
\]
Then $T_av\in\mathcal U$ for
$v\in\overline{\mathcal U_{\alpha_0}}$ and $|a|\leq a_*$.
Set $E_\epsilon=\{z:|\epsilon z|>a_*\}$. Let $\bar u$ solve the equation
with jumps in $E_\epsilon$ removed and drift $-\epsilon m_1A\bar u$
unchanged, and let $\bar\tau$ be its exit time from
$\mathcal U_\alpha$. The pre-jump states are bounded in $H^1$.
Equations~\eqref{Vdrift}, \eqref{DVbound} and \eqref{VTaylor}
verify the hypotheses of Lemma~\ref{lem:compensation} with
$J=\mathcal V$, $j=D_A\mathcal V$ and $a_0=a_*$. Since the stopped
martingale has zero mean and $\mathcal V(\varphi)=0$, we have
\[
 \mathbb E\mathcal V(\bar u(T\wedge\bar\tau))\le C\epsilon^2TM_2,
 \qquad T\vartheta(E_\epsilon)\le a_*^{-2}\epsilon^2TM_2 .
\]
By the choice of $a_*$, even at an exit jump the stopped state lies
in $\mathcal U$. On $\{\bar\tau\leq T\}$ it has $R(\bar u(\bar\tau))
\geq\alpha$, hence $d(\bar u(\bar\tau))\geq\alpha/K_0$. By \eqref{coerc},
\[
 \mathcal V(\bar u(T\wedge\bar\tau))
 \geq k_*K_0^{-2}\alpha^2\mathbf1_{\{\bar\tau\leq T\}}.
\]
Consequently,
\[
 \mathbb P(\tau_\alpha^\epsilon\leq T)
 \leq\mathbb P(\bar\tau\leq T)+T\vartheta(E_\epsilon)
 \leq C\epsilon^2TM_2/\alpha^2.
\]
\end{proof}

\begin{remark}
For $M_2<\infty$ and fixed $\alpha,T$, the right-hand side of
\eqref{exit} is $O(\epsilon^2)$. If, in addition, $\sigma\in H^3$
or $\sigma\in H^2\cap W^{3,\infty}$, then \eqref{exitsharp} gives
$\mathbb P(\tau_\alpha^\epsilon\leq T_\epsilon)\to0$ whenever
$\epsilon^2T_\epsilon\to0$.
The $H^3$ alternative includes localized coefficients whose third
derivative need not be bounded. For example, if
$\chi\in C_c^\infty(\mathbb R)$ equals one near zero, then
\[
 \sigma(x)=\chi(x)|x|^{11/4}
 \in H^3(\mathbb R)\setminus W^{3,\infty}(\mathbb R).
\]
\end{remark}

\subsection{The modulation equations and the linearized flow}\label{modulation-equations}
Let
\[
 \mathcal K(v)=-v_{xxx}-\tfrac12\partial_x(v^2).
\]
For $J_*=C_*$ or $X_*$ and $t<\tau_\alpha^\epsilon$,
\begin{align}\label{finitecoord}
 J_*(u^\epsilon(t))={}&J_*(\varphi)+\int_0^t DJ_*(u^\epsilon(s))
       [\mathcal K(u^\epsilon(s))-\epsilon m_1Au^\epsilon(s)]\,ds\nonumber\\
 &+\sum_{t_j\leq t}\big[J_*(T_{\epsilon z_j}u^\epsilon(t_j-))
                            -J_*(u^\epsilon(t_j-))\big].
\end{align}
Differentiating the orthogonality conditions gives
\[
 D\Gamma(v)[h]=-
 [D_{(c,x)}\mathcal F(v,C_*(v),X_*(v))]^{-1}
 D_v\mathcal F(v,C_*(v),X_*(v))[h].
\]
At $v=\varphi$,
\[
 D\Gamma(\varphi)[h]=
 \begin{pmatrix}(h,\varphi)/D\\-(h,\varphi')/P\end{pmatrix}.
\]
The scaled jump coefficients are
\begin{align}\label{finitebmu}
 b_c^\epsilon(v,z)&=\frac{C_*(T_{\epsilon z}v)-C_*(v)}{\epsilon z},\nonumber\\
 b_x^\epsilon(v,z)&=\frac{X_*(T_{\epsilon z}v)-X_*(v)}{\epsilon z}.
\end{align}
Let $E(v)$ be the set of retained marks at the pre-jump state $v$.
Suppose its graph is Borel, the full drift is retained, and $v$ and
$T_{\epsilon z}v$ lie in $\mathcal U$ for $z\in E(v)$. Whenever
the integrals exist, the transport contribution to the drift of $J_*$ is
\begin{align*}
 &\int_{E(v)}\big[J_*(T_{\epsilon z}v)-J_*(v)
                 -\epsilon zDJ_*(v)[Av]\big]\,\vartheta(dz)\\
 &\hspace{12mm}-\epsilon DJ_*(v)[Av]\int_{E(v)^c}z\,\vartheta(dz).
\end{align*}
This identity applies to the original solution before the first
omitted mark or exit from $\mathcal U$. Equation~\eqref{finitecoord}
holds pathwise up to $\tau_\alpha^\epsilon$, with the exit time excluded.

\begin{lemma}[Linear response]\label{linearresponse}
Assume (H) and $\sigma\in H^2$. For each $T<\infty$, almost surely,
\[
 \sup_{t\le T}\left\|\frac{u^\epsilon(t)-Q(t)}{\epsilon}-w(t)\right\|_{H^1}
 \longrightarrow0\qquad(\epsilon\to0),
\]
where $w\in D([0,T];H^1)$ is the solution of
\begin{equation}\label{wlin}
 w_t+w_{xxx}+\partial_x(Qw)=-m_1AQ,
\end{equation}
between jumps, with
\[
 w(0)=0,\qquad \Delta w(t_j)=z_jAQ(t_j).
\]
\end{lemma}
\begin{proof}
Fix $\omega\in\Omega_0$ from \eqref{common-noise-event}. For every
$\epsilon$ use the same finite list of marks $(t_j,z_j)$ on
$(0,T]$ in the pathwise construction. On an interval between jumps
$I=[a,a+h]$, with the left limit taken at the right endpoint if
it is a jump time, $w^\epsilon=(u^\epsilon-Q)/\epsilon$ satisfies
\begin{equation}\label{weps}
 w^\epsilon_t+w^\epsilon_{xxx}+\partial_x(Qw^\epsilon)
 =-m_1AQ-\epsilon\left[
 \frac12\partial_x((w^\epsilon)^2)+m_1Aw^\epsilon\right].
\end{equation}
Fix $b\in(1/2,3/4)$ and $\rho\in C_c^\infty(\mathbb R)$ equal to one
on $[0,1]$. The Fourier representation of $Q(t,x)=\varphi(x-c_0t)$ gives
\begin{equation}\label{travel-xb}
 \sup_{a\ge0}\|Q\|_{X^{1,b}([a,a+1])}
 \le\sup_{a\ge0}\|\rho(\cdot-a)Q\|_{X^{1,b}}
 \le C_{b,c_0,\rho}\|\varphi\|_{H^{1+3b}}<\infty.
\end{equation}
Thus Lemmas~\ref{duhamel}, \ref{bilin}, and~\ref{linearB} give
a common $0<h\le1$ such that
\[
 Ch^{3/4-b}\|Q\|_{X^{1,b}(I)}<\frac14
 \qquad\text{whenever }|I|\le h.
\]
With $X=X^{1,b}(I)$ the integral form of \eqref{weps} gives
\[
 \|w^\epsilon\|_X\leq C(\|w^\epsilon(a)\|_{H^1}+|m_1|\|AQ\|_{L^2(I;H^1)})
 +\tfrac14\|w^\epsilon\|_X+C_I|\epsilon|(\|w^\epsilon\|_X+\|w^\epsilon\|_X^2).
\]
For bounded $w^\epsilon(a)$, choose a ball with radius four times
one plus the bound for the inhomogeneous terms. The bilinear
difference estimate then makes the integral map a contraction on
this ball for sufficiently small $|\epsilon|$. The fixed point
agrees with $w^\epsilon$ by uniqueness for $Q+\epsilon w^\epsilon$
in Proposition~\ref{det}. This gives a uniform $X$ bound.
Subtracting \eqref{wlin} from \eqref{weps} yields
\[
 \|w^\epsilon-w\|_{X^{1,b}(I)}
 \leq C_I\left(\|w^\epsilon(a)-w(a)\|_{H^1}+|\epsilon|\right).
\]
At a jump, put $a_j=\epsilon z_j$. Since $AQ(t_j)\in H^1$,
the transport identity in $H^1$ gives
\begin{align*}
 w^\epsilon(t_j)
 &=T_{a_j}w^\epsilon(t_j-)
       +\frac{T_{a_j}Q(t_j)-Q(t_j)}{\epsilon},\\
 \frac{T_{a_j}Q(t_j)-Q(t_j)}{\epsilon}
 &=z_j\int_0^1T_{\theta a_j}AQ(t_j)\,d\theta
       \longrightarrow z_jAQ(t_j),\\
 T_{a_j}w^\epsilon(t_j-)&\longrightarrow w(t_j-)
       \quad\text{in }H^1.
\end{align*}
Iterating over the finitely many jumps and subintervals of length
at most $h$ proves the asserted uniform convergence and constructs
$w\in D([0,T];H^1)$ with the stated jumps.
\end{proof}

\subsection{The first variation of the modulation parameters}\label{sec:mod-limit}
\begin{proof}[Proof of Theorem~\ref{th3}]
\leavevmode\phantomsection\label{pf:th3}%
Fix $\omega\in\Omega_0$ and put $Z(t,x)=w(t,x+c_0t)$. By
Lemma~\ref{linearresponse},
\begin{equation}\label{Zeq}
 dZ=\partial_x\mathcal LZ\,dt+F_t\,dL_t,
 \qquad Z(0)=0.
\end{equation}
For $F\in C([0,T];H^1)$, assumption (H) gives the pathwise
$H^1$ identity
\[
 \int_0^tF_s\,dL_s
 =\sum_{t_j\leq t}z_jF_{t_j}-m_1\int_0^tF_s\,ds
 =\int_0^t\int_{\mathcal Z}zF_s\,\widetilde{\mathcal N}(ds,dz).
\]
Since $Q(t)\in\mathcal O$, Lemma~\ref{linearresponse} gives
\[
 \sup_{t\le T}d(u^\epsilon(t))
 \le \epsilon\sup_{t\le T}\|w^\epsilon(t)\|_{H^1}
 \le C_{T,\omega}\epsilon
 <\min\{\delta_0,\alpha/K_0\}
\]
for all sufficiently small $\epsilon>0$. Thus \eqref{chart} yields
$\sup_{t\le T}R(u^\epsilon(t))<\alpha$. By
\eqref{first-modulation-exit} and right continuity,
$\tau_\alpha^\epsilon>T$.

The derivative of the modulation map at $\varphi$ gives
\begin{equation}\label{proj}
 C(t)=\frac{(Z(t),\varphi)}{D},\qquad
 \Xi(t)=-\frac{(Z(t),\varphi')}{P},\qquad
 \eta(t)=Z(t)+\Xi(t)\varphi'-C(t)g_0.
\end{equation}
Write $Z^\epsilon(t)=w^\epsilon(t,\cdot+c_0t)$,
$C^\epsilon=(c^\epsilon-c_0)/\epsilon$ and
$\Xi^\epsilon=(x^\epsilon-c_0t)/\epsilon$. Translation of the two
orthogonality conditions gives
\[
 (c^\epsilon(t),x^\epsilon(t)-c_0t)
 =\Gamma(\varphi+\epsilon Z^\epsilon(t)).
\]
Taylor's formula at $\varphi$ therefore gives, uniformly for $t\le T$,
\[
 (C^\epsilon,\Xi^\epsilon)=D\Gamma(\varphi)[Z^\epsilon]+O_{T,\omega}(\epsilon).
\]
For the remainder,
\[
 \eta^\epsilon(t)=Z^\epsilon(t,\cdot+\epsilon\Xi^\epsilon(t))
 +\frac{\varphi(\cdot+\epsilon\Xi^\epsilon(t))-\varphi_{c_0+\epsilon C^\epsilon(t)}}\epsilon.
\]
The translation error satisfies
\begin{align*}
 &\sup_{t\leq T}\|Z^\epsilon(t,\cdot+\epsilon\Xi^\epsilon(t))-Z(t)\|_{H^1}\\
 &\quad\leq\sup_{t\leq T}\|Z^\epsilon(t)-Z(t)\|_{H^1}
 +\sup_{t\leq T}\|Z(t,\cdot+\epsilon\Xi^\epsilon(t))-Z(t)\|_{H^1}
 \longrightarrow0.
\end{align*}
The range of $Z\in D([0,T];H^1)$ is relatively compact, so translations
are uniformly continuous on that range. Also,
\[
 \sup_{t\le T}\left\|
 \frac{\varphi(\cdot+\epsilon\Xi^\epsilon(t))
       -\varphi_{c_0+\epsilon C^\epsilon(t)}}{\epsilon}
       -\Xi(t)\varphi'+C(t)g_0\right\|_{H^1}\longrightarrow0.
\]
This proves \eqref{modconv}.
The identities $\mathcal L\varphi'=0$ and $\mathcal L g_0=-\varphi$ yield
\[
 (\partial_x\mathcal LZ,\varphi)=0,
 \qquad -(\partial_x\mathcal LZ,\varphi')=(Z,\mathcal L\varphi'').
\]
Using $Z=\eta-\Xi \varphi'+Cg_0$ and $(g_0,\mathcal L\varphi'')=P$, we obtain
\[
 dC=b_c(t)\,dL_t,\qquad
 d\Xi=(C+y(t))\,dt+b_x(t)\,dL_t,
\]
with the coefficients in \eqref{eta1x}. Substitution in \eqref{proj}
yields
\[
 d\eta=dZ+\varphi'\,d\Xi-g_0\,dC
       =(\partial_x\mathcal L\eta+y(t)\varphi')\,dt+G_t\,dL_t,
 \qquad (G_t,\varphi)=(G_t,\varphi')=0.
\]

For uniqueness, reconstruct $Z_i=\eta_i-\Xi_i\varphi'+C_i g_0$ and set
$V(t,x)=(Z_1-Z_2)(t,x-c_0t)$. Then
\[
 V_t+V_{xxx}+\partial_x(QV)=0,\qquad V(0)=0,\qquad V\in C([0,T];H^1).
\]
Apply a smooth Fourier cutoff $P_n$ to the equation. Since
$\partial_x(QV)\in C([0,T];L^2)$, integration in time and $n\to\infty$ give
\begin{align*}
 \|P_nV(t)\|_2^2
 &=-2\int_0^t(P_nV,P_n\partial_x(QV))\,ds,\\
 \|V(t)\|_2^2
 &=-\int_0^t\int Q_xV^2\,dx\,ds
 \le\int_0^t\|Q_x(s)\|_\infty\|V(s)\|_2^2\,ds.
\end{align*}
Gronwall's inequality and \eqref{proj} give uniqueness.
\end{proof}

\begin{remark}[Extension of the remainder]\label{rem-remainder}
Define $\bar\eta^\epsilon$ to be $\eta^\epsilon$ before
$\tau_\alpha^\epsilon$ and zero thereafter. The left limit at
a finite exit exists since $u^\epsilon(\tau_\alpha^\epsilon-)$
belongs to $\overline{\mathcal U_\alpha}\subset\mathcal U$.
The extension is adapted and c\`adl\`ag. Almost surely
$\tau_\alpha^\epsilon>T$ eventually, so \eqref{modconv} yields
$\sup_{t\le T}\|\bar\eta^\epsilon(t)-\eta(t)\|_{H^1}\to0$
almost surely and in probability.
\end{remark}

\subsection{The limiting speed and its spectral interpretation}

\begin{corollary}[Limit of the first-order speed]\label{speedterminal}
Assume the hypotheses of Theorem~\ref{th3} and $M_2<\infty$.
Then $C(t)\to C_\infty$ almost surely and in $L^2$ as $t\to\infty$,
with
\begin{align*}
 \mathbb E|C_\infty-C(t)|^2
 &=M_2\int_t^\infty |b_c(s)|^2\,ds,\\
 \mathbb E|C_\infty|^2
 &\leq\frac{M_2\|\sigma'\|_2^2\|\varphi^2\|_1^2}{4D^2c_0}.
\end{align*}
\end{corollary}
\begin{proof}
Evenness of $\varphi^2$ gives
$b_c(t)=(\sigma'*\varphi^2)(c_0t)/(2D)$. Young's inequality yields
\[
 \int_0^\infty |b_c(t)|^2\,dt
 \le \frac{\|\sigma'*\varphi^2\|_2^2}{4D^2c_0}
 \le \frac{\|\sigma'\|_2^2\|\varphi^2\|_1^2}{4D^2c_0}.
\]
By the Poisson isometry $C$ is an $L^2$-bounded martingale.
Martingale convergence gives the limit, and the isometry on
$[t,\infty)$ gives the error formula.
\end{proof}

\begin{remark}[Single-soliton spectral coefficient]\label{singlecoeff}
For $Q(t,x)=\varphi_{c_0}(x-c_0t)$ and $\beta=\sqrt{c_0}/2$,
the bound state in Section~\ref{sec:critical} satisfies
$\psi_1(t)^2=Q(t)/(24\beta)$. Since $D=36\beta$,
\eqref{eta1x} and \eqref{specintegrand5} give
\[
 b_1(t)=-\frac{(Q(t),AQ(t))}{144\beta}
       =-\frac14 b_c(t),\qquad Z_1(t)=-\frac14 C(t).
\]
Thus the two speed variations agree. For $\sigma=\varphi'$,
the substitution $y=\tanh(\sqrt{c_0}\,x/2)$ gives
\[
 \int_{\mathbb R}\varphi(\varphi')^2\,dx
 =54c_0^{7/2}\int_{-1}^1 y^2(1-y^2)^2\,dy
 =\frac{288}{35}c_0^{7/2}.
\]
Since $D=18\sqrt{c_0}$, integration by parts gives
\[
 b_c(0)=-\frac1D\int_{\mathbb R}\varphi(\varphi')^2\,dx
       =-\frac{16}{35}c_0^3,\qquad
 b_1(0)=\frac4{35}c_0^3.
\]
If $0<M_2<\infty$, continuity of $b_c$ implies
$\mathbb E|C(t)|^2=M_2\int_0^t|b_c(s)|^2\,ds>0$ for every $t>0$.
\end{remark}

\begin{remark}[Constant transport coefficient]
For comparison, consider $\sigma(x)=k\ne0$, which lies outside
$H^2(\mathbb R)$. Translation invariance gives the exact solution
of \eqref{skdv-3}
\[
 u^\epsilon(t,x)=\varphi(x-c_0t+\epsilon kL_t),\quad
 c^\epsilon=c_0,\quad x^\epsilon=c_0t-\epsilon kL_t,\quad \eta^\epsilon=0.
\]
Accordingly, $F_t=k\varphi'$, $b_c=0$, $b_x=-k$ and $G_t=0$
in \eqref{eta1x}.
\end{remark}

\section{First-order spectral dynamics of multisolitons}\label{multilong}
When peaks overlap, the distinct eigenvalues still label the waves.
We use the Lax equation to project the linearized evolution onto
the squared bound states, extending the speed identity in
Remark~\ref{singlecoeff} through collisions. Two estimates enter
Theorem~\ref{logresponse}. Spatial localization controls the variance
of the linear response over all time. The growth bound for the
linearized flow controls the nonlinear error on logarithmic intervals.

\subsection{The exact multisoliton and the linearized flow}
Assume (H) and fix an exact multisoliton $Q$ with speeds
$0<c_1<\cdots<c_N$ and $u^\epsilon(0)=Q(0)$. The determinant
formula in \cite{KV2022} gives, for each integer $k\ge0$,
\[
 \sup_{t\geq0}\|Q(t)\|_{H^k}<\infty.
\]
There are phases $y_j^+$ such that, for each $h>0$ and each such $k$,
\[
 \lim_{t\to\infty}\sup_{|x-c_jt-y_j^+|\le h}
 \sum_{\ell=0}^k
 \left|\partial_x^\ell\bigl(Q(t,x)-\varphi_{c_j}(x-c_jt-y_j^+)\bigr)\right|=0,
 \qquad 1\leq j\leq N.
\]
To see the convergence directly from \eqref{multi-tau-positive},
put $S_j=\{i:i>j\}$ and $x=c_jt+\xi$. Divide $\tau$ by
$a_{S_j}\prod_{i\in S_j}r_i$. The logarithm of this divisor is affine
in $x$, so the profile is unchanged. For bounded $\xi$ the quotient is
\[
 1+\left(\prod_{i>j}\gamma_{ji}\right)e^{-2\beta_j(\xi-y_j)}
       +O(e^{-\nu t})
\]
for some $\nu>0$, with the same error order after any fixed positive
number of $x$ derivatives of the expansion. Indeed, every other
term contains either $r_i$ with $i<j$ or $r_i^{-1}$ with $i>j$.
Thus $y_j^+=y_j+(2\beta_j)^{-1}\sum_{i>j}\log\gamma_{ji}$.
Uniform bounds for all spatial derivatives follow from the weighted
representation in Lemma~\ref{multiterminal-localization} below.

Let $\mathcal U_Q(t,s)$ be the propagator of
$v_t+v_{xxx}+\partial_x(Qv)=0$. Differentiating the equation
up to order $k$ and integrating by parts in the highest derivative
bounds the derivative of the squared $H^k$ norm in absolute value
by $C_k\|Q\|_{W^{k+1,\infty}}\|v\|_{H^k}^2$. For smooth data,
Fourier truncations on $|\xi|\le n$ satisfy this estimate at
every order, since the projection is self-adjoint and commutes with
derivatives. Their discarded source
$(I-P_{\le n})\partial_x(Qv_n)$ tends to zero in $C_tH^k$ on
bounded intervals by the uniform $H^{k+2}$ bound. The difference
estimate gives a limit, and density extends the propagator to
$H^k$. We obtain, for every nonnegative integer $k$,
\[
 \|\mathcal U_Q(t,s)f\|_{H^k}\le e^{C_k|t-s|}\|f\|_{H^k}.
\]
Under $\sigma\in H^6$, the solution of \eqref{multiW} is
\[
 W(t)=\sum_{t_j\le t}z_j\mathcal U_Q(t,t_j)AQ(t_j)
       -m_1\int_0^t\mathcal U_Q(t,s)AQ(s)\,ds
\]
and belongs to $D([0,T];H^5)$ for every $T<\infty$. Equivalently,
\begin{align}
 W_t+W_{xxx}+\partial_x(QW)&=-m_1AQ,\qquad
 \Delta W(t_j)=z_jAQ(t_j).\label{linmulti5}
\end{align}

\subsection{Localization and dependence on the phases}

\begin{lemma}[Spatial decay and time integrability of spectral coefficients]
\label{multiterminal-localization}
Let $p=-Q/6$ be an exact KdV multisoliton with distinct parameters
$\beta_1,\ldots,\beta_N>0$, and set $c_i=4\beta_i^2$.
There exist phases $y_i\in\mathbb R$ and a constant
$C_\beta=C(\beta_1,\ldots,\beta_N)<\infty$ such that
\begin{equation}\label{multi-envelope}
 |p(t,x)|\leq C_\beta\sum_{i=1}^N
       e^{-2\beta_i|x-c_it-y_i|},\qquad (t,x)\in\mathbb R^2.
\end{equation}
For real $\sigma\in L^2(\mathbb R)$, define
\[
 b_j(t)=-\int_{\mathbb R}\sigma(x)p(t,x)
                         \partial_x(\psi_j(t,x)^2)\,dx,
 \qquad \|\psi_j(t)\|_2=1,
 \quad \mathcal H(p(t))\psi_j(t)=-\beta_j^2\psi_j(t).
\]
Thus $b_j(t)=\langle Ap(t),\psi_j(t)^2\rangle$ in the distributional
sense. Then
\begin{equation}\label{multi-b-L2}
 \int_0^\infty |b_j(t)|^2\,dt\leq C_\beta\|\sigma\|_2^2,
 \qquad 1\leq j\leq N.
\end{equation}
More precisely, with $k_i(x)=e^{-2\beta_i|x|}$ and
$f_i=|\sigma|*k_i$,
\begin{equation}\label{multi-b-tail}
 \int_T^\infty |b_j(t)|^2\,dt
 \leq C_\beta\sum_{i=1}^N\frac1{c_i}
          \int_{c_iT+y_i}^\infty |f_i(r)|^2\,dr
\end{equation}
for every $T\ge0$. The constants depend only on the spectral parameters.
\end{lemma}

\begin{proof}
Expanding the determinant in \cite[Definition~1.1]{KV2022} into
principal minors and applying the Cauchy determinant formula gives
\eqref{multi-tau-positive} after absorbing the factors
$(2\beta_i)^{-1}$ into the phases $y_i$. In particular, $a_S>0$
for every $S$.

For fixed $(t,x)$, set
\[
 w_S=\frac{a_S\prod_{i\in S}r_i}{\tau},\qquad
 B_S=\sum_{i\in S}\beta_i,\qquad
 \pi_i=\sum_{S\ni i}w_S,\qquad \overline B=\sum_Sw_SB_S.
\]
Since $w_S>0$ and $\sum_Sw_S=1$, differentiation and Cauchy--Schwarz give
\[
 \partial_x^2\log\tau=4\sum_Sw_S(B_S-\overline B)^2
 \le4N\sum_i\beta_i^2\pi_i(1-\pi_i),
 \qquad |p|=2\partial_x^2\log\tau.
\]
For $\rho_i=\prod_{k\ne i}\gamma_{ik}>0$,
\[
 \frac{\pi_i}{1-\pi_i}
 =r_i\,
 \frac{\displaystyle\sum_{S\subseteq\{1,\ldots,N\}\setminus\{i\}}
             a_{S\cup\{i\}}\prod_{k\in S}r_k}
      {\displaystyle\sum_{S\subseteq\{1,\ldots,N\}\setminus\{i\}}
             a_S\prod_{k\in S}r_k}.
\]
Since $\rho_i\le a_{S\cup\{i\}}/a_S\le1$,
\[
 \rho_i r_i\leq\frac{\pi_i}{1-\pi_i}\leq r_i,
 \qquad
 \pi_i(1-\pi_i)\leq\rho_i^{-1}\min\{r_i,r_i^{-1}\}
 =\rho_i^{-1}e^{-2\beta_i|x-c_it-y_i|}.
\]
This proves \eqref{multi-envelope} with a constant independent of the phases.
The same envelope, with a constant depending also on $k$, bounds
$|\partial_x^kp|$. In fact,
\[
 p=-4\sum_{S,U}w_Sw_U(B_S-B_U)^2,\qquad
 \partial_xw_S=-2(B_S-\overline B)w_S.
\]
All $B_S$ are bounded. Induction in the second identity gives
$|\partial_x^\ell w_S|\le C_{\ell,\beta}w_S$ since
$\overline B=\sum_S w_SB_S$. Differentiating the first identity
therefore gives $|\partial_x^kp|\le C_{k,\beta}|p|$.
In particular,
\[
 \sup_{t\geq0}\|p(t)\|_{H^k}\leq C_{k,\beta},\qquad
 \sup_{t\geq0}\|p(t)\|_\infty\leq C_\beta.
\]
The normalized eigenfunction satisfies
$\psi_{j,xx}=(p+\beta_j^2)\psi_j$, so
\[
 \sup_t\|\psi_j(t)\|_{H^2}\leq C_\beta,
 \qquad
 \sup_t\|\partial_x(\psi_j(t)^2)\|_\infty\leq C_\beta.
\]
Since $\sigma p\in L^1\cap L^2$, \eqref{multi-envelope} implies
\[
 |b_j(t)|\leq C_\beta\sum_{i=1}^N
     \int_{\mathbb R}|\sigma(x)|k_i(x-c_it-y_i)\,dx
 =C_\beta\sum_{i=1}^N f_i(c_it+y_i).
\]
Squaring and changing variables $r=c_it+y_i$ give
\eqref{multi-b-tail}. Young's inequality gives
\[
 \|f_i\|_2\leq\|\sigma\|_2\|k_i\|_1
 =\beta_i^{-1}\|\sigma\|_2,
\]
and hence \eqref{multi-b-L2}.
\end{proof}

\begin{remark}[Dependence of the limit on the soliton phase]\label{phase-terminal}
Take $M_2<\infty$ and $\sigma\in L^2(\mathbb R)$. For one soliton
write $p(t,x)=p_0(x-c_0t-y)$ with $c_0=4\beta^2$. Let $\psi_0$
be the normalized bound state for $p_0$ and put
\[
 F(a)=-\int_{\mathbb R}\sigma(x+a)p_0(x)(\psi_0^2)'(x)\,dx,
 \qquad
 \|F\|_2\le\|\sigma\|_2\|p_0(\psi_0^2)'\|_1.
\]
Thus $b_y(t)=F(c_0t+y)$ and $Z_y(t)=\int_0^t b_y(s)\,dL_s$.
By the Poisson isometry and martingale convergence,
\begin{align}
 \mathbb E|Z_y(\infty)-Z_y(t)|^2
 &=\frac{M_2}{c_0}\int_{c_0t+y}^{\infty}|F(a)|^2\,da,\nonumber\\
 \sup_{y\in\mathbb R}\mathbb E|Z_y(\infty)-Z_y(t)|^2
 &=\frac{M_2}{c_0}\|F\|_2^2.
 \label{phase-tail}
\end{align}
For each fixed $y$ the error tends to zero. If $M_2\|F\|_2^2>0$,
the convergence is not uniform in $y$ despite \eqref{multi-b-L2}.
\end{remark}

\begin{remark}[Linear response under periodic transport]\label{periodic-variance}
In the setting of Proposition~\ref{prop:critical}, the solitary wave
repeatedly crosses the same spatial period $P$. Although
$\sigma\notin L^2(\mathbb R)$, the coefficient in \eqref{specintegrand5}
is bounded. Indeed, with $Q(t)=Q_{y+c_0t}$, the identity
$\psi_1(t)^2=Q(t)/(24\beta)$ and integration by parts give
\[
 b_y(t)=-\frac{1}{288\beta}\int_{\mathbb R}\sigma'(x)Q(t,x)^2\,dx
       =4\beta^2 e^{-2}G(y+c_0t)
\]
by \eqref{periodic-response}. Define
$Z_y(T)=\int_0^T b_y(t)\,dL_t$ for finite $T$. Since $M_2=1$,
the Poisson isometry and \eqref{periodic-average} yield
\[
 \mathbb E|Z_y(T)|^2
 =\int_0^T b_y(t)^2\,dt=C_{\sigma,\beta}T+O(1),\qquad
 C_{\sigma,\beta}=\frac{16\beta^4 e^{-4}}{P}\int_0^P G(v)^2\,dv>0.
\]
Only the final incomplete period contributes to the remainder,
which is uniform in $y$ and vanishes when $c_0T/P$ is an integer.
In contrast, \eqref{multi-b-L2} bounds the variance for all time
when $\sigma\in L^2(\mathbb R)$ and $M_2<\infty$.
This comparison concerns the linear response alone. The periodic
field lies outside the $H^6(\mathbb R)$ hypothesis of
Theorem~\ref{logresponse}. The nonlinear exit estimate on the
$\epsilon^{-2}$ scale follows from the stopped determinant argument
in Section~\ref{sec:critical}.
\end{remark}

\subsection{The spectral response on logarithmic intervals}\label{sec:spec-limit}

\begin{proof}[Proof of Theorem~\ref{logresponse}]
\leavevmode\phantomsection\label{pf:logresponse}%
\emph{Expansion of the solution.}
For $\omega\in\Omega_0$ from \eqref{common-noise-event}, construct
$u^\epsilon$ for all $\epsilon$ using the same sequence of marks.
Put $d=u^\epsilon-Q$ and
\[
 V(t)=|m_1|t+\sum_{t_j\leq t}|z_j|,\qquad
 \rho_\epsilon=\inf\{t\geq0:\|d(t)\|_{H^4}\geq1\}.
\]
Between jumps,
\[
 d_t+d_{xxx}+\partial_x(Qd)+dd_x+\epsilon m_1Ad
 =-\epsilon m_1AQ.
\]
For integers $0\leq k\leq4$ and $b\in\mathbb R$,
\[
 \|T_bf\|_{H^k}\leq e^{C|b|}\|f\|_{H^k},
 \quad
 \|(T_b-I)f\|_{H^k}\leq C|b|e^{C|b|}\|f\|_{H^{k+1}},
\]
and
\[
 \|(T_b-I-bA)Q(t)\|_{H^3}\leq Cb^2e^{C|b|}.
\]
Here the constants follow from $\sigma\in H^6$ and
$\sup_t\|Q(t)\|_{H^6}<\infty$.

On every interval $I$ between jumps, Theorem~\ref{th1} gives
$d\in C(I;H^5)$. Set
\[
 F_d=-\partial_x(Qd)-dd_x-\epsilon m_1A(d+Q)
      \in C(I;H^4).
\]
The equation implies $S(-t)d(t)\in C^1(I;H^4)$ and
\begin{equation}\label{log-energy-identity}
 \frac{d}{dt}\bigl(S(-t)d(t)\bigr)=S(-t)F_d(t),
 \qquad
 \frac12\frac{d}{dt}\|d(t)\|_{H^4}^2=(d(t),F_d(t))_{H^4}.
\end{equation}
For $t<\rho_\epsilon$ integration by parts gives
\begin{align*}
 \tfrac12\frac{d}{dt}\|d\|_{H^4}^2
 &\leq C\|Q\|_{H^6}\|d\|_{H^4}^2
 +C\|d_x\|_\infty\|d\|_{H^4}^2\\
 &\quad+C|\epsilon m_1|\|\sigma\|_{H^6}
   \big(\|d\|_{H^4}^2+\|Q\|_{H^5}\|d\|_{H^4}\big).
\end{align*}
Thus, using a regularized norm at $d=0$,
\[
 \frac{d}{dt}\|d\|_{H^4}
 \leq C(1+|\epsilon m_1|)\|d\|_{H^4}+C|\epsilon m_1|.
\]
At a jump $b=\epsilon z_j$,
\[
 d(t_j)=T_bd(t_j-)+(T_b-I)Q(t_j).
\]
The jump bound involves only $d(t_j-)$ and therefore also applies
at $t_j=\rho_\epsilon$. Gronwall's inequality on successive intervals
and the jump estimates give, for $0\leq t\leq\rho_\epsilon$,
\begin{equation}\label{logd5}
 D(t):=\sup_{s\leq t}\|d(s)\|_{H^4}
 \leq C|\epsilon|(1+V(t))e^{C(t+|\epsilon|V(t))}.
\end{equation}

For $e=d-\epsilon W$ we have
\[
 e_t+e_{xxx}+\partial_x(Qe)=-dd_x-\epsilon m_1Ad
\]
between jumps and, with $b=\epsilon z_j$,
\[
 e(t_j)=e(t_j-)+(T_b-I)d(t_j-)+(T_b-I-bA)Q(t_j).
\]
The linearized propagator has $H^3$ norm at most $e^{C(t-s)}$.
For $t\leq\rho_\epsilon$, Duhamel's formula and \eqref{logd5} yield
\begin{align*}
 \sup_{s\leq t}\|e(s)\|_{H^3}+D(t)^2
 &\leq C\left[(1+t)D(t)^2+|\epsilon|V(t)D(t)
                  +\epsilon^2V(t)^2\right]e^{C(t+|\epsilon|V(t))}\\
 &\leq C\epsilon^2(1+t+V(t))^3e^{C(t+|\epsilon|V(t))}.
\end{align*}
By the strong law for the compound Poisson process
$\sum_{t_j\le t}|z_j|$, we may restrict $\Omega_0$ to a single
event of probability one on which
\[
 \frac{V(t)}t\longrightarrow |m_1|+M_1
 \quad(t\to\infty),\qquad
 V(t)\leq C(\omega)+(1+|m_1|+M_1)t.
\]
Take $C$ to dominate the constants in both exponents and choose
$a_*>0$ with $Ca_*<1/2$. For $T_\epsilon=a_*\log(1/|\epsilon|)$,
monotonicity of $V$ and \eqref{logd5} imply
\[
 D(T_\epsilon\wedge\rho_\epsilon)
 \leq C_\omega|\epsilon|^{1-Ca_*}(1+T_\epsilon)
            e^{C|\epsilon|V(T_\epsilon)}\longrightarrow0.
\]
On $\{\rho_\epsilon\leq T_\epsilon\}$, right continuity would give
$D(T_\epsilon\wedge\rho_\epsilon)\geq1$. Hence almost surely
$\rho_\epsilon>T_\epsilon$ for all sufficiently small $|\epsilon|$.
The estimate for $e$ now gives
\[
 \frac1{|\epsilon|}\left(\sup_{t\leq T_\epsilon}\|e(t)\|_{H^3}
 +D(T_\epsilon)^2\right)
 \leq C_\omega |\epsilon|^{1-Ca_*}(1+T_\epsilon)^3
                  e^{C|\epsilon|V(T_\epsilon)}\longrightarrow0.
\]
\smallskip
\noindent\emph{Selection of the spectral branch.}
For $r\in I_j$, the functions $\widehat\mu_j$ in \eqref{measurable-eigenvalue}
satisfy
\[
 \mathcal E_j\cap\{\widehat\mu_j<r\}
 =\mathcal E_j\cap
   \{v:\operatorname{rank}\mathbf1_{I_j\cap(-\infty,r)}
                     (\mathcal H(v))\ge1\}.
\]
Lemma~\ref{rough-spectrum} gives the Borel measurability of
$\widehat\mu_j$ and hence of $\mu_j^\epsilon(T_\epsilon)$.

Set $\mu_j=-\beta_j^2$ and choose $\rho_j>0$ so that
$[\mu_j-2\rho_j,\mu_j+2\rho_j]\subset I_j$.
The spectrum of $\mathcal H(p(t))$ is the fixed set
$\{\mu_1,\ldots,\mu_N\}\cup[0,\infty)$. Thus the compact set
\[
 \bigl(\overline I_j\setminus(\mu_j-\rho_j,\mu_j+\rho_j)\bigr)
       \ \cup\ \{\zeta\in\mathbb C:|\zeta-\mu_j|=\rho_j\}
\]
has a positive distance from it, uniformly in $t$. For real
$h\in L^\infty$ with norm less than half this distance, a Neumann
series puts this entire set in the perturbed resolvent set.
In particular, no additional spectrum in $I_j$ can lie outside
the circle. The Riesz projection formula on the circle and the
resolvent identity
\begin{align*}
 &(\mathcal H(p+h)-\zeta)^{-1}-(\mathcal H(p)-\zeta)^{-1}\\
 &\qquad=-(\mathcal H(p+h)-\zeta)^{-1}h(\mathcal H(p)-\zeta)^{-1}
\end{align*}
show that the perturbed projection has rank one. For its normalized
real eigenfunction $\psi_{j,h}$ with $(\psi_{j,h},\psi_j)>0$,
\begin{align*}
 \|\psi_{j,h}-\psi_j\|_2&\leq C\|h\|_\infty,\\
 (\mu_j(p+h)-\mu_j)(\psi_j,\psi_{j,h})&=(\psi_j,h\psi_{j,h}).
\end{align*}
Consequently, uniformly in $t$,
\begin{equation}\label{eigpert}
 \mu_j(p(t)+h)-\mu_j
 =(\psi_j(t)^2,h)+O(\|h\|_\infty^2).
\end{equation}
With $h=p^\epsilon-p$ and $v=-W/6$, \eqref{logfield5} implies
\[
 \sup_{t\leq T_\epsilon}\|h(t)\|_\infty^2=o(|\epsilon|),
 \qquad
 \sup_{t\leq T_\epsilon}\|h(t)/\epsilon-v(t)\|_\infty=o(1).
\]
In particular, the resolvent estimate applies simultaneously for
all $j$ and $t\le T_\epsilon$ once $|\epsilon|$ is small. This
proves the rank assertion and identifies $\widehat\mu_j$ with the
perturbed eigenvalue.

\smallskip
\noindent\emph{The linear spectral response.}
The coefficient $b_j$ in \eqref{specintegrand5} can be computed
directly on the smooth orbit. Using $\psi_j''=(p+\beta_j^2)\psi_j$
and integrating by parts gives
\[
 b_j=-2\int_{\mathbb R}\sigma p\,\psi_j\psi_j'\,dx
     =\int_{\mathbb R}\sigma'
       \bigl(|\psi_j'|^2-\beta_j^2|\psi_j|^2\bigr)\,dx .
\]
Appendix~\ref{app:branch} treats the corresponding local derivative
for rough potentials. Here we choose the normalized
eigenfunctions to satisfy the Lax equation \cite{LaxPairs5},
\[
 \psi_{j,t}=-4\psi_{j,xxx}+6p\psi_{j,x}+3p_x\psi_j,
 \qquad \psi_{j,xx}=(p+\beta_j^2)\psi_j.
\]
Indeed, the skew-adjoint Lax evolution preserves the normalization
and intertwines the two Schr\"odinger operators. Alternatively,
differentiate the eigenvalue equation. The Lax identity puts the
difference between $\psi_{j,t}$ and the displayed right-hand side
in the eigenspace, and both are orthogonal to $\psi_j$ by
normalization and integration by parts. Consequently
$(\psi_j^2)_t=-(\psi_j^2)_{xxx}+6p(\psi_j^2)_x$, whereas
\[
 dv=\big[-v_{xxx}+6(pv)_x-m_1Ap\big]dt
       +\sum_k z_kAp(t_k)\delta_{t_k}.
\]
The two third-derivative terms cancel in the pairing, as do
$6(p(\psi_j^2)_x,v)$ and $6(\psi_j^2,(pv)_x)$. Since $\psi_j^2$ is
continuous at the jump times, the product rule yields
\[
 d(\psi_j^2,v)=(\psi_j^2,Ap)\,dL_t=b_j(t)\,dL_t,
 \qquad (\psi_j(0)^2,v(0))=0.
\]
Hence $(\psi_j(t)^2,v(t))=Z_j(t)$, and \eqref{eigpert} gives
\eqref{specfirsteq5}.

\smallskip
\noindent\emph{Limit of the linear response.}
Assume $M_2<\infty$. By the compensated Poisson isometry and
Lemma~\ref{multiterminal-localization},
\[
 \sup_{t\geq0}\mathbb E|Z_j(t)|^2
 =M_2\int_0^\infty |b_j(s)|^2\,ds
 \leq C_\beta M_2\|\sigma\|_2^2<\infty.
\]
Thus $Z_j(t)\to Z_j(\infty)$ almost surely and in $L^2$.
The isometry on $[0,t]$ and $[t,\infty)$ gives
\eqref{multiterminal-cov}. On the common event of convergence for
all $j$, \eqref{specfirsteq5} and $T_\epsilon\to\infty$ imply
\[
 \epsilon^{-1}\bigl(\mu_j^\epsilon(T_\epsilon)+\beta_j^2\bigr)
 =Z_j(T_\epsilon)+o(1)\longrightarrow Z_j(\infty)
 \qquad\text{as }\epsilon\to0 .
\]
The error in this last step is pathwise.
\end{proof}

\subsection{Peaks after separation}

For the fixed multisoliton, choose $t_{\rm sep}$ so large that the
intervals containing the local maxima of the separated solitons are disjoint.
For $t\geq t_{\rm sep}$, let $y_j(t)$ denote the position of the
local maximum of $Q(t)$ near $c_jt+y_j^+$. By the $C^2$ convergence above and
$\varphi_{c_j}''(0)<0$, we may choose $h,\gamma>0$ and increase $t_{\rm sep}$
so that, for $t\geq t_{\rm sep}$ and $1\leq j\leq N$,
\begin{align*}
 Q_{xx}(t,x)&\leq-\gamma,\qquad |x-y_j(t)|\leq h,\\
 Q_x(t,y_j(t)-h)&\geq\gamma h,\qquad
 Q_x(t,y_j(t)+h)\leq-\gamma h.
\end{align*}
When it exists, let $y_j^\epsilon(t)$ be the unique critical point of
$u^\epsilon(t)$ in $(y_j(t)-h,y_j(t)+h)$, and set
$h_j^\epsilon(t)=u^\epsilon(t,y_j^\epsilon(t))$ and
$h_j(t)=Q(t,y_j(t))$.

\begin{corollary}[Positions and heights of separated solitary waves]\label{peakresponse}
Assume the hypotheses of Theorem~\ref{logresponse}, and set
$I_\epsilon=[t_{\rm sep},T_\epsilon]$. Almost surely, for all sufficiently
small $|\epsilon|$, each $y_j^\epsilon(t)$ is well defined on $I_\epsilon$.
Uniformly for $t\in I_\epsilon$ and $1\le j\le N$,
\begin{align*}
 \frac{y_j^\epsilon(t)-y_j(t)}{\epsilon}
       +\frac{W_x(t,y_j(t))}{Q_{xx}(t,y_j(t))}&\longrightarrow 0,\\
 \frac{h_j^\epsilon(t)-h_j(t)}{\epsilon}-W(t,y_j(t))&\longrightarrow 0 .
\end{align*}
\end{corollary}
\begin{proof}
Let $d=u^\epsilon-Q$. Uniform concavity and the endpoint derivative
bounds follow from
\[
 \sup_{t\leq T_\epsilon}\|d(t)\|_{C^2}\leq C\sup_{t\leq T_\epsilon}\|d(t)\|_{H^4}
 =o(|\epsilon|^{1/2}).
\]
The mean value theorem and the curvature bound give
$|y_j^\epsilon-y_j|\le 2\|d_x\|_\infty/\gamma$. Using also the
uniform bound on $Q_{xxx}$, the critical-point equation gives
\begin{align*}
 0&=u_x^\epsilon(t,y_j^\epsilon)
 =Q_{xx}(t,y_j)(y_j^\epsilon-y_j)
   +d_x(t,y_j)+O(\|d(t)\|_{C^2}^2),\\
 u^\epsilon(t,y_j^\epsilon)-Q(t,y_j)
 &=d(t,y_j)+O(\|d(t)\|_{C^2}^2).
\end{align*}
Divide by $\epsilon$ and use \eqref{logfield5}.
\end{proof}

\medskip

\appendix

\section{Further pathwise estimates}\label{appendix-pathwise}
We derive moment and finite-time estimates from Section~\ref{s3},
then retain the tail integrals in Lemma~\ref{lem:compensation} to
treat orbital stability under (H) alone.

\subsection{Moment bounds and small-noise convergence}
By \eqref{massdet} and \eqref{flowL2}, for the solutions at nonnegative regularity,
\begin{equation}\label{pathmass}
 \sup_{t\leq T}\|u(t)\|_2^2\leq \|u_0\|_2^2
 \exp\left(|\epsilon|\|\sigma'\|_\infty
       [|m_1|T+\sum_{t_j\leq T}|z_j|]\right).
\end{equation}

\begin{corollary}[Negative Sobolev moments]\label{negmom4}
Assume the hypotheses of Theorem~\ref{th1}(i) with $-3/4\le s<0$,
or those of Theorem~\ref{th2g} with $-1\le s<0$.
For each $p>0$, there exist $C_{s,p},c_{s,p}>0$ such that, if
\[
 d=c_{s,p}|\epsilon|\|\sigma'\|_\infty,\qquad
 \int_{\mathcal Z}(e^{d|z|}-1)\,\vartheta(dz)<\infty,
\]
then
\begin{align*}
 \mathbb E\sup_{t\leq T}\|u(t)\|_{H^s}^p
 &\leq C_{s,p}(1+\|u_0\|_{H^{-1}}^2)^{-sp}\|u_0\|_{H^s}^p\\
 &\quad\times\exp\left\{T\left[d|m_1|+\int(e^{d|z|}-1)\vartheta(dz)\right]\right\}.
\end{align*}

\end{corollary}
\begin{proof}
Equations~\eqref{paths4} and~\eqref{kchoice4} give
\[
 \sup_{t\le T}\|u(t)\|_{H^s}^p
 \le C_{s,p}(1+\|u_0\|_{H^{-1}}^2)^{-sp}\|u_0\|_{H^s}^p
 e^{d(|m_1|T+\sum_{t_j\le T}|z_j|)}.
\]
Now apply
\[
 \mathbb E\exp\!\left(d\sum_{t_j\le T}|z_j|\right)
 =\exp\!\left(T\int_{\mathcal Z}(e^{d|z|}-1)\,\vartheta(dz)\right).
\]
\end{proof}

\begin{corollary}[Small-noise convergence]\label{zeronoise}
Assume (H), $u_0\in H^s$, and either
\begin{align*}
 &-3/4\le s<0,\qquad\sigma\in H^{s+3/2}\cap W^{1,\infty},\\
 \text{or}\qquad&-1\le s\le0,\qquad m_1=0,\qquad\sigma\in W^{1,\infty}.
\end{align*}
Couple the solutions by the same Poisson random measure, and let $U(t)$
be the deterministic KdV solution with datum $u_0$. For every $T<\infty$,
almost surely,
\[
 \sup_{0\leq t\leq T}\|u^\epsilon(t)-U(t)\|_{H^s}\longrightarrow0
 \quad\text{as }\epsilon\to0.
\]
The convergence also holds in $L^2$ on every compact spacetime subset.
\end{corollary}
\begin{proof}
Fix $\omega\in\Omega_0$. If $m_1\ne0$, use Proposition~\ref{forcedglobal}
on each interval between jumps with
\[
 B=\epsilon m_1\sigma\longrightarrow0
 \quad\text{in }H^{s+3/2},\qquad
 \sup_{|\epsilon|\le1}\|B\|_{W^{1,\infty}}<\infty.
\]
If $m_1=0$, use the deterministic KdV flow as in
Theorem~\ref{th2g}. For each fixed mark,
\[
 T_{\epsilon z_j}v\longrightarrow v\quad\text{in }H^s,
 \qquad \sup_{|\epsilon|\le1}\|T_{\epsilon z_j}\|_{H^s\to H^s}<\infty.
\]
The uniform operator bound propagates convergence across each jump. Iteration proves uniform convergence
in $H^s$ on $[0,T]$. Local spacetime convergence follows on each
interval from Proposition~\ref{forcedglobal} when $m_1\ne0$ and
from \cite[Proposition~7.2]{KillipVisan2019} when $m_1=0$.
\end{proof}

\begin{corollary}[Rate of convergence]\label{zerorate4}
Assume (H), $-3/4\le s<0$, $0<\theta\le1$, $\sigma\in H^2$, and
$u_0\in H^{s+\theta}$. For every $T<\infty$ and $\omega\in\Omega_0$
there exists a constant
$C_{T,\omega}<\infty$, independent of $|\epsilon|\le1$, such that
\begin{equation}\label{zerorateeq4}
 \sup_{t\leq T}\|u^\epsilon(t)-U(t)\|_{H^s}\leq C_{T,\omega}|\epsilon|^\theta.
\end{equation}
In particular, the rate is $O_{T,\omega}(|\epsilon|)$ for $u_0\in H^{s+1}$.
\end{corollary}
\begin{proof}
Multiplication by $\sigma\in H^2$ is bounded on $H^{s+1}$, so
\[
 \|Av\|_{H^s}\le C\|\sigma\|_{H^2}\|v\|_{H^{s+1}}.
\]
For smooth $v$ the group identity holds in $L^2$, hence in
$H^s$, by Lemma~\ref{flowbounds}. By density in $H^{s+1}$, the bound on $A$
and Lemma~\ref{negtransport}, it extends to all $v\in H^{s+1}$.
It follows that
\begin{align*}
 \|(T_a-I)v\|_{H^s}&\le C|a|e^{C|a|}\|v\|_{H^{s+1}},\\
 \|(T_a-I)v\|_{H^s}&\le Ce^{C|a|}\|v\|_{H^s}.
\end{align*}
Interpolation yields
\[
 \|(T_a-I)v\|_{H^s}
 \le C|a|^\theta e^{C|a|}\|v\|_{H^{s+\theta}}.
\]
Since $-3/4\leq s+\theta<1$, Proposition~\ref{forcedglobal}
or~\ref{det}, applied with $B=0$, gives persistence of
$H^{s+\theta}$ regularity for $U$. Together with \eqref{paths4},
this yields
\[
 \sup_{t\le T}\|U(t)\|_{H^{s+\theta}}
 +\sup_{|\epsilon|\le1}\sup_{t\le T}\|u^\epsilon(t)\|_{H^s}
 \le C_{T,\omega}.
\]
Moreover,
\[
 \|B\|_{H^{s+3/2}}\le C|\epsilon|,\qquad
 \|B\|_{W^{1,\infty}}\le C.
\]
For $e^\epsilon(t)=\|u^\epsilon(t)-U(t)\|_{H^s}$,
Proposition~\ref{forcedglobal} gives, between two successive jumps,
\[
 \sup_{t\in[a,b]}e^\epsilon(t)
 \le C_{T,\omega}\bigl(e^\epsilon(a)+|\epsilon|\bigr).
\]
At $t_j$,
\[
 e^\epsilon(t_j)\le e^{C|\epsilon z_j|}e^\epsilon(t_j-)
 +C|\epsilon z_j|^\theta e^{C|\epsilon z_j|}
                  \|U(t_j)\|_{H^{s+\theta}}.
\]
Iteration and $|\epsilon|\le|\epsilon|^\theta$ prove \eqref{zerorateeq4}.
\end{proof}

\subsection{Finite-time multisoliton estimates}
\label{finite-jumps}

Write $\mathcal M=\mathcal M_{\boldsymbol\beta}$ and let $\Phi(t)$
denote the deterministic KdV flow.

\begin{proposition}[Finitely many small jumps with zero signed first moment]\label{multistab}
Assume the hypotheses of Theorem~\ref{th2g}. For each $\alpha>0$ and
integer $K\ge0$, there exist $\delta,\rho>0$ such that
$d_{-1}(u_0,\mathcal M)<\delta$ and $0<|\epsilon|\le1$ imply
\[
 \mathbb P\left(\sup_{t\leq T}d_{-1}(u(t),\mathcal M)\geq\alpha\right)
 \leq \mathbb P(\mathcal N_T>K)+T\,\vartheta\{|z|>\rho/|\epsilon|\},
\]
where $\mathcal N_T=N_T$ has Poisson law with mean $\lambda T$.
The constants are uniform in $T$ and the phases. For $u_0\in\mathcal M$
the probability tends to zero at each fixed $T$ as $\epsilon\to0$.
\end{proposition}
\begin{proof}
Put $d(v)=d_{-1}(v,\mathcal M)$ and
$\omega(r)=\sup_{d(v)\le r,\,t\ge0}d(\Phi(t)v)$.
By \cite[Theorem~1.2]{KV2022}, $\omega(r)\to0$ as $r\downarrow0$.
For $q\in\mathcal M$, $\|Aq\|_{H^{-1}}\le\|\sigma\|_\infty\|q\|_2$
is uniformly bounded. Integrating $T_bAq$ from $0$ to $a$ and
using Lemma~\ref{negtransport} yields
$d(T_av)\le e^{C|a|}(d(v)+C|a|)$.
Define $r_0=\delta$ and
$r_{j+1}=e^{C\rho}(\omega(r_j)+C\rho)$ for $j<K$.
For fixed $K$ all $\omega(r_j)$, $0\le j\le K$, are below $\alpha/2$
if $\delta,\rho$ are small enough. With at most $K$ jumps and
$|\epsilon z_j|\le\rho$, induction bounds the distance at the
$j$th restart by $r_j$ and until the next jump by $\omega(r_j)$.
A union bound gives the claim. For exact data let $\epsilon\to0$
and then $K\to\infty$.
\end{proof}

\begin{corollary}[Finite-time multisoliton stability for general marks]\label{multigen4}
Assume (H), $-3/4\le s<0$ and $\sigma\in H^2$. Set
$d_s(v,\mathcal M)=\inf_{q\in\mathcal M}\|v-q\|_{H^s}$.
For each $T<\infty$ and $\omega\in\Omega_0$, there exists
$C_{T,\omega}<\infty$ such that $d_s(u_0,\mathcal M)\le1$ implies
\[
 \sup_{t\leq T}d_s(u^\epsilon(t),\mathcal M)
 \leq C_{T,\omega}\big(d_s(u_0,\mathcal M)+|\epsilon|\big),
 \qquad |\epsilon|\leq1.
\]
The constant is uniform over the phases and the stated initial data.
For $u_0\in\mathcal M$, the distance therefore tends to zero almost surely
on each finite time interval.
\end{corollary}
\begin{proof}
By Lemma~\ref{multiterminal-localization}, $\Phi(t)q\in\mathcal M$
is uniformly bounded in $H^{s+1}$ for $q\in\mathcal M$. The proof of
Corollary~\ref{zerorate4} with $\theta=1$ therefore gives
$\sup_{t\le T}\|u^\epsilon(t;q)-\Phi(t)q\|_{H^s}\le C_{T,\omega}|\epsilon|$
uniformly in $q$. For $\|u_0-q\|_{H^s}\le2$, Propositions~\ref{pathdet}
and~\ref{forcedglobal} and Lemma~\ref{negtransport} bound the effect
of the initial perturbation by $C_{T,\omega}\|u_0-q\|_{H^s}$.
Take the infimum over such $q$.
\end{proof}

\Needspace{6\baselineskip}
\subsection{Orbital stability without a second moment}
The truncation argument also gives a bound that retains the
dependence on the tail of the jump measure.

\begin{corollary}[Orbital stability under a finite absolute moment]
\label{tail-orbital}
Assume (H) and either alternative in \eqref{stability-data}.
Let $\Psi$ be as in \eqref{tail-budget}.
For every $\alpha>0$ there are constants $\delta,C>0$ with the
same dependencies as in Theorem~\ref{orbital-long} such that, for
$0<|\epsilon|\le1$, $T>0$ and
$d_{-1}(u_0,\mathcal M_{\boldsymbol\beta})<\delta$,
\[
 \mathbb P\!\left\{\sup_{t\le T}
 d_{-1}(u^\epsilon(t),\mathcal M_{\boldsymbol\beta})\ge\alpha\right\}
 \le\min\{1,CT\Psi(\epsilon)\}.
\]
If $1\le p\le2$ and $M_p=\int_{\mathcal Z}|z|^p\,\vartheta(dz)<\infty$,
then $\Psi(\epsilon)\le|\epsilon|^p M_p$. For each fixed such
measure and $1\le p<2$,
\begin{equation}\label{tail-scale}
 \Psi(\epsilon)=o(|\epsilon|^p),\qquad
 T_\epsilon=O(|\epsilon|^{-p})
 \quad\Longrightarrow\quad P_\alpha^\epsilon(T_\epsilon)\to0 .
\end{equation}
\end{corollary}
\begin{proof}
Use the stopping rule and the initial tolerance from the proof of
Theorem~\ref{orbital-long}. By Lemma~\ref{lem:compensation} the
bounds for the logarithm, all determinant tests and the omitted
marks hold with $y_T=T\Psi(\epsilon)$ in place of $x_T$, under (H)
alone. Thus \eqref{rough-exit} and \eqref{orbital-finite-mart}
give the asserted estimate for $y_T\le1$. For $y_T>1$ take $C\ge1$.

For $x\ge0$ we have $\min\{x^2,x\}\le x^p$ when $1\le p\le2$.
Consequently
\[
 0\le\frac{\min\{|\epsilon z|^2,|\epsilon z|\}}{|\epsilon|^p}
      \le |z|^p.
\]
For $p<2$ the quotient tends to zero at each fixed $z$. Dominated
convergence gives \eqref{tail-scale}. At $p=2$ the quotient tends to
$z^2$, so $\Psi(\epsilon)/\epsilon^2\to M_2$ when $M_2<\infty$.
Proposition~\ref{prop:critical} shows why the conclusion about
$T_\epsilon$ cannot simply be extended to $p=2$.
\end{proof}

\section{Local dynamics of an isolated eigenvalue}\label{app:branch}
For an arbitrary $H^{-1}$ potential we can follow a simple negative
eigenvalue locally without linearizing about a soliton. The resulting
equation holds until the potential leaves a neighborhood of its
initial value. This localization differs from both the spectral
windows of Theorem~\ref{specconf5} and the expanding time
interval of Theorem~\ref{logresponse}.

\subsection{Differentiation along the transport group}
\begin{proposition}[Transport of an isolated negative eigenvalue]
\label{rough-eigen-transport}
Let $q_*\in H^{-1}(\mathbb R)$ be real, let
$\mu_*=-\beta_*^2<0$ be an eigenvalue of $\mathcal H(q_*)$, and
let $\sigma\in W^{2,\infty}(\mathbb R)$ be real. There are
neighborhoods $\mathcal U\subset\mathcal V$ of $q_*$ in the real
space $H^{-1}$ and a bounded interval $I\Subset(-\infty,0)$
such that $\mathcal H(q)$ has exactly one eigenvalue $\mu(q)$ in
$I$ for $q\in\mathcal V$. It is simple. Write
$\mu(q)=-\beta(q)^2$ and choose a real normalized eigenfunction
$\psi(q)\in H^1$, with a consistent choice of sign on
$\mathcal V$. Then $q\mapsto\mu(q)$ and $q\mapsto\psi(q)$
are locally Lipschitz from $H^{-1}$ to $\mathbb R$ and $H^1$,
respectively. In particular,
\begin{equation}\label{rough-eigen-B}
 B_\sigma(q)
 =\int_{\mathbb R}\sigma'(x)
       \bigl(|\psi'(q,x)|^2-\beta(q)^2|\psi(q,x)|^2\bigr)\,dx
\end{equation}
is well defined, independent of the sign of $\psi$, and locally
Lipschitz on $\mathcal V$. After shrinking this neighborhood,
\begin{equation}\label{rough-eigen-B-cont}
 |B_\sigma(q)-B_\tau(v)|
 \le C\bigl(\|\sigma'\|_\infty\|q-v\|_{H^{-1}}
                 +\|\sigma'-\tau'\|_\infty\bigr),
 \qquad q,v\in\mathcal V,
\end{equation}
for any real $\tau\in W^{1,\infty}$, where $B_\tau$ uses the same spectral branch and
$C$ depends on the spectral neighborhood, not on $\sigma$ or $\tau$.

There are $a_0>0$ and $C_0<\infty$ such that
$T_a\mathcal U\subset\mathcal V$ for $|a|\le a_0$ and
\begin{align}
 \left.\frac{d}{da}\mu(T_aq)\right|_{a=0}
   &=B_\sigma(q),\label{rough-eigen-derivative}\\
 |\mu(T_aq)-\mu(q)-aB_\sigma(q)|
   &\le C_0a^2,
 \qquad q\in\mathcal U,\quad |a|\le a_0.
 \label{rough-eigen-second}
\end{align}
More generally, on any transport interval on which this negative
eigenvalue can be continued, the continued branch is $C^1$ and
\begin{equation}\label{rough-eigen-path}
 \mu(T_aq)-\mu(q)=\int_0^a B_\sigma(T_rq)\,dr.
\end{equation}
Here $B_\sigma$ is evaluated on the continued branch.
\end{proposition}

\begin{proof}
Choose $k$ and a neighborhood of $q_*$ such that
$\sup_q\|K_k(q)\|<1/2$. Let $\Gamma\subset\{\Re z<0\}$ be a
small circle enclosing only $\mu_*$, and put
\[
 F_q(z)=I+K_k(q)-(z+k^2)R_k.
\]
The form resolvent identity is
\begin{equation}\label{rough-eigen-form-resolvent}
 (\mathcal H(q)-z)^{-1}
   =R_k^{1/2}F_q(z)^{-1}R_k^{1/2}.
\end{equation}
For $z\in\Gamma$, the operator $F_{q_*}(z)$ is an invertible
compact perturbation of $I-(z+k^2)R_k$. The inverse identity and
a Neumann series give, on a smaller neighborhood,
\[
 \sup_{z\in\Gamma}
 \|F_q(z)^{-1}-F_v(z)^{-1}\|
       \le C\|q-v\|_{H^{-1}}.
\]
Formula \eqref{rough-eigen-form-resolvent} gives the same
estimate in $\mathcal L(H^{-1},H^1)$. The rank-one Riesz
projections therefore satisfy
\[
 \|P(q)-P(v)\|_{\mathcal L(L^2,H^1)}
 \le C\|q-v\|_{H^{-1}}.
\]
For a normalized real eigenfunction $\psi_*$ at $q_*$, set
\[
 \psi(q)=\frac{P(q)\psi_*}{\|P(q)\psi_*\|_2}.
\]
The denominator is bounded away from zero after shrinking the
neighborhood. This proves the $H^1$ Lipschitz estimate. The identity
\[
 \mu(q)=\|\psi'(q)\|_2^2
             +\langle q,|\psi(q)|^2\rangle
\]
and the algebra property of $H^1(\mathbb R)$ give the corresponding
estimates for $\mu$, $\beta$ and $B_\sigma$. Fix this neighborhood
$\mathcal V$ and an interval $I\Subset(-\infty,0)$ containing
only the selected eigenvalue.

For the transport derivative, use the operators
$Q_{a,\kappa}$ and $E_{a,\kappa}=Q_{a,\kappa}Q_{a,\kappa}^*$
from Lemma~\ref{detcong} and Proposition~\ref{transport-second}, and set
\[
 S(a,\kappa;q)=E_{a,\kappa}^{1/2}
                   K_\kappa(q)E_{a,\kappa}^{1/2}.
\]
This is a compact self-adjoint operator for real $a,\kappa$.
The operator $U_{a,\kappa}=E_{a,\kappa}^{-1/2}Q_{a,\kappa}$
is unitary, and the congruence identity gives
\begin{equation}\label{rough-eigen-unitary}
 K_\kappa(T_aq)
     =U_{a,\kappa}^*S(a,\kappa;q)U_{a,\kappa}.
\end{equation}
In particular, the two operators have the same eigenvalues.
By \eqref{Eexpand} and the bounded functional calculus,
\begin{equation}\label{rough-eigen-S-expand}
 S(a,\kappa;q)
 =K_\kappa(q)+aL_\kappa(q)+O(a^2\|K_\kappa(q)\|),
 \qquad
 L_\kappa(q)=\tfrac12
       \bigl(\dot E_{\kappa}K_\kappa(q)
                         +K_\kappa(q)\dot E_{\kappa}\bigr).
\end{equation}
The remainder is in operator norm, uniformly for $\kappa$ in a
compact positive interval. The formula
\eqref{Einverse-form} also shows that $E_{a,\kappa}$ is
$C^1$ in $a$ in operator norm and smooth in $\kappa$.
Since $\sigma'$ is Lipschitz, the derivatives in $a$ of the
Jacobian coefficients are continuous in $L^\infty$.

Fix $q\in\mathcal V$, abbreviate $\beta=\beta(q)$, and put
\[
 g=R_\beta^{-1/2}\psi(q),\qquad
 n=\|g\|_2^2=\|\psi'(q)\|_2^2+\beta^2.
\]
Then $K_\beta(q)g=-g$. Denote by $\nu(a,\kappa;q)$ the simple
eigenvalue of $S(a,\kappa;q)$ near $-1$. The derivative formula
for a simple eigenvalue, \eqref{E1-form}, and
\eqref{rough-eigen-S-expand} give
\begin{align*}
 \partial_a\nu(0,\beta;q)
 &=\frac{\langle g,L_\beta(q)g\rangle}{n}
   =-\frac{\langle g,\dot E_{\beta}g\rangle}{n}
   =\frac{B_\sigma(q)}{n},\\
 \partial_\kappa\nu(0,\beta;q)
 &=\frac{\langle g,K_\beta'(q)g\rangle}{n}
   =\frac{2\beta}{n}>0.
\end{align*}
In the last line we used
\[
 K_\kappa'(q)
    =-\kappa\bigl(R_\kappa K_\kappa(q)
                              +K_\kappa(q)R_\kappa\bigr),
 \qquad
 \langle g,K_\beta'(q)g\rangle
      =2\beta\|\psi(q)\|_2^2=2\beta.
\]
Thus the equation $\nu(a,\beta(a);q)=-1$ defines a local
$C^1$ branch with
\[
 \beta'(0)=-\frac{B_\sigma(q)}{2\beta},\qquad
 \left.\frac{d}{da}[-\beta(a)^2]\right|_{a=0}=B_\sigma(q).
\]
By \eqref{rough-eigen-unitary} and
Lemma~\ref{rough-spectrum}, $-\beta(a)^2$ is precisely the
continued eigenvalue of $\mathcal H(T_aq)$.
Applying this argument at each point of a transport interval,
using $T_{a+r}=T_rT_a$, gives
$\frac{d}{da}\mu(T_aq)=B_\sigma(T_aq)$.
The right side is continuous, which proves
\eqref{rough-eigen-path}.

For the quadratic remainder, shrink $\mathcal V$ so that there are $0<b<B<\infty$,
$N<\infty$ and $\delta>0$ such that, throughout this neighborhood,
\begin{equation}\label{rough-eigen-local-gap}
 b\le\beta(q)\le B,\qquad n(q)\le N,\qquad
 \operatorname{dist}\!\left(-1,
       \sigma(K_{\beta(q)}(q))\setminus\{-1\}\right)\ge\delta.
\end{equation}
These bounds follow from continuity and simplicity at $q_*$.
The Fourier multiplier formulas and \eqref{E1-form} give
uniform bounds for
$\partial_\kappa K_\kappa(q)$,
$\partial_\kappa^2K_\kappa(q)$ and
$\partial_\kappa \dot E_{\kappa}$ on $[b/2,2B]$. Hence
\[
 S(a,\beta+h;q)=K_\beta(q)
       +aL_\beta(q)+hK_\beta'(q)
       +O\bigl((|a|+|h|)^2\bigr)
\]
uniformly for $q$ in the smaller neighborhood and small $a,h$.
For a self-adjoint perturbation $D$ with $\|D\|\le\delta/4$,
the Riesz projection formula gives
\[
 \|e_D-e\|\le C\delta^{-1}\|D\|,\qquad
 (\lambda_D-\lambda)\langle e,e_D\rangle
 =\langle e,De_D\rangle.
\]
Thus
$\lambda_D-\lambda=\langle e,De\rangle+
O(\delta^{-1}\|D\|^2)$. Applying this with $e=g/\sqrt n$ yields
\begin{equation}\label{rough-eigen-root-expand}
 \nu(a,\beta+h;q)+1
   =\frac{aB_\sigma(q)+2\beta h}{n}
                        +O\bigl((|a|+|h|)^2\bigr).
\end{equation}
To control the derivative in $\kappa$, write
$c_{a,0}=J_{-a}-1$, $c_{a,1}=J_{-a}^{-1}-1$ and
$D_\kappa=\partial_xR_\kappa^{1/2}$. Formula
\eqref{Einverse-form} gives, with $M_c$ denoting multiplication
by $c$,
\begin{equation}\label{e-inverse-operator}
 E_{a,\kappa}^{-1}-I
 =\kappa^2R_\kappa^{1/2}M_{c_{a,0}}R_\kappa^{1/2}
       +D_\kappa^*M_{c_{a,1}}D_\kappa.
\end{equation}
Since $\|c_{a,i}\|_\infty\le C|a|$ and
\[
 \partial_\kappa R_\kappa^{1/2}=-\kappa R_\kappa^{3/2},
 \qquad
 \partial_\kappa D_\kappa=-\kappa D_\kappa R_\kappa,
\]
the multiplier bounds on $[b/2,2B]$ imply
\begin{align*}
 \|\partial_\kappa E_{a,\kappa}^{-1}\|&\le C|a|,\\
 \partial_\kappa E_{a,\kappa}
 &=-E_{a,\kappa}(\partial_\kappa E_{a,\kappa}^{-1})E_{a,\kappa},
 \qquad
 \|\partial_\kappa(E_{a,\kappa}-I)\|\le C|a|.
\end{align*}
The Riesz projection formula and the uniform gap $\delta$ now give
\begin{equation}\label{rough-eigen-kappa}
 \left|\partial_\kappa\nu(a,\beta+h;q)-\frac{2\beta}{n}\right|
       \le C(|a|+|h|).
\end{equation}
Hence $\partial_\kappa\nu\ge b/N$ uniformly on a common
neighborhood. The implicit function theorem yields
$\beta(a)-\beta=O(|a|)$, and
\eqref{rough-eigen-root-expand} gives
\[
 \beta(a)-\beta
       =-\frac{aB_\sigma(q)}{2\beta}+O(a^2),
 \qquad
 -\beta(a)^2+\beta^2=aB_\sigma(q)+O(a^2),
\]
with uniform constants.
Choose a smaller ball $\mathcal U$ about $q_*$. Strong
continuity and the estimate
\[
 \|T_aq-q_*\|_{H^{-1}}
 \le\|T_a\|\,\|q-q_*\|_{H^{-1}}
                     +\|T_aq_*-q_*\|_{H^{-1}}
\]
give $T_a\mathcal U\subset\mathcal V$ for $|a|\le a_0$.
The same interval gives \eqref{rough-eigen-second}.
\end{proof}

\begin{remark}[Transport formula and uniform estimates]
\label{rough-eigen-scope}
For smooth $q$, the eigenvalue equation
$\psi''=(q+\beta^2)\psi$ gives
\[
 \int\psi^2\partial_x(\sigma q)
 =-2\int\sigma q\psi\psi'
 =\int\sigma'\bigl(|\psi'|^2-\beta^2|\psi|^2\bigr).
\]
The final expression remains defined for $q\in H^{-1}$ because
$\psi\in H^1$ and $\sigma'\in L^\infty$.

The constants in the quadratic remainder can also be chosen
uniformly for any family with a bounded $H^{-1}$ norm,
$b\le\beta\le B$, and a fixed positive lower bound for the
Birman--Schwinger gap in \eqref{rough-eigen-local-gap}.
Choose a common $k$ with $\|K_k(q)\|\le1/2$. Form coercivity gives
\[
 \tfrac12\bigl(\|\psi'\|_2^2+k^2\bigr)
 \le \mathfrak h_q[\psi,\psi]+k^2
 =k^2-\beta^2\le k^2.
\]
This gives the required uniform $H^1$ bound. Successive local
neighborhoods give continuation along any segment on which the
eigenvalue remains negative.
\end{remark}

\subsection{Continuation along the deterministic flow and the jumps}
\begin{corollary}[Drift and jumps of an isolated negative eigenvalue]
\label{rough-eigen-drift}
Assume (H) and either alternative in \eqref{stability-data}.
Let $u^\epsilon$ be the corresponding solution of
Theorem~\ref{th1} or~\ref{th2g} and put $q(t)=-u^\epsilon(t)/6$. Fix $T>0$ and a
realization with finitely many jumps on $[0,T]$. Suppose that a negative
eigenvalue can be continued along the deterministic solution pieces
and the transport segments
\[
 a\longmapsto T_aq(t_k-),\qquad
 a\text{ between }0\text{ and }\epsilon z_k.
\]
Write $\mu(t)$ for this branch at the actual solution values,
and evaluate $B_\sigma$ on the continued branch throughout.
Then, for $0\le t\le T$,
\begin{equation}\label{exact-eigenvalue-drift}
 \mu(t)-\mu(0)
 =-\epsilon m_1\int_0^t B_\sigma(q(s))\,ds
   +\sum_{t_k\le t}\int_0^{\epsilon z_k}
                  B_\sigma(T_aq(t_k-))\,da.
\end{equation}
The integrals with a negative upper endpoint are oriented
integrals. In particular, for constant $\sigma$, every continued
branch is constant.
\end{corollary}

\begin{proof}
Fix a deterministic interval $[s_0,s_1]$ between jumps, taking
the left limit at the terminal time if necessary. For smooth data
and coefficient, the Lax identity \cite{LaxPairs5} cancels the KdV
contribution. Remark~\ref{rough-eigen-scope} gives the transport term,
so
\[
 \mu(t)-\mu(s_0)=-\epsilon m_1\int_{s_0}^t B_\sigma(q(s))\,ds,
 \qquad s_0\le t\le s_1.
\]
In case~\eqref{stability-data}(i), mollify the datum at $s_0$ and
the coefficient as in the proof of \eqref{rough-drift}. Then
$\sigma_n\to\sigma$ in $H^{3/4}$, $\sigma_n'\to\sigma'$ uniformly,
and $\sup_n\|\sigma_n\|_{W^{2,\infty}}<\infty$.
Proposition~\ref{forcedglobal} gives $q_n\to q$ in
$C([s_0,s_1];H^{-3/4})$, hence in $C([s_0,s_1];H^{-1})$.
Cover the continued branch by finitely many spectral neighborhoods.
On each, \eqref{rough-eigen-form-resolvent} gives uniform convergence
of the Riesz projections in $\mathcal L(L^2,H^1)$. The eigenvalues
converge uniformly, as do $B_{\sigma_n}(q_n)$ by
\eqref{rough-eigen-B-cont}, so the identity passes to the limit.

In case~\eqref{stability-data}(ii), conservation of the determinant
in \eqref{rough-drift} fixes every simple negative eigenvalue between
jumps. Finally, \eqref{rough-eigen-path} gives the increment along
each transport segment. Summing proves \eqref{exact-eigenvalue-drift}.
For constant $\sigma$, $B_\sigma$ vanishes identically.
\end{proof}

\subsection{Compensation up to a local stopping time}
\begin{remark}[Scope of the local stopping rule]\label{local-spectral-stop}
The next corollary stops the potential on leaving a ball about $q_0$.
Even for a translating solitary wave $q(t)=q_0(\cdot-ct)$, $c>0$,
the Riemann--Lebesgue lemma gives
$\|q(t)-q_0\|_{H^{-1}}^2\to2\|q_0\|_{H^{-1}}^2$.
The wave leaves every ball of radius $r_0<\sqrt2\|q_0\|_{H^{-1}}$
despite its constant eigenvalue. The spectral windows in
Theorem~\ref{specconf5} allow this translation.
\end{remark}

\begin{corollary}[Stopped compensated eigenvalue equation]
\label{rough-eigen-poisson}
Assume (H), $M_2<\infty$ and either alternative in \eqref{stability-data}.
For $q_0=-u_0/6$ and an eigenvalue $\mu_0<0$ of $\mathcal H(q_0)$
choose the branch $\mu$, neighborhoods $\mathcal U\subset\mathcal V$
and $0<a_0\le1$ of Proposition~\ref{rough-eigen-transport} at $q_0$.
Choose $r_0>0$ so that $\overline B_{H^{-1}}(q_0,r_0)\subset\mathcal U$
and the estimates there are uniform. Let $\bar q$ follow the same
evolution as $q^\epsilon=-u^\epsilon/6$, omitting marks in
$E_\epsilon=\{z:|\epsilon z|>a_0\}$ but keeping the full drift
$-\epsilon m_1 A\bar q$. Set
\[
 \tau=\inf\{t\ge0:\|\bar q(t)-q_0\|_{H^{-1}}\ge r_0\},\qquad
 \mu_t=\mu(\bar q(t\wedge\tau)).
\]
With $g_s=B_\sigma(\bar q(s-))$ for $s\le\tau$ and
$G(s,z)=\mu(T_{\epsilon z}\bar q(s-))-\mu(\bar q(s-))$
for $s\le\tau$, $z\in E_\epsilon^c$, extend both by zero off their
respective domains. Then
\begin{equation}\label{rough-eigen-poisson-id}
 \mu_t-\mu_0=\mathcal M_t+\mathcal A_t,\qquad
 \mathcal M_t=\int_0^t\!\int_{\mathcal Z}G(s,z)\,\widetilde{\mathcal N}(ds,dz),
\end{equation}
where
\begin{equation}\label{rough-eigen-poisson-drift}
 \mathcal A_t=\int_0^t\!\left[
 \int_{E_\epsilon^c}(G(s,z)-\epsilon z g_s)\,\vartheta(dz)
 -\epsilon g_s\int_{E_\epsilon}z\,\vartheta(dz)\right]ds .
\end{equation}
For a constant $C$ depending only on the spectral neighborhood,
$\sigma$ and $a_0$, and every $T>0$,
\begin{align}
 \mathbb E\sup_{t\le T}|\mathcal M_t|^2\le C\epsilon^2TM_2,\qquad
 \sup_{t\le T}|\mathcal A_t|&\le C\epsilon^2TM_2,
       \label{rough-eigen-poisson-bound}\\
 \mathbb P\{\mathcal N((0,T]\times E_\epsilon)>0\}
   &\le a_0^{-2}\epsilon^2TM_2.
       \label{rough-eigen-truncation}
\end{align}
On the complementary event $\bar q=q^\epsilon$ on $[0,T]$.
\end{corollary}

\begin{proof}
For $s\le\tau$, the left limit lies in the closed ball and its entire
transport segment for $|a|\le a_0$ stays in $\mathcal V$. Thus the
branch is defined through a continuous exit or an exit jump.
Corollary~\ref{rough-eigen-drift} gives the drift between retained
jumps. Proposition~\ref{rough-eigen-transport} gives
\eqref{stopped-taylor} with $J=\mu$ and $j=B_\sigma$.
Apply Lemma~\ref{lem:compensation} with $\rho=\tau$ and $y_T\le x_T$.
The two evolutions agree until the first omitted mark.
\end{proof}

\begin{remark}[A point-mass potential]
\label{rough-eigen-dirac}
For $q=-g\delta_{x_0}$, $g>0$ and $\beta=g/2$, the only
negative eigenvalue is $-\beta^2$ with normalized eigenfunction
$\psi(x)=\sqrt\beta\,e^{-\beta|x-x_0|}$. Since
$|\psi'|^2=\beta^2|\psi|^2$ almost everywhere, $B_\sigma(q)=0$.
The dual action gives $T_aq=-g\delta_{X_{-a}(x_0)}$, so
$\mu(T_aq)=-g^2/4$. The only nonzero eigenvalue of the rank-one
operator $K_\kappa(T_aq)$ is $-g/(2\kappa)$. Thus
\[
 \mathcal D_\kappa(T_aq)=\mathcal D_\kappa(q)
   =\left(1-\frac{g}{2\kappa}\right)e^{g/(2\kappa)} .
\]
\end{remark}

\Needspace{17\baselineskip}
\section*{Acknowledgements and declarations}
\noindent\textbf{Funding.} This work was supported by the Baima Lake Laboratory Joint Fund of Zhejiang Provincial NSF of China [Grant No. LBMHZ26E060006], the National Natural Science Foundation of China [Grant Nos. 12571164, 12671292], the Jiangsu Provincial Scientific Research Center of Applied Mathematics [Grant No. BK20233002], and the Fundamental Research Funds of Zhejiang Sci-Tech University [Grant No. 26062140-Y].

\medskip
\noindent\textbf{Declaration of generative AI use.}
The authors used ChatGPT (OpenAI) to assist with literature
searches, drafting, language editing and mathematical derivations.
The authors take full
responsibility for the mathematical arguments, references and final text.

\medskip
\noindent\textbf{Data and code availability.} The proofs require no external datasets or computer code.

\medskip
\noindent\textbf{Competing interests.} The authors declare that there are no known competing financial interests
or personal relationships that could have appeared to influence the work
reported in this paper.

\end{document}